\documentclass[11pt,reqno,letterpaper]{amsart}

\usepackage[T1]{fontenc}
\usepackage{newtxtext}
\usepackage{newtxmath}
\usepackage{microtype}
\usepackage[letterpaper,textwidth=6in,textheight=8.85in,hcentering,headsep=20pt,footskip=30pt]{geometry}
\usepackage{enumitem}
\usepackage{placeins}
\usepackage{etoolbox}
\usepackage{longtable,booktabs,array}
\usepackage{adjustbox}
\usepackage{tikz}
\usetikzlibrary{decorations.pathreplacing,patterns}
\usepackage{tikzpagenodes}

\definecolor{linkink}{RGB}{24,52,104}
\usepackage[
  colorlinks=true,
  allcolors=linkink,
  bookmarksnumbered=true,
  bookmarksopen=true,
  bookmarksopenlevel=1,
  pdfauthor={Juan J. Jim\'enez, Barkat Mian},
  pdftitle={Heavy-tailed spatial fluctuations for the parabolic Anderson model with alpha-stable Levy noise}
]{hyperref}

\DeclareFontFamily{OMS}{cmcal}{\skewchar\font48 }
\DeclareFontShape{OMS}{cmcal}{m}{n}{<-5.5> cmsy5 <5.5-6.5> cmsy6 <6.5-7.5> cmsy7 <7.5-8.5> cmsy8 <8.5-9.5> cmsy9 <9.5-> cmsy10}{}
\DeclareMathAlphabet{\mathcal}{OMS}{cmcal}{m}{n}

\BeforeBeginEnvironment{tikzpicture}{\begin{adjustbox}{max width=\textwidth}}
\AfterEndEnvironment{tikzpicture}{\end{adjustbox}}

\makeatletter
\def\@settitle{\begin{center}\baselineskip 19\p@\relax\Large\bfseries\@title\end{center}}
\patchcmd{\@setauthors}{\footnotesize}{\normalsize}{}{}
\patchcmd{\@setauthors}{\MakeUppercase{\authors}}{\authors}{}{}
\patchcmd{\abstract}{\Small}{\small}{}{}
\def\@secnumfont{}
\def\section{\@startsection{section}{1}\z@{-1.5\linespacing\@plus-.6\linespacing}{.6\linespacing}{\normalfont\large\bfseries\raggedright}}
\def\subsection{\@startsection{subsection}{2}\z@{-1.1\linespacing\@plus-.4\linespacing}{.4\linespacing}{\normalfont\bfseries\raggedright}}
\def\subsubsection{\@startsection{subsubsection}{3}\z@{-.9\linespacing\@plus-.3\linespacing}{.3\linespacing}{\normalfont\itshape\raggedright}}
\def\paragraph{\@startsection{paragraph}{4}\normalparindent{.4\linespacing\@plus.2\linespacing}{-.5em}{\normalfont\itshape}}
\def\@captionfont{\normalfont\small}
\makeatother

\makeatletter
\patchcmd{\@starttoc}{\centering\contentsnamefont}{\raggedright\contentsnamefont}{}{}
\renewcommand{\contentsnamefont}{\large\bfseries}
\newcommand{\tocleaders}{\leaders\hbox{$\m@th\mkern4.5mu\hbox{.}\mkern4.5mu$}\hfill}
\patchcmd{\@tocline}{\hfil\hbox to\@pnumwidth}{\tocleaders\hbox to\@pnumwidth}{}{}
\renewcommand{\tocsection}[3]{\indentlabel{\@ifnotempty{#2}{\ignorespaces#1 #2\quad}}#3}

\def\l@section{\@tocline{1}{3pt plus1pt}{0pt}{}{\let\tocleaders\hfil\bfseries}}
\def\l@subsection{\@tocline{2}{0pt}{1.5em}{}{}}
\def\l@subsubsection{\@tocline{3}{0pt}{3.5em}{}{}}
\makeatother
\allowdisplaybreaks
\numberwithin{equation}{section}

\newtheorem{theorem}{Theorem}[section]
\newtheorem{proposition}[theorem]{Proposition}
\newtheorem{lemma}[theorem]{Lemma}
\newtheorem{corollary}[theorem]{Corollary}

\makeatletter
\let\lean@pending\@empty
\newcommand{\LeanRecordStatus}[2]{\expandafter\gdef\csname lean@recorded@#1\endcsname{#2}}
\newcommand{\LeanMark}[2]{\if@filesw\immediate\write\@auxout{\string\LeanRecordStatus{#1}{#2}}\fi\expandafter\gdef\csname lean@status@#1\endcsname{#2}\gdef\lean@pending{#1}}
\newcommand{\LeanStatus}[1]{\csname lean@status@#1\endcsname}
\newcommand{\LeanRowStatus}[1]{\ifcsname lean@recorded@#1\endcsname\csname lean@recorded@#1\endcsname\else\LeanStatus{#1}\fi}
\let\lean@plainhead\thmhead@plain
\renewcommand{\thmhead@plain}[3]{\ifx\lean@pending\@empty\else\makebox[0pt][r]{\smash{\normalfont\scriptsize\begin{tabular}[t]{@{}r@{}}\hyperlink{coverage.\lean@pending}{Lean}\\[-2pt]\hyperlink{coverage.\lean@pending}{\LeanStatus{\lean@pending}}\end{tabular}}\hspace{0.8em}}\global\let\lean@pending\@empty\fi\lean@plainhead{#1}{#2}{#3}}
\let\thmhead\thmhead@plain
\makeatother
\newcommand{\LeanMarkDisplay}[2]{\tikz[remember picture,overlay]\node[anchor=east,inner sep=0pt,xshift=-0.8em] at (current page text area.west |- 0,0.25em) {\hypertarget{lean.#1}{}\normalfont\scriptsize\begin{tabular}{@{}r@{}}\hyperlink{coverage.#1}{Lean}\\[-2pt]\hyperlink{coverage.#1}{#2}\end{tabular}};}
\newcommand{\LeanRow}[3]{\hypertarget{coverage.#2}{\hyperref[#2]{#1~\ref*{#2}}} & \LeanRowStatus{#2} & #3\\[2pt]}
\theoremstyle{definition}
\newtheorem{remark}[theorem]{Remark}
\newtheorem{question}{Open question}

\newcommand{\R}{\mathbb R}
\newcommand{\E}{\mathbb E}
\newcommand{\Pp}{\mathbb P}
\newcommand{\one}{\mathbf 1}
\newcommand{\Nt}{\widetilde N}
\newcommand{\sgn}{\operatorname{sgn}}
\newcommand{\leb}{\mathbb{LEB}}
\newcommand{\calP}{\mathcal{P}}
\newcommand{\calB}{\mathcal{B}}
\newcommand{\Fil}{\mathcal{F}}
\newcommand{\BM}{\mathsf B}

\begin{document}

\title[Spatial averages of the stable PAM]{Heavy-tailed spatial fluctuations for the parabolic Anderson model with $\alpha$-stable L\'evy noise}

\author[Juan J. Jim\'enez and Barkat Mian]{\begin{tabular}[t]{c}Juan J. Jim\'enez\textsuperscript{$*$}\\ {\small Auburn University}\end{tabular}\qquad\begin{tabular}[t]{c}Barkat Mian\textsuperscript{$\dagger$}\\ {\small University of Tennessee, Knoxville}\end{tabular}}

\begin{abstract}
We study the spatial average of the solution of the parabolic Anderson model $\partial_tu=\frac12\Delta u+\beta u\,\xi^{(\alpha)}$ on $(0,\infty)\times\R^d$ with $u(0,\cdot)\equiv1$, driven by an $\alpha$-stable space-time L\'evy white noise $\xi^{(\alpha)}$ with $1<\alpha<\min(2,1+2/d)$. Let $\beta=\beta_R>0$ be deterministic, with $\sup_{R\ge e}\beta_R<\infty$. We prove that, for each fixed $t>0$,
\[
\frac{1}{\beta_RR^{d/\alpha}}\int_{[-R,R]^d}\big(u^{(\beta_R)}(t,x)-1\big)\,\mathrm dx\ \overset{d}{\Longrightarrow}\ \xi^{(\alpha)}\big((0,t)\times[-1,1]^d\big)
\]
as $R\to\infty$ if and only if $\beta_R^\alpha\log R\to0$. The limit is the noise $\xi^{(\alpha)}$ on $(0,t)\times[-1,1]^d$ and has a totally skewed $\alpha$-stable law. Moreover, if $\beta_R^\alpha\log R\to0$, the Wasserstein-$1$ distance between the laws of the two sides is $O(\beta_R^\alpha\log R+R^{-1})$. We also prove a lower bound for this distance of order $\beta_R^\alpha\log R$ up to an $O(R^{-1/2})$ error, and finite-dimensional convergence in time and over spatial boxes. In contrast with this stable limit, the law of large numbers holds without letting $\beta$ go to zero: for every fixed $0<\beta\le1$, the spatial average $(2R)^{-d}\int_{[-R,R]^d}u^{(\beta)}(t,x)\,\mathrm dx$ converges to $1$, $\Pp$-a.s.\ and in $\mathbb{L}^1(\Pp)$.
\end{abstract}

\maketitle
{\renewcommand\thefootnote{\fnsymbol{footnote}}\footnotetext[1]{\texttt{juj0003@auburn.edu}}\footnotetext[2]{\texttt{bmian@utk.edu}}}

\noindent\textbf{Keywords:} Parabolic Anderson model, stochastic heat equation, $\alpha$-stable L\'evy noise, spatial averages, stable limit theorem.\\
\noindent\textbf{Mathematics Subject Classification (2020):} 60H15, 60F05, 60G52.

\hypersetup{linkcolor=blue}
\tableofcontents
\hypersetup{linkcolor=linkink}

\section{Introduction}\label{sec:intro}

\subsection{Context and motivation}\label{sec:context}

Heavy-tailed random perturbations can change the fluctuations of a random system.
Zhang observed that growing interfaces driven by noise with a power-law tail do not have the exponents of the KPZ universality class \cite{Zha90}.
In last passage percolation, heavy-tailed weights change the scaling of the passage times \cite{HM07,GGN24}.
Directed polymers in $1+1$ dimensions with disorder of power-law tail were studied in \cite{AL11,DZ16,BT19a,BT19b}, where the scaling exponents of the polymer depend on the tail exponent.
For a tail exponent $\alpha<\min(2,1+2/d)$, in the intermediate disorder regime, the polymer converges to the continuum directed polymer in $\alpha$-stable L\'evy noise \cite{BL21}.
Its point-to-point partition function is a mild solution, with the Dirac distribution at $0$ as initial condition, of the parabolic Anderson model (PAM) driven by an $\alpha$-stable space-time L\'evy noise \cite[Theorem~2.6(i)]{BCL23} (see also \cite[Section~2.4]{BL22} and \cite{Gom26}).
In this work, we study how heavy-tailed L\'evy noise changes the fluctuations of the spatial averages of the solution of the PAM.

For several stochastic heat and wave equations driven by finite-variance noise, spatial averages at a fixed time have Gaussian fluctuations. Huang, Nualart and Viitasaari \cite{HNV20} consider the one-dimensional stochastic heat equation $\partial_tu=\frac12\partial_x^2u+\sigma(u)\,\dot W$ with Gaussian space-time white noise $\dot W$, initial condition $1$ and a globally Lipschitz coefficient $\sigma$ with $\sigma(1)\ne0$. They prove the following central limit theorem for spatial averages: for each fixed $t>0$,
\[
\frac1{R^{1/2}}\int_{-R}^{R}\big(u(t,x)-1\big)\,\mathrm dx\ \overset{d}{\Longrightarrow}\ \mathrm{Normal}\big(0,\sigma_t^2\big)\quad\text{as }R\to\infty,
\qquad\sigma_t^2:=2\int_0^t\E\big[\sigma(u(s,0))^2\big]\,\mathrm ds,
\]
with a bound of order $R^{-1/2}$ for the total variation distance between the integral divided by its standard deviation and the standard normal law, and with a functional version in $t$ \cite[Theorems~1.1 and~1.2]{HNV20}. Under the same initial and coefficient assumptions, Huang, Nualart, Viitasaari and Zheng \cite{HNVZ20} treat Gaussian noise that is white in time and has spatial covariance $|x-y|^{-\upsilon}$, where $0<\upsilon<\min(d,2)$. For this spatially correlated noise, the centered integral over a ball of radius $R$ is normalized by $R^{d-\upsilon/2}$.

For the one-dimensional PAM driven by L\'evy white noise with nonzero finite variance, Balan, Le Gall and Wang \cite{BLW26} prove quantitative and functional central limit theorems for the centered spatial integral over $[-R,R]$. The normalization is $R^{1/2}$, as in the Gaussian setting. Their central limit theorems require additional moment assumptions: writing $\nu$ for the L\'evy measure of \cite{BLW26}, they assume that $\int_{\R\setminus\{0\}}|z|^r\nu(\mathrm dz)$ and $\int_{\R\setminus\{0\}}|z|^{2r}\nu(\mathrm dz)$ are finite for some $1<r<3/2$; see \cite[Theorems~1.2 and~1.3]{BLW26}.

For the one-dimensional wave equation with initial displacement $1$ and velocity $0$, Balan and Zheng \cite{BZ24,BZ26} prove quantitative and functional central limit theorems under pure-jump L\'evy white noise, first for the hyperbolic Anderson model and then for a globally Lipschitz multiplicative coefficient $\sigma$ with $\sigma(1)\ne0$. The normalization is again $R^{1/2}$. In addition to nonzero finite variance, a finite fourth moment of the L\'evy measure $\nu$ suffices for both results; in the linear case it is enough that $\int_{\R\setminus\{0\}}|z|^r\nu(\mathrm dz)$ and $\int_{\R\setminus\{0\}}|z|^{2r}\nu(\mathrm dz)$ be finite for some $1<r\le2$. See \cite[Theorem~1.1]{BZ24} and \cite[Theorem~1.2 and Remark~1.3]{BZ26}.

The quantitative central limit theorems in \cite{BLW26,BZ24,BZ26,HNV20,HNVZ20} use Malliavin calculus together with Stein's method, on Gaussian or Poisson space according to the noise. In the linear L\'evy models \cite{BLW26,BZ24}, the normal approximation is obtained from second-order Poincar\'e inequalities on Poisson space. The normal-approximation bounds used in those papers require finite second moments, whereas the $\alpha$-stable noise in \eqref{eq:noise} has infinite variance.

To the best of our knowledge, there is no limit theorem for the spatial average of the PAM \eqref{eq:pam} driven by an $\alpha$-stable L\'evy noise.
In \cite[Section~1.2, discussion after Theorem~1.1]{BZ24}, the setting of infinite variance, for example with an $\alpha$-stable noise, is pointed out as a more challenging direction, in which non-Gaussian limits are expected.

Motivated by this remark, we investigate the spatial average of the PAM \eqref{eq:pam} driven by an $\alpha$-stable noise $\xi^{(\alpha)}$ that is white in space and time. Let us first define the noise: let $\calB_b$ be the family of bounded Borel sets $A\subset(0,\infty)\times\R^d$, and let $\leb(A)$ be the Lebesgue measure of $A$. The noise $\xi^{(\alpha)}=\{\xi^{(\alpha)}(A):A\in\calB_b\}$ is the centered $\alpha$-stable space-time L\'evy white noise given by
\begin{equation}\label{eq:noise}
\xi^{(\alpha)}(A):=\int_{A\times(0,\infty)}z\,\Nt(\mathrm dr,\mathrm dy,\mathrm dz),\qquad A\in\calB_b .
\end{equation}
Here $N$ is a Poisson random measure on $(0,\infty)\times\R^d\times(0,\infty)$, defined on a complete probability space $(\Omega,\mathcal F,\Pp)$, with intensity
\[
\mu(\mathrm dr,\mathrm dy,\mathrm dz)=\mathrm dr\,\mathrm dy\,\nu_\alpha(\mathrm dz),\qquad\nu_\alpha(\mathrm dz)=\alpha z^{-1-\alpha}\,\mathrm dz,\qquad1<\alpha<2,
\]
and $\Nt=N-\mu$ is its compensated measure.  For $A\in\calB_b$ the integral defining $\xi^{(\alpha)}(A)$ exists, because $\int_0^\infty(z^2\wedge z)\,\nu_\alpha(\mathrm dz)<\infty$, and its characteristic function is
\begin{equation}\label{eq:cf}
\E[e^{i\theta\xi^{(\alpha)}(A)}]=\exp\Big\{\alpha\,\Gamma(-\alpha)\,\leb(A)\,(-i\theta)^\alpha\Big\},\qquad\theta\in\R,
\end{equation}
where $\Gamma$ is the Gamma function and the complex power uses the principal branch, with value $0$ at $\theta=0$. We extend $\xi^{(\alpha)}$ from $\calB_b$ to a L\'evy basis with the same structure as in \cite{CK15} and \cite[Section~2]{Cho17b}, that is, to a random measure with respect to which predictable random fields are integrated in the It\^o sense. This integral is constructed with the Daniell mean in \cite[Section~2]{CK15} and \cite[Section~2]{Ch17}; for the integral with respect to the compensated Poisson random measure $\Nt$, see also \cite[Section~4.3]{BCL23}.
In this paper, the Daniell mean is used only in the proof of Lemma~\ref{lem:averaged}.
For each $a>0$, only finitely many atoms of $N$ with jump size larger than $a$ fall in each bounded region of $(0,\infty)\times\R^d$; the solution driven by the noise restricted to the atoms with jump size larger than $a$ is the series \eqref{eq:cutoff-series}, and the solution of the PAM is its limit as $a\downarrow0$.
Section~\ref{sec:prelim} gives a brief summary of the existence theory, which is defined and studied in a general setting in \cite{BCL23}.

The noise has the following scaling property. For $t,R>0$ let $D_t^R:=(0,t)\times[-R,R]^d$. Since $\leb(D_t^R)=R^d\,\leb(D_t^1)$, the characteristic function \eqref{eq:cf} gives
\begin{equation}\label{eq:window-law}
\LeanMarkDisplay{eq:window-law}{Covered}R^{-d/\alpha}\,\xi^{(\alpha)}(D_t^R)\overset{d}{=}\xi^{(\alpha)}(D_t^1).
\end{equation}
For each $R>0$, the process $t\mapsto\xi^{(\alpha)}(D_t^R)$ is a martingale.

Following Samorodnitsky and Taqqu \cite[Definition~1.1.6, p.~5, and notation on p.~9]{ST94}, we write $S_\alpha(\sigma,b,\ell)$ for the $\alpha$-stable law with scale $\sigma\ge0$, skewness $b\in[-1,1]$, and location $\ell\in\R$. In this notation, \eqref{eq:cf} gives
\begin{equation}\label{eq:c-alpha}
\xi^{(\alpha)}(A)\sim S_\alpha\big((c_\alpha\leb(A))^{1/\alpha},1,0\big),\qquad
c_\alpha=\frac{\Gamma(2-\alpha)}{\alpha-1}\Big|\cos\frac{\pi\alpha}{2}\Big|.
\end{equation}
Thus $\xi^{(\alpha)}(A)$ is a centered, totally skewed $\alpha$-stable random variable. Since $N$ has independent values on disjoint sets, $\xi^{(\alpha)}$ takes independent values on disjoint sets and is additive. That is, $\xi^{(\alpha)}$ is an independently scattered $\alpha$-stable random measure with control measure $c_\alpha\,\mathrm ds\,\mathrm dy$, in the convention of \cite[Section~3.3]{ST94}.

\emph{Why a centered stable noise?} We center the noise for simplicity, so that $\E[u^{(\beta)}(t,x)]=1$. See Remark~\ref{rem:noncentered} for the case of non-centered noise.
For $0<\alpha\le1$ the noise cannot be centered, because $\int_1^\infty z\,\nu_\alpha(\mathrm dz)=\infty$, so the jumps larger than $1$ cannot be compensated.

\begin{figure}[t]
\centering
\includegraphics[width=\textwidth]{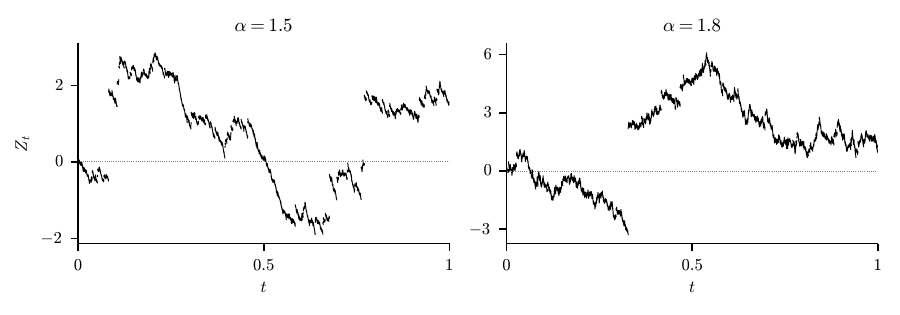}
\caption{Simulated paths of $t\mapsto\xi^{(\alpha)}((0,t)\times[-1,1])$, $0\le t\le1$, for $\alpha=1.5$ and $\alpha=1.8$, from independent random numbers. By \eqref{eq:c-alpha}, the increments over a time step $\Delta t$ are independent with law $S_\alpha\big((2c_\alpha\Delta t)^{1/\alpha},1,0\big)$; here $\Delta t=5\cdot10^{-7}$. All jumps are positive, although an increment over a time step can be negative.}
\label{fig:stable-paths}
\end{figure}

\emph{First chaos domination: Additive equation.} The stochastic heat equation with additive noise $\xi^{(\alpha)}$ already shows that the spatial average has a non-Gaussian limit. The noise \eqref{eq:noise} has infinite variance, since $\int_1^\infty z^2\,\nu_\alpha(\mathrm dz)=\infty$. Let $1<\alpha<\min(2,1+2/d)$ and $\beta>0$, and consider the equation
\[
\partial_tv=\frac12\Delta v+\beta\,\xi^{(\alpha)}\quad\text{on }(0,\infty)\times\R^d,\qquad v(0,\cdot)\equiv0,
\]
whose mild solution is
\begin{equation}\label{eq:additive-mild}
v(t,x)=\beta\int_0^t\int_{\R^d}\rho_{t-s}(x-y)\,\xi^{(\alpha)}(\mathrm ds,\mathrm dy),
\end{equation}
where $\rho_t(x)=(2\pi t)^{-d/2}e^{-|x|^2/(2t)}\one_{\{t>0\}}$ is the heat kernel. This integral is defined as in \cite[Section~3.4]{ST94}, and by \cite[Theorem~2.7]{RR89} it exists if and only if $\int_0^t\int_{\R^d}\rho_s(y)^\alpha\,\mathrm dy\,\mathrm ds<\infty$, which holds for $\alpha<1+2/d$. Since $v(t,x)$ has moments of every order $p<\alpha$, uniformly in $x$, the stochastic Fubini theorem \cite[Theorem~A.3]{CDH19} applies with $1\le p<\alpha$ and gives
\[
\int_{[-R,R]^d}v(t,x)\,\mathrm dx=\beta\int_0^t\int_{\R^d}\Phi_R(s,y)\,\xi^{(\alpha)}(\mathrm ds,\mathrm dy),
\qquad\Phi_R(s,y):=\int_{[-R,R]^d}\rho_{t-s}(x-y)\,\mathrm dx .
\]
The function $\Phi_R$ is deterministic and $0\le\Phi_R\le1$. The computation that gives the characteristic function \eqref{eq:cf}, with $\Phi_R$ in place of the indicator of the set $A$, yields \cite[Proposition~3.4.1]{ST94}
\[
\E\Bigl[\exp\Big\{\frac{i\theta}{\beta R^{d/\alpha}}\int_{[-R,R]^d}v(t,x)\,\mathrm dx\Big\}\Bigr]
=\exp\Big\{\alpha\,\Gamma(-\alpha)\,(-i\theta)^\alpha\,\frac1{R^d}\int_0^t\!\!\int_{\R^d}\Phi_R(s,y)^\alpha\,\mathrm dy\,\mathrm ds\Big\}
\]
for $\theta\in\R$. By \eqref{eq:heat-layer} with $r=t-s$, the integral $\int_{\R^d}|\Phi_R(s,y)-\one_{[-R,R]^d}(y)|\,\mathrm dy$ is at most a constant times $R^{d-1}\sqrt{t-s}$, so
\[
\frac1{R^d}\int_0^t\!\!\int_{\R^d}\Phi_R(s,y)^\alpha\,\mathrm dy\,\mathrm ds\longrightarrow2^dt\quad\text{as }R\to\infty .
\]
Hence, by \eqref{eq:cf} with $A=(0,t)\times[-1,1]^d$,
\[
\LeanMarkDisplay{additive}{Covered}\frac1{\beta R^{d/\alpha}}\int_{[-R,R]^d}v(t,x)\,\mathrm dx\ \overset{d}{\Longrightarrow}\ \xi^{(\alpha)}\big((0,t)\times[-1,1]^d\big)\quad\text{as }R\to\infty .
\]
The limit is a totally skewed $\alpha$-stable random variable, and the normalization grows like $R^{d/\alpha}$ instead of $R^{d/2}$. Figure~\ref{fig:stable-paths} shows simulated paths of $t\mapsto\xi^{(\alpha)}((0,t)\times[-1,1])$, the limit for $d=1$. The field $v$ is the first-order term of the solution of the PAM: heuristically, iterating the mild equation \eqref{eq:mild} gives
\[
u(t,x)=1+v(t,x)+\underbrace{\ \cdots\cdots\ }_{\makebox[0pt]{\scriptsize multiple integrals of order at least two}}.
\]
Since the spatial average of the first-order term $v$ has an $\alpha$-stable limit with normalization $\beta R^{d/\alpha}$, we do not expect a Gaussian limit for the spatial average of $u$. \emph{Theorem~\ref{thm:main} determines when the spatial average of $u$ has the same limit as the spatial average of $v$ in \eqref{eq:additive-mild}.} In spirit, the proof of the sufficiency in Theorem~\ref{thm:main} is a domination by the first-order term, i.e.\ $v$: the decomposition \eqref{eq:averaged-split} separates the spatial average of the first-order term from the integral of $\beta_R\Phi_R(u_I-1)$, and this integral is negligible compared with $\beta_RR^{d/\alpha}$ when $\beta_R^\alpha\log R\to0$. This is also known for Gaussian noise: for the linear stochastic heat equation driven by a Gaussian noise whose spatial covariance is not integrable, Nualart and Zheng prove a central limit theorem in which the first Wiener chaos of the spatial average dominates \cite[Theorem~1.7]{NZ20}.

A stable limit can also arise from Gaussian disorder.
For $\partial_tu=\partial_x^2u+\xi(x)u$ on $\R_+\times\R$ with $u(0,\cdot)\equiv1$, where $\xi$ is Gaussian spatial white noise, Kim, Kim and Yi prove that, for each $\gamma\in(0,2)$, the integral of $u(t,\cdot)$ over an interval of length $\exp(\gamma^3t^3/24)$, centered and divided by deterministic functions of $t$, converges as $t\to\infty$ to a totally skewed $\gamma$-stable law \cite[Theorem~1.4]{KKY26}.
In their result the noise does not depend on time and $t\to\infty$, whereas in Theorem~\ref{thm:main} the noise $\xi^{(\alpha)}$ is a space-time noise, $t$ is fixed and $R\to\infty$.

\subsection{Model and main results}\label{sec:results}

We study the PAM
\begin{equation}\label{eq:pam}
\partial_tu=\frac12\Delta u+\beta u\,\xi^{(\alpha)}\quad\text{on }(0,\infty)\times\R^d,\qquad u(0,\cdot)\equiv1,
\end{equation}
where $\beta>0$ and $\xi^{(\alpha)}$ is the noise \eqref{eq:noise}. The product $u\,\xi^{(\alpha)}$ is understood in the It\^o--Walsh sense, as in \cite[Section~4.3]{BCL23}: a mild solution of \eqref{eq:pam} is a predictable random field $u$ (see Section~\ref{sec:notation}) such that, for each fixed $t>0$ and $x\in\R^d$, $\Pp$-a.s.,
\begin{equation}\label{eq:mild}
\begin{aligned}
u(t,x)&=1+\beta\int_0^t\int_{\R^d}\rho_{t-s}(x-y)\,u(s,y)\,\xi^{(\alpha)}(\mathrm ds,\mathrm dy)\\
&=1+\beta\int_0^t\int_{\R^d}\int_0^\infty\rho_{t-s}(x-y)\,u(s,y)\,z\,\Nt(\mathrm ds,\mathrm dy,\mathrm dz),
\end{aligned}
\end{equation}
where $\rho$ is the heat kernel. The first line is the It\^o stochastic integral with respect to $\xi^{(\alpha)}$ \cite[Section~2]{CK15}; the second line writes it as a compensated integral with respect to $N$. The solution of \eqref{eq:pam} studied in this paper is the one constructed by Berger, Chong and Lacoin \cite{BCL23}. By \cite[Theorems~2.1, 2.6, and~2.8]{BCL23}, stated here as Theorem~\ref{thm:existence}, for $1<\alpha<\min(2,1+2/d)$ the equation \eqref{eq:pam} has a nonnegative mild solution $u^{(\beta)}$, obtained as the limit in $\mathbb{L}^1(\Pp)$ of the solutions in which the jumps of size at most $a$ are removed, as $a\downarrow0$. Moreover, $\E[u^{(\beta)}(t,x)]=1$ and $u^{(\beta)}(t,\cdot)$ is stationary in space.

\emph{Earlier results on existence.} Stochastic heat equations driven by L\'evy noise were studied under moment conditions on the L\'evy measure: in $\mathbb{L}^2$ by Albeverio, Wu and Zhang \cite{AWZ98}, and in $\mathbb{L}^p$ with $p<2$ by Saint Loubert Bi\'e \cite{SLB98}. Stable noises do not satisfy these conditions \cite{Ch17}. For stable noise with positive jumps, Mueller \cite{Mue98} treated the case $\alpha<1$ with a power coefficient $\sigma(u)=u^\gamma$. Mytnik \cite{Myt02} constructed weak solutions for $\sigma(u)=u^\gamma$ when $1<\alpha<\min(2,1+2/d)$ and $0<\alpha\gamma<1+2/d$, with a finite measure as initial condition. This includes the linear case $\gamma=1$, but not the initial condition $u(0,\cdot)\equiv1$ on $\R^d$. Balan \cite{Bal14} treated Lipschitz coefficients on bounded domains, by first solving the equation with the large jumps removed and then letting the truncation level go to infinity. An existence result on the whole space that covers \eqref{eq:pam} is due to Chong \cite{Ch17}. It holds for every Lipschitz coefficient, in particular $\sigma(u)=u$, and for stable noises in the range of Theorem~\ref{thm:existence}, including noises with only positive jumps. The solution there is approximated by truncating the large jumps in size or restricting their spatial locations to bounded sets \cite[Theorem~3.7]{Ch17}. Uniqueness is proved in the class specified in \cite[Theorem~3.6]{Ch17}; uniqueness among all predictable mild solutions is not established in \cite{Ch17}. The case $\sigma(u)=u$ with a noise of positive jumps, which is \eqref{eq:pam}, was studied by Berger and Lacoin \cite{BL22}. They interpret the solution as the partition function of a continuum directed polymer in a L\'evy environment, motivated by scaling limits of discrete directed polymers with heavy-tailed disorder (see also \cite{DZ16}). Berger, Chong and Lacoin \cite{BCL23} proved existence of the mild solution under a condition on the L\'evy measure, together with moment bounds and intermittency. For $d=1,2$, this condition is sharp for nondegeneracy of the cut-off limit. For $\nu_\alpha$, it reduces to $\alpha<1+2/d$.

Not all of these approaches are suitable for the study of the spatial average: the proofs of Theorems~\ref{thm:main} and~\ref{thm:wasserstein-rates} use more than the existence of a solution, and the weak solutions of \cite{Myt02} and the solutions of \cite{Ch17} do not provide the series over the atoms of $N$ that these proofs use. For this reason, the existence of our solution and our proofs are based on \cite{BCL23} and its main constructions, which are recalled in Section~\ref{sec:prelim}.

\paragraph{Spatial averages.} Fix $t>0$. For $R>0$ let $Q_R:=[-R,R]^d$. We study the integral
\[
\int_{Q_R}\big(u^{(\beta)}(t,x)-1\big)\,\mathrm dx
\]
as $R\to\infty$, when $\beta=\beta_R$ depends on $R$. By \eqref{eq:window-law}, $\xi^{(\alpha)}(D_t^R)$, where $D_t^R=(0,t)\times Q_R$, has the law of $R^{d/\alpha}\xi^{(\alpha)}(D_t^1)$. By \eqref{eq:mild}, $u^{(\beta)}(t,x)-1$ is, to first order in $\beta$, equal to $\beta\int_0^t\int_{\R^d}\rho_{t-s}(x-y)\,\xi^{(\alpha)}(\mathrm ds,\mathrm dy)$, so we normalize by $\beta_RR^{d/\alpha}$.

For integrable real random variables $X$ and $Y$, let $d_{\mathbb W}(X,Y)$ denote the Wasserstein-$1$ distance between their laws, defined by
\[
d_{\mathbb W}(X,Y):=\inf\E[|X'-Y'|],
\]
where the infimum is over all pairs $(X',Y')$ defined on a common probability space such that $X'\overset{d}{=}X$ and $Y'\overset{d}{=}Y$.

\paragraph{Main results.} Theorem~\ref{thm:main} gives a necessary and sufficient condition on $\beta_R$ for the normalized spatial average of $u^{(\beta_R)}(t,\cdot)-1$ to converge in distribution to the totally skewed $\alpha$-stable variable $Z_t$, and Theorem~\ref{thm:wasserstein-rates} gives the rate of this convergence in $d_{\mathbb W}$.
Corollary~\ref{cor:finite-dimensional} extends the convergence to finitely many boxes and times, with a stable L\'evy process in the limit, and Corollary~\ref{cor:spatial-lln} gives a law of large numbers for the spatial mean of $u^{(\beta)}(t,\cdot)$ at fixed $\beta$.

\LeanMark{thm:main}{Covered}
\begin{theorem}\label{thm:main}
Let $1<\alpha<\min(2,1+2/d)$, fix $t>0$, and let $\beta_R>0$ be deterministic with $\sup_{R\ge e}\beta_R<\infty$. Let
\[
u_R(t):=\frac{1}{\beta_RR^{d/\alpha}}\int_{[-R,R]^d}\big(u^{(\beta_R)}(t,x)-1\big)\,\mathrm dx,\qquad
Z_t:=\xi^{(\alpha)}\big((0,t)\times[-1,1]^d\big).
\]
Then
\[
u_R(t)\overset{d}{\Longrightarrow}Z_t\quad\text{as }R\to\infty
\qquad\text{if and only if}\qquad
\beta_R^\alpha\log R\to0 .
\]
Moreover, if $\beta_R^\alpha\log R\to0$, there is $C=C(d,\alpha,t)$ such that, for all large $R$,
\begin{equation}\label{eq:main-wasserstein}
d_{\mathbb W}(u_R(t),Z_t)
\le C\big(\beta_R^\alpha\log R+R^{-1}\big).
\end{equation}
\end{theorem}

Theorem~\ref{thm:wasserstein-rates} shows that $\beta_R^\alpha\log R$ is the order of $d_{\mathbb W}(u_R(t),Z_t)$ when $\beta_R^\alpha\log R\to0$ and $R^{-1/2}=o(\beta_R^\alpha\log R)$. It is proved in Section~\ref{sec:wasserstein}.

\LeanMark{thm:wasserstein-rates}{Covered}
\begin{theorem}[Wasserstein bounds]\label{thm:wasserstein-rates}
Let $1<\alpha<\min(2,1+2/d)$ and fix $t>0$. For $\beta>0$ and $R>0$, put
\[
u_R^{(\beta)}(t):=\frac1{\beta R^{d/\alpha}}
\int_{[-R,R]^d}\big(u^{(\beta)}(t,x)-1\big)\,\mathrm dx,
\qquad \lambda_R:=\beta^\alpha\log R.
\]
There are constants $c,C,c_0>0$ and $R_0\ge e$, depending only on $d,\alpha,t$, such that, whenever $0<\beta\le1$, $R\ge R_0$ and $\lambda_R\le c_0$,
\begin{equation}\label{eq:wasserstein-two-sided}
c\lambda_R-CR^{-1/2}
\le d_{\mathbb W}(u_R^{(\beta)}(t),Z_t)
\le C(\lambda_R+R^{-1}).
\end{equation}
In particular, if $\beta_R^\alpha\log R\to0$ and $R^{1/2}\beta_R^\alpha\log R\to\infty$, then there are $c',C'>0$ such that, for all large $R$,
\[
c'\beta_R^\alpha\log R
\le d_{\mathbb W}(u_R(t),Z_t)
\le C'\beta_R^\alpha\log R.
\]
\end{theorem}

The proof of Theorem~\ref{thm:quant} and Lemma~\ref{lem:thin} give two further results, proved in Section~\ref{sec:proof-corollaries}.

\LeanMark{cor:finite-dimensional}{Covered}
\begin{corollary}[Finite-dimensional convergence]\label{cor:finite-dimensional}
Let $1<\alpha<\min(2,1+2/d)$ and let $\beta_R>0$ be deterministic with $\beta_R^\alpha\log R\to0$. For a bounded box $B\subset\R^d$ with sides parallel to the coordinate axes and positive volume, put $B(R):=\{Rx:x\in B\}$ and, for $t\ge0$, define
\[
u_R(t;B):=\frac1{\beta_RR^{d/\alpha}}\int_{B(R)}\big(u^{(\beta_R)}(t,x)-1\big)\,\mathrm dx,
\qquad
Z_t(B):=\xi^{(\alpha)}((0,t)\times B).
\]
Then, for every $k\ge1$, fixed times $t_1,\ldots,t_k\ge0$ and such boxes $B_1,\ldots,B_k$,
\begin{equation}\label{eq:fdd-limit}
\big(u_R(t_j;B_j)\big)_{j=1}^k
\overset{d}{\Longrightarrow}
\big(Z_{t_j}(B_j)\big)_{j=1}^k
\qquad\text{as }R\to\infty.
\end{equation}
For each $B$, the process $(Z_t(B))_{t\ge0}$ admits a c\`adl\`ag modification which is a centered, totally skewed $\alpha$-stable L\'evy process with L\'evy measure $\leb(B)\nu_\alpha$. These processes are independent for boxes whose pairwise intersections have Lebesgue measure zero. In particular, with every $B_j=[-1,1]^d$, the convergence in Theorem~\ref{thm:main} holds jointly at the times $t_1,\ldots,t_k$.
\end{corollary}

\LeanMark{cor:spatial-lln}{Covered}
\begin{corollary}[Spatial law of large numbers]\label{cor:spatial-lln}
Let $1<\alpha<\min(2,1+2/d)$, fix $t>0$ and $1<q<\alpha$, and put $\kappa:=d(1-1/q)$. For $\beta>0$ and $R>0$, define
\[
\overline u_R^{(\beta)}(t):=\frac1{(2R)^d}\int_{[-R,R]^d}u^{(\beta)}(t,x)\,\mathrm dx.
\]
There is $C=C(d,\alpha,q,t)$ such that
\begin{equation}\label{eq:spatial-lln}
\sup_{0<\beta\le1}\E\bigl[\big|\overline u_R^{(\beta)}(t)-1\big|\bigr]
\le C R^{-\kappa}(\log R)^{\kappa/2},
\qquad R\ge e.
\end{equation}
Moreover, for each fixed $0<\beta\le1$,
\[
\overline u_R^{(\beta)}(t)\longrightarrow1
\qquad\text{almost surely and in }\mathbb L^1(\Pp)
\quad\text{as }R\to\infty.
\]
\end{corollary}

\paragraph{Organization of the proofs.} Section~\ref{sec:prelim} contains preliminaries and the existence theory.
Section~\ref{sec:suff} proves the sufficiency in Theorem~\ref{thm:main} by comparing $u_R(t)$ with the normalized noise $R^{-d/\alpha}\xi^{(\alpha)}((0,t)\times[-R,R]^d)$. The normalized first-order term is $R^{-d/\alpha}\int_0^t\int_{\R^d}\Phi_R(s,y)\,\xi^{(\alpha)}(\mathrm ds,\mathrm dy)$.
Section~\ref{sec:wasserstein} proves Theorem~\ref{thm:wasserstein-rates}: the upper bound compares the spatial average with the stable law through the stable semigroup, and the lower bound keeps the terms with one large jump.
Section~\ref{sec:necessity} proves the necessity in Theorem~\ref{thm:main}: by independent blocks and pairs of large jumps when $\beta_R^\alpha\log R$ is unbounded, and by the lower bound of Section~\ref{sec:wasserstein} when it is bounded.
Section~\ref{sec:proof-corollaries} proves the corollaries.
Appendix~\ref{sec:tools} contains auxiliary estimates, and Appendix~\ref{sec:formal} describes the formal verification.

\begin{figure}[tp]
\centering
\begin{tikzpicture}[>=stealth,font=\footnotesize,
  box/.style={draw,rounded corners=2pt,align=flush left,text width=4.0cm,inner sep=3.5pt},
  tool/.style={box,fill=gray!14},
  appx/.style={box,preaction={fill=gray!8},pattern=north east lines,pattern color=gray!42},
  contra/.style={red!70!black},
  direct/.style={blue!65!black},
  goal/.style={box,very thick,align=flush center,text width=3.1cm},
  flow/.style={->,very thick},
  use/.style={->,thin,densely dashed}]
  \def\xL{2.2}\def\xC{7.6}\def\xR{13.0}
  \def\ya{0}\def\yb{-2.35}\def\yc{-4.7}\def\yd{-7.05}\def\ye{-9.4}\def\yf{-11.75}
  \node[tool,text width=14.8cm] (E) at (\xC,5.05)
    {\textbf{Theorem~\ref{thm:existence} and \eqref{eq:moments-uniform}} (from \cite{BCL23}), used throughout:
     $u^{(\beta)}=\lim_{a\downarrow0}u_{(a,\infty)}$ in $\mathbb L^1(\Pp)$, with $u^{(\beta)}\ge0$ and $\E[u^{(\beta)}]=1$;
     moments of order $q<\alpha$, uniform in $0<\beta\le1$.};
  \node at (\xL,3.95) {\textbf{Sufficiency} (Section~\ref{sec:suff})};
  \node at (\xC,3.95) {\textbf{Preliminaries} (Section~\ref{sec:prelim}, Appendix~\ref{sec:tools})};
  \node at (\xR,3.95) {\textbf{Necessity} (Section~\ref{sec:necessity})};
  \node[tool] (C2) at (\xC,\ya) {\textbf{Lemmas~\ref{lem:cutoff-small}, \ref{lem:green-small}.}
     Marks in $(a,1]$: $u_{(a,1]}$ and $\mathcal Z_{(a,1]}/\rho$ are within $C\beta$ of $1$ in $\mathbb L^p(\Pp)$.};
  \node[tool] (C3) at (\xC,\yb) {\textbf{\eqref{eq:large-positive}, Lemma~\ref{lem:large-compensated}.}
     Expansion of $u_{(a,b]}$ over the atoms with marks in $(1,b]$.};
  \node[tool] (C4) at (\xC,\yc) {\textbf{Proposition~\ref{prop:alpha}.}\\
     $\|u_{(a,b]}-1\|_{\mathbb L^\alpha(\Pp)}$\\
     \quad$\le C\big(\beta+(\beta^\alpha\log b)^{1/\alpha}\big)$.};
  \node[appx] (C6) at (\xC,\yd) {\textbf{Lemmas~\ref{lem:amplitude}, \ref{lem:amplitude-q}, \ref{lem:boundary}.}
\\
     $\E\bigl[\big|\int F\,\mathrm d\xi^{(\alpha)}_I\big|\bigr]$\\
     \quad$\le C\big(\E\bigl[\int\!\!\int|F|^\alpha\bigr]\big)^{1/\alpha}$;\\
     bound on $\int\!\!\int|\Phi_R-\one_{D_t^R}|^\alpha$.};
  \node[tool] (C5) at (\xC,\ye) {\textbf{Lemma~\ref{lem:cutoff-delete}.}\\
     $\E\bigl[\big|u_{(a,\infty)}-u_{(a,b]}\big|\bigr]\le C\beta\,b^{1-\alpha}$.};
  \node[goal] (T) at (\xC,\yf) {\textbf{Theorem~\ref{thm:main}}\\[1pt]
     convergence $\Longleftrightarrow$ $\beta_R^\alpha\log R\to0$};
  \node[box] (L1) at (\xL,\yb) {\textbf{Step 1, Lemma~\ref{lem:averaged}.}
\\
     $\int_{Q_R}(u_I-1)\,\mathrm dx=\beta\int\Phi_R\,u_I\,\mathrm d\xi^{(\alpha)}_I$;\\
     write $u_I=1+(u_I-1)$.};
  \node[box] (L2) at (\xL,\yc) {\textbf{Step 2, Lemma~\ref{lem:remainder}.}
     Nonlinear remainder: at most $C\big(\beta+(\beta^\alpha\log b)^{1/\alpha}\big)$.};
  \node[box] (L3) at (\xL,\yd) {\textbf{Step 3, Lemma~\ref{lem:boundary-step}.}
     Boundary error: at most $CR^{-1/\alpha}$.};
  \node[box] (L4) at (\xL,\ye) {\textbf{Step 4, Lemma~\ref{lem:remove-cutoffs}.}
     Let $a\downarrow0$; the marks above $b$ cost $C(R^{d/\alpha}/b)^{\alpha-1}$.};
  \node[box] (L5) at (\xL,\yf) {\textbf{Step 5, Theorem~\ref{thm:quant}.}
\\
     With $b=R^{c_*}$:\\[1pt]
     $\E\bigl[\big|u_R^{(\beta)}(t)-\frac{\xi^{(\alpha)}(D_t^R)}{R^{d/\alpha}}\big|\bigr]$ is at most\\[1pt]
     $C(\beta^\alpha\log R)^{1/\alpha}+CR^{-1/\alpha}$.};
  \node[box] (R1) at (\xR,0.1) {\textbf{Section~\ref{sec:blocks}, Lemma~\ref{lem:step1}.}
     $u_R(t)-\sum_kW_{k,R}(t)\to0$ in $\mathbb L^1(\Pp)$, with independent $W_{k,R}(t)$.};
  \node[box] (R3) at (\xR,-2.2) {\textbf{Tail criterion \eqref{eq:array-tail}.} Convergence forces\\
     $\sum_k\Pp\big(W_{k,R}(t)>\theta\big)$\\ \quad$\to2^dt\,\theta^{-\alpha}$.};
  \node[box] (R4) at (\xR,-4.8) {\textbf{Section~\ref{sec:pairs}, Proposition~\ref{prop:pairs}.}
     A pair of atoms with marks above $1$ bounds $\int_Bu(t,x)\,\mathrm dx$ from below; the expected number of such pairs is at least $c\,\beta^\alpha\log R$.};
  \node[box,contra,thick,text=black] (R5) at (\xR,-7.15) {\textbf{Proposition~\ref{prop:unbounded}.}
     $\sum_k\Pp\big(W_{k,R}(t)>\theta\big)\to\infty$:\\ \textcolor{red!70!black}{\textbf{contradiction}} with \eqref{eq:array-tail}.\\
     Hence $\limsup_R\beta_R^\alpha\log R<\infty$.};
  \node[box,direct,thick,text=black] (B1) at (\xR,-9.55) {\textbf{Lemmas~\ref{lem:bounded-lambda}, \ref{lem:ui}.}\\
     $c\,\beta_R^\alpha\log R\le\E[|u_R(t)|]-\E[|Z_t|]$\\ \quad$+\,CR^{-1/2}$;\\
     $u_R(t)$ is uniformly integrable.};
  \node[box,direct,thick,text=black] (B2) at (\xR,\yf) {\textbf{Proposition~\ref{prop:direct-necessity}.}
     $\E[|u_R(t)|]\to\E[|Z_t|]$, hence\\ $\beta_R^\alpha\log R\to0$.};
  \draw[flow] (L1)--(L2); \draw[flow] (L2)--(L3); \draw[flow] (L3)--(L4); \draw[flow] (L4)--(L5);
  \draw[flow] (L5)--node[above,font=\scriptsize]{if}(T);
  \draw[flow,contra] (R1)--(R3);
  \draw[flow,contra] (R4)--(R5);
  \draw[flow,contra] (R3.east)--++(0.4,0)|-([yshift=6pt]R5.east);
  \draw[flow,direct] ([yshift=-6pt]R5.east)--++(0.8,0)|-(B2.east);
  \draw[flow] (B1)--(B2);
  \draw[flow,contra] (R5.west)--++(-0.45,0)|-([yshift=5pt]T.east);
  \draw[flow,direct] ([yshift=-5pt]B2.west)--([yshift=-5pt]T.east);
  \node[font=\scriptsize,above] at ([xshift=0.55cm,yshift=5pt]T.east) {only if};
  \draw[use] (C3)--(C4);
  \draw[use] ([yshift=3pt]C2.west)--++(-0.35,0)|-([yshift=8pt]C4.west);
  \draw[use] ([yshift=-4pt]C4.west)--([yshift=-4pt]L2.east);
  \draw[use] ([yshift=6pt]C6.west)--++(-0.7,0)|-([yshift=-12pt]L2.east);
  \draw[use] ([yshift=-4pt]C6.west)--([yshift=-4pt]L3.east);
  \draw[use] (C5.west)--(L4.east);
  \draw[use] (C2.east)--++(0.35,0)|-([yshift=5pt]R4.west);
  \draw[use] (C3.east)--++(0.7,0)|-([yshift=-5pt]R4.west);
  \draw[use] ([yshift=-14pt]C4.east)--++(0.95,0)|-([yshift=4pt]B1.west);
  \draw[use] (C6.east)--++(0.3,0)|-([yshift=-4pt]B1.west);
  \node[contra,align=flush left,text width=4.75cm,anchor=south west,inner sep=2pt] at ([xshift=0pt,yshift=3pt]R1.north west)
    {\textbf{Case} $\limsup_R\beta_R^\alpha\log R=\infty$,\\ \textbf{by contradiction:} assume\\ convergence and $\beta_{R_n}^\alpha\log R_n\to\infty$.};
  \node[direct,align=flush left,text width=4.9cm,anchor=south west,inner sep=2pt] at ([xshift=0pt,yshift=1.35cm]R1.north west)
    {\textbf{Case} $\limsup_R\beta_R^\alpha\log R<\infty$,\\ including $\beta_R^\alpha\log R\to\lambda\in(0,\infty)$:\\ \textbf{direct proof.}};
  \draw[flow] (0.3,0.75)--(1.2,0.75) node[right,font=\scriptsize]{order of the proof};
  \draw[use] (0.3,0.25)--(1.2,0.25) node[right,font=\scriptsize]{is used in};
  \draw[flow,contra] (0.3,-0.25)--(1.2,-0.25) node[right,font=\scriptsize,text=black]{proof by contradiction};
  \draw[flow,direct] (0.3,-0.75)--(1.2,-0.75) node[right,font=\scriptsize,text=black]{direct proof};
\end{tikzpicture}
\caption{Structure of the proof of the equivalence in Theorem~\ref{thm:main}. Shaded boxes are results of Section~\ref{sec:prelim}; the hatched box is from Appendix~\ref{sec:tools}. The right column contains the two proofs of the necessity, one for each of the two cases stated at its top. Red arrows: the proof of Proposition~\ref{prop:unbounded}, which is by contradiction; it starts from the assumption written in red and ends with the contradiction between \eqref{eq:array-tail} and Proposition~\ref{prop:pairs}. The two boxes with blue border are the direct proof of Proposition~\ref{prop:direct-necessity}, given in Section~\ref{sec:direct-necessity} with the estimates of Section~\ref{sec:wasserstein}. The blue arrows: Proposition~\ref{prop:unbounded} gives $\limsup_R\beta_R^\alpha\log R<\infty$, the hypothesis of Proposition~\ref{prop:direct-necessity}, which gives the necessity. The factor $\log R$ enters the proof of sufficiency through Proposition~\ref{prop:alpha}, and the proof of necessity through the pairs of atoms counted in \eqref{eq:two-atoms} and through the lower bound \eqref{eq:abs-moment-lower}.}
\label{fig:proof-structure}
\end{figure}
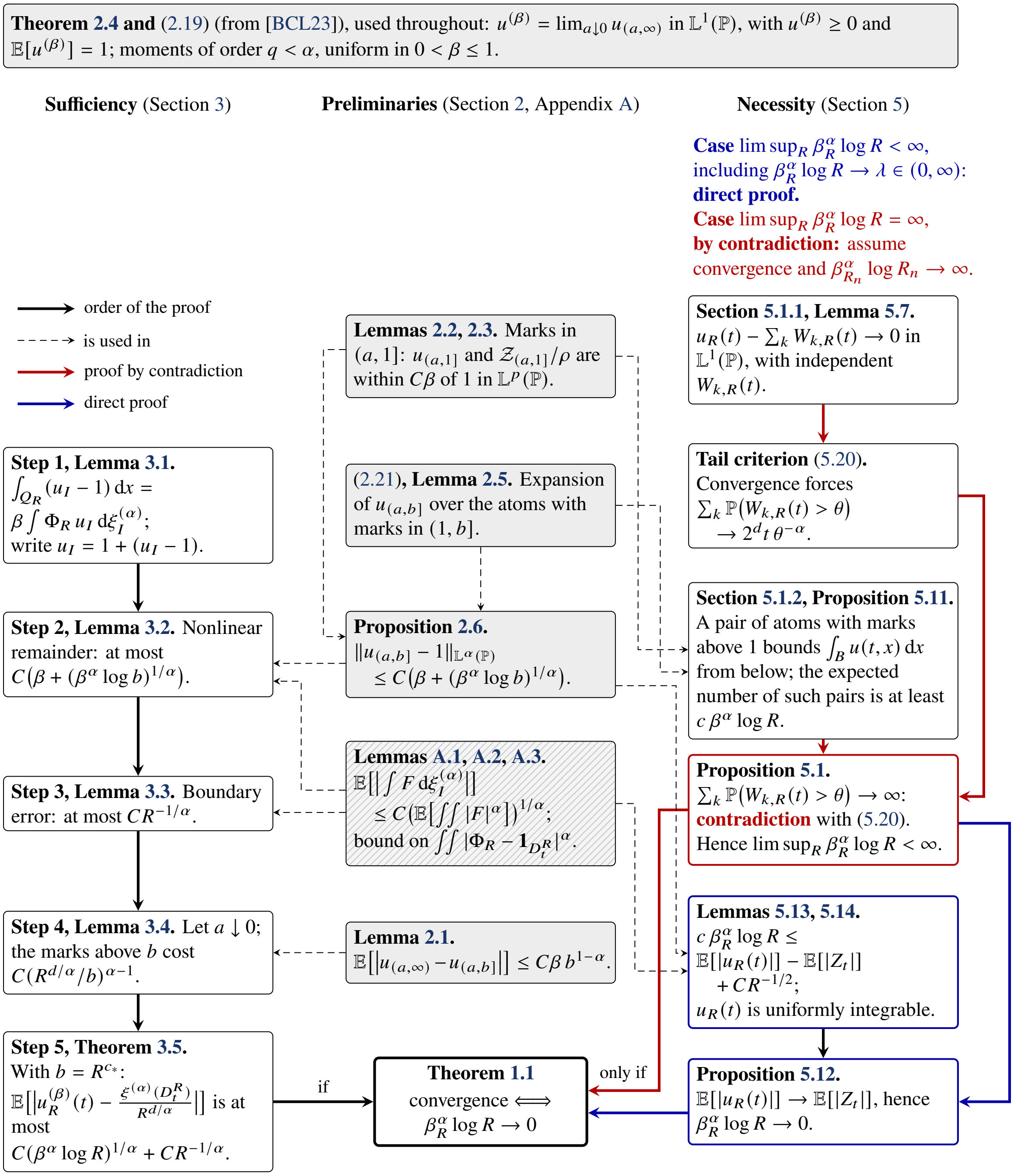

\paragraph{Idea of the proof.} By \eqref{eq:window-law}, $R^{-d/\alpha}\xi^{(\alpha)}(D_t^R)$ has the law of $Z_t=\xi^{(\alpha)}(D_t^1)$ for every $R$. Theorem~\ref{thm:main} says that $u_R(t)$ has the same limit law as $R^{-d/\alpha}\xi^{(\alpha)}(D_t^R)$ if and only if $\beta_R^\alpha\log R\to0$, and \eqref{eq:main-wasserstein} bounds the Wasserstein-$1$ distance between the laws of $u_R(t)$ and $Z_t$. The limit $Z_t$ is a totally skewed $\alpha$-stable random variable.

Replacing $u$ by $1$ on the right-hand side of \eqref{eq:mild} gives
\[
u(t,x)-1\approx\beta\int_0^t\!\int_{\R^d}\rho_{t-s}(x-y)\,\xi^{(\alpha)}(\mathrm ds,\mathrm dy).
\]
Integrating over $x\in[-R,R]^d$ then gives $\beta\,\xi^{(\alpha)}(D_t^R)$, up to an error coming from the points $y$ at distance of order $\sqrt t$ from the boundary of $[-R,R]^d$. Theorem~\ref{thm:quant} bounds the difference between $u_R(t)$ and $R^{-d/\alpha}\xi^{(\alpha)}(D_t^R)$ in $\mathbb{L}^1(\Pp)$ by a constant times $(\beta_R^\alpha\log R)^{1/\alpha}+R^{-1/\alpha}$. The Wasserstein bound \eqref{eq:main-wasserstein}, of order $\beta_R^\alpha\log R+R^{-1}$, is smaller. By the Kantorovich--Rubinstein formula \cite[Theorem~1.14]{Vil03}, $d_{\mathbb W}(u_R(t),Z_t)$ is the supremum of $|\E[f(u_R(t))]-\E[f(Z_t)]|$ over $1$-Lipschitz $f$.
The proof bounds this difference using the semigroup of the L\'evy process with L\'evy measure $\nu_\alpha$ and the Mecke formula \cite[Theorem~4.4]{LP}. With $\Phi_R$ as in \eqref{eq:PhiR}, the variable $R^{-d/\alpha}\int_0^t\int_{\R^d}\Phi_R(s,y)\,\xi^{(\alpha)}(\mathrm ds,\mathrm dy)$ has a stable law whose scale parameter differs from that of $Z_t$ by $O(R^{-1})$; this gives the term $R^{-1}$. For the lower bound in Theorem~\ref{thm:wasserstein-rates} we take $f(x)=|x|$ and keep, in the expansion \eqref{eq:large-positive}, the terms with one jump of size larger than $1$. The factor $\log R$ comes from the identity $\int_1^b z^\alpha\,\nu_\alpha(\mathrm dz)=\alpha\log b$, which the proof uses with $b$ a power of $R$, after removing the jumps larger than $b$. If $\beta_R^\alpha\log R$ is bounded and does not tend to zero, the same lower bound, applied to $\E[|u_R(t)|]-\E[|Z_t|]$, prevents convergence to the law of $Z_t$.
Suppose $\beta_{R_n}^\alpha\log R_n\to\infty$ along a sequence $R_n\to\infty$. We construct a tiling of $\R^d$ by cubes as in Figure~\ref{fig:blocks}.
For each cube we replace the noise outside it by an independent copy (see \cite[Section~4]{CJK13} for a related localization argument). The integrals over the shaded cubes then give a sum of independent random variables approximating $u_{R_n}(t)$ (see also \cite{BABM05,BAMR19,KKY26}).
If $u_{R_n}(t)$ converged in distribution to $Z_t$, the expected number of summands exceeding $\theta>0$ would tend to $2^dt\,\theta^{-\alpha}$ \cite[Theorem~15.28(i)]{Kal}.
By counting pairs of jumps larger than $1$ in the same cube, Proposition~\ref{prop:pairs} shows that this expected number tends to infinity.
Figure~\ref{fig:proof-structure} shows the structure of the proof of the equivalence.

\begin{remark}[Formal verification]\label{rem:formal}
The results of this work are checked by a formal verification in Lean~4, whose proofs differ in some details from the proofs given here, since Mathlib does not yet contain some of the general tools used here.
This Lean~4 companion formally proves $33$ of the $35$ numbered theorems, propositions, lemmas and corollaries, with the qualifications stated in Appendix~\ref{sec:formal}. At each fixed $t>0$ it constructs a jointly measurable version of the field $v$ defined by \eqref{eq:additive-mild}. For every such version, it proves the convergence in the \hyperlink{lean.additive}{unnumbered display for the spatial average} in Section~\ref{sec:context}.
Lemma~\ref{lem:localization} is proved in part. Lemma~\ref{lem:killed} lies outside this formal verification.
The margin links lead to the entries in Appendix~\ref{sec:formal}, which state the scope of each check.
The Lean proofs are in the repository \url{https://github.com/JuanJimenez961/stablePAM-lean}.
\end{remark}

\begin{remark}[Extension to non-centered L\'evy noise]\label{rem:noncentered}
Adding a constant drift to the noise in \eqref{eq:noise} gives a simple extension of the convergence in Theorem~\ref{thm:main}, since the two solutions differ by a deterministic factor. Let $1<\alpha<\min(2,1+2/d)$ and put $\mu_\alpha:=\int_1^\infty z\,\nu_\alpha(\mathrm dz)=\alpha/(\alpha-1)$. Compensating only the jumps of size $z<1$ gives the non-centered stable noise
\[
\widehat\xi^{(\alpha)}(A):=\int_{A\times(0,1)}z\,\mathrm d\Nt
+\int_{A\times[1,\infty)}z\,\mathrm dN
=\xi^{(\alpha)}(A)+\mu_\alpha\leb(A),\qquad A\in\calB_b.
\]
Let $\widehat u^{(\beta)}$ be the solution of \eqref{eq:pam} driven by $\widehat\xi^{(\alpha)}$, with the same initial condition $1$. For solutions built from the same Poisson random measure, the normalization in \cite[(1.18), (1.27)]{BCL23} gives
\[
\widehat u^{(\beta)}(t,x)=e^{\beta\mu_\alpha t}u^{(\beta)}(t,x),
\qquad \E[\widehat u^{(\beta)}(t,x)]=e^{\beta\mu_\alpha t}.
\]

Fix $t>0$. If $\beta_R>0$ and $\beta_R^\alpha\log R\to0$, then $e^{\beta_R\mu_\alpha t}\to1$. The centering identity and Theorem~\ref{thm:main} therefore give
\[
\frac{1}{\beta_R R^{d/\alpha}}\int_{Q_R}
\big(\widehat u^{(\beta_R)}(t,x)-e^{\beta_R\mu_\alpha t}\big)\,\mathrm dx
\ \overset{d}{\Longrightarrow}\
\xi^{(\alpha)}\big((0,t)\times[-1,1]^d\big).
\]
\end{remark}

\emph{Vanishing $\beta_R$ and intermediate disorder.} Letting $\beta_R\to0$ as $R\to\infty$ is motivated by the intermediate-disorder limits of directed polymers. There the inverse temperature, which plays the role of $\beta$, tends to zero as the polymer length $n$ grows, at the rate for which the rescaled partition function has a nondegenerate random limit. Alberts, Khanin and Quastel \cite{AKQ14} prove such a limit for $(1+1)$-dimensional polymers under exponential moment assumptions on the disorder: the inverse temperature is of order $n^{-1/4}$, and the limit is given by the stochastic heat equation with Gaussian space-time white noise. Dey and Zygouras \cite{DZ16} study high-temperature limits for heavy-tailed disorder and find limits that depend on the tail exponent. Berger and Lacoin construct the continuum directed polymer in L\'evy noise \cite{BL22} and obtain it as an intermediate-disorder limit of discrete polymers with power-law disorder \cite{BL21}. Here the time $t$ is fixed and the solution is integrated over $[-R,R]^d$. We determine how fast $\beta_R$ must decrease for $u_R(t)$ to have the same limit as $R^{-d/\alpha}\xi^{(\alpha)}(D_t^R)$.

A logarithm also appears for Gaussian disorder in dimension two. Caravenna, Sun and Zygouras \cite{CSZ17} study two-dimensional directed polymers of length $n$ at inverse temperature $\hat\beta$ divided by the square root of the expected number of meetings, up to time $n$, of two independent random walks; this number grows logarithmically with $n$. The partition function converges in distribution to a log-normal random variable if $\hat\beta<1$ and to $0$ if $\hat\beta\ge1$, and they prove the same dichotomy for the two-dimensional stochastic heat equation with mollified Gaussian noise. In \cite[Theorem~1.1]{CSZ23}, they construct the critical two-dimensional stochastic heat flow as the limit of the diffusively rescaled partition functions, viewed as random measures, when the inverse temperature satisfies condition~(1.11) in \cite{CSZ23}. In Theorem~\ref{thm:main} the logarithm comes from $\int_1^bz^\alpha\,\nu_\alpha(\mathrm dz)=\alpha\log b$, and the limit of $u_R(t)$ is $Z_t$ if and only if $\beta_R=o\big((\log R)^{-1/\alpha}\big)$.

\emph{Comparison with the finite-variance results.} The central limit theorems of \cite{BLW26,BZ24,BZ26,HNV20} are stated for fixed coefficients and have the normalization $R^{1/2}$ in dimension one. Theorem~\ref{thm:main} allows any bounded positive $\beta_R$, with normalization $\beta_RR^{d/\alpha}$, and the condition $\beta_R^\alpha\log R\to0$ is necessary and sufficient for $u_R(t)$ to converge in distribution to $Z_t$.
For fixed $\beta$, a limit theorem for the spatial average is open; see Open question~\ref{q:fixed-beta} in Section~\ref{sec:open}.

\subsection{Notation}\label{sec:notation}

\paragraph{Moment spaces.} For $1\le q<\infty$, $\mathbb{L}^q(\Pp)$ denotes the space of real random variables $X$ such that $\E[|X|^q]<\infty$, identified up to almost-sure equality, with norm
\[
\|X\|_{\mathbb{L}^q(\Pp)}:=\big(\E[|X|^q]\big)^{1/q}.
\]
In particular, $\mathbb{L}^1(\Pp)$ is the space of integrable random variables and $\|X\|_{\mathbb{L}^1(\Pp)}=\E[|X|]$. We omit the probability measure when it is understood.

\paragraph{Predictability.} Let $(\Fil_t)_{t\ge0}$ be the usual augmentation of the filtration generated by $N$, that is, of
\[
\sigma\big(N(A):\ A\subset(0,t]\times\R^d\times(0,\infty)\ \text{Borel}\big),\qquad t\ge0 .
\]
Let $\calP_0$ be the predictable $\sigma$-field on $\Omega\times[0,\infty)$, generated by the left-continuous $(\Fil_t)$-adapted processes.
The predictable $\sigma$-field on $\Omega\times[0,\infty)\times\R^d$ is
\[
\calP:=\calP_0\otimes\mathcal B(\R^d).
\]
We also write $\calP$ for the collection of $\calP$-measurable random fields $H(\omega,s,y)$, and for such $H$ we write $H\in\calP$.
For a random function $G(\omega,s,y,z)$, we write $G\in\calP$ if $G$ is $\calP\otimes\mathcal B((0,\infty))$-measurable; see \cite{CK15,Ch17}.

\paragraph{Parameters.} Throughout, $t>0$ is fixed and $p$ is the exponent fixed in \eqref{eq:p-choice}. Constants depend only on $d,\alpha,p,t$ unless we say otherwise. We write $u^{(\beta)}$ for the solution in Theorem~\ref{thm:existence}, and simply $u$ when $\beta$ is fixed.

\paragraph{Atoms and marks.} Denote the atoms of $N$ by $\mathbf e_i=(\tau_i,\eta_i,\zeta_i)$, $i\in\mathbb N$. We call $\tau_i$, $\eta_i$ and $\zeta_i$ the time, the position and the mark of the atom $\mathbf e_i$. A jump of size $z$ means an atom with mark $z$. For a Borel set $I\subset(0,\infty)$ and $q>0$, set
\[
m_I^{(q)}:=\beta^q\int_I z^q\,\nu_\alpha(\mathrm dz),\qquad m_I:=m_I^{(1)}.
\]
Recall that $\nu_\alpha([s,\infty))=s^{-\alpha}$ for $s>0$.

\paragraph{The set $D_t^R$ and the function $\Phi_R$.} For $R>0$, $\leb(D_t^R)=2^dR^dt$. Let
\[
A_R:=\beta R^{d/\alpha},\qquad\text{so that}\qquad
u_R^{(\beta)}(t)=\frac1{A_R}\int_{Q_R}\big(u^{(\beta)}(t,x)-1\big)\,\mathrm dx
\]
in the notation of Theorem~\ref{thm:wasserstein-rates}, and let
\begin{equation}\label{eq:PhiR}
\Phi_R(s,y):=
\begin{cases}
(\rho_{t-s}*\one_{Q_R})(y),&0<s<t,\\
0,&\text{otherwise}
\end{cases}
\end{equation}
for $(s,y)\in(0,\infty)\times\R^d$. It satisfies
\[
0\le\Phi_R\le1,\qquad\int_0^\infty\!\!\int_{\R^d}\Phi_R(s,y)\,\mathrm dy\,\mathrm ds=\leb(D_t^R).
\]
For $\beta=\beta_R$, $u_R^{(\beta_R)}(t)$ is the variable $u_R(t)$ of Theorem~\ref{thm:main}.

\subsection{Open questions and future directions}\label{sec:open}

Gaussian white noise and stable noises, under the adaptedness conditions of \cite[Definition~2.1]{CK15} and \cite[Section~2]{Cho17b}, are L\'evy bases (see also \cite{RR89} and \cite[Section~3.3]{ST94}), a large class of space-time noises that behave in time as semimartingales \cite{CK15}. From this perspective, the limit theorems for spatial fluctuations are understood only within the $\mathbb L^2$ theory of random measures, that is, for noises with finite variance \cite{BLW26,BZ24,BZ26,HNV20}, and the results of this paper are a first advance for a stable noise. Most of the class remains unexplored, for example stable noises with jumps of both signs, stable noises with $\alpha\le1$, and noises with heavy tails that are not stable. We list some open questions.

\begin{question}[Fixed $\beta$]\label{q:fixed-beta}
Corollary~\ref{cor:spatial-lln} gives the law of large numbers for each fixed $0<\beta\le1$. Fix $\beta>0$. By Proposition~\ref{prop:unbounded}, $u_R^{(\beta)}(t)$ does not converge in distribution to $Z_t$. Is there a normalization $a_R\to\infty$ such that
\[
\frac1{a_R}\int_{Q_R}\big(u^{(\beta)}(t,x)-1\big)\,\mathrm dx
\]
converges in distribution, as $R\to\infty$, to a nondegenerate limit? Is this limit $\alpha$-stable, or at least heavy-tailed? In the proof of Proposition~\ref{prop:pairs}, pairs of atoms with marks larger than $1$ contribute to this integral at the scale $\beta R^{d/\alpha}$, and the expected number of such pairs is at least of order $\log R$.
\end{question}

\begin{question}[Other noises]\label{q:other-noises}
Does Theorem~\ref{thm:main} hold for centered $\alpha$-stable space-time white noise with jumps of both signs? For positive $\alpha$-stable space-time white noise with $0<\alpha<1$, does the same criterion for convergence in distribution hold?
The difficulty arises already for symmetric noise. Balan and Jim\'enez \cite{BJ25} give a series representation in that case, but individual terms can have either sign. For $1<\alpha<2$, Gomez \cite[Theorems~2.3 and~4.2]{Gom26} gives moment estimates for multiple integrals with respect to stable noises with jumps of both signs.
These results suggest a possible extension of Theorem~\ref{thm:main} to noise with jumps of both signs. Section~\ref{sec:necessity} proves that convergence in distribution of $u_R(t)$ to $Z_t$ requires $\beta_R^\alpha\log R\to0$. To rule out subsequences along which $\beta_R^\alpha\log R\to\infty$, Section~\ref{sec:pairs} uses the lower bound in Lemma~\ref{lem:atoms}. Since the jump sizes are positive and the heat kernels are nonnegative, the spatial integral is at least the contribution from any one pair of large jumps. With jumps of both signs, the other terms can reduce the sum below the contribution from that pair.
\end{question}

\begin{question}[The critical regime]
If $\beta_R^\alpha\log R\to\lambda\in(0,\infty)$, Theorem~\ref{thm:main} shows that $u_R(t)$ does not converge in distribution to $Z_t$. By Lemma~\ref{lem:ui}, the variables $u_R(t)$ are uniformly integrable, so they have limits in distribution along subsequences, and by Lemma~\ref{lem:bounded-lambda}(ii) every such limit $Y$ satisfies $\E[|Y|]\ge\E[|Z_t|]+c\lambda$. We do not know whether $u_R(t)$ converges in distribution in this regime, nor how the limit depends on $\lambda$.
\end{question}

\begin{question}[Rates of convergence]
Fix $0<m\le M<\infty$ and suppose that $m/R\le\beta_R^\alpha\log R\le M/R$ for all sufficiently large $R$. By \eqref{eq:wasserstein-two-sided}, $d_{\mathbb W}(u_R(t),Z_t)\le C/R$ for some $C>0$. Is there a constant $c=c(d,\alpha,t,m,M)>0$ such that $d_{\mathbb W}(u_R(t),Z_t)\ge c/R$ for all sufficiently large $R$? When $\beta_R^\alpha\log R\to0$, what is the sharp rate of decay of the Kolmogorov distance $\sup_{x\in\R}\big|\Pp(u_R(t)\le x)-\Pp(Z_t\le x)\big|$?
\end{question}

\begin{question}[Functional convergence]
Corollary~\ref{cor:finite-dimensional} gives the convergence of the finite-dimensional distributions of $t\mapsto u_R(t)$ to those of the $\alpha$-stable L\'evy process $(Z_t)_{t\ge0}$. Convergence of the processes in a Skorokhod topology would be the stable counterpart of the functional central limit theorem \cite[Theorem~1.2]{HNV20}, and is open.
\end{question}

\begin{question}[Nonlinear coefficients]
The proofs use that the equation \eqref{eq:pam} is linear in $u$, through the series \eqref{eq:cutoff-series} and \eqref{eq:green-series} over the atoms of $N$. For $\partial_tu=\frac12\Delta u+\sigma(u)\,\xi^{(\alpha)}$ with a Lipschitz coefficient $\sigma$ there is no such series. The stable counterpart of \cite[Theorem~1.1]{HNV20} for this equation is open.
\end{question}

\begin{question}[The wave equation]
For the one-dimensional hyperbolic Anderson model $\partial_t^2u=\partial_x^2u+\beta u\,\xi^{(\alpha)}$ with $u(0,\cdot)\equiv1$ and $\partial_tu(0,\cdot)\equiv0$, which is the stable counterpart of the model in \cite{BZ24}, the fundamental solution $\frac12\one_{\{|x|<t\}}$ is bounded and supported in the light cone. It is natural to ask whether $\beta_R^\alpha\log R\to0$ is still the condition for the stable limit.
\end{question}

\subsection*{Acknowledgments}
The authors are grateful to Le Chen for his help with Lean and for recommending \texttt{lean-pkg} (\url{https://github.com/lean-pkg/lean-pkg}).
Juan J. Jim\'enez was supported in part by National Science Foundation grant DMS-2246850 and NSF CAREER grant DMS-2443823.

\bigskip
\emph{Use of artificial intelligence.}
Juan J. Jim\'enez and Barkat Mian used AI tools to explore proof arguments and to revise the exposition of this paper.
The authors elaborated and wrote the ideas and proofs with the support of AI tools, and verified all details of the AI output.
AI tools also assisted in writing the Lean formalization under the authors' direction.
AI tools also assisted in preparing the diagrams, the figures and the simulation in Figure~\ref{fig:stable-paths}, which the authors verified.
The authors are responsible for the mathematical claims and their presentation.

\section{Preliminaries}\label{sec:prelim}

The existence and the construction of the solution $u^{(\beta)}$ of \eqref{eq:pam} are based on the work of Berger, Chong and Lacoin \cite{BCL23}, which builds on the continuum directed polymer of Berger and Lacoin \cite{BL22}. In this section we recall this construction in the form used in our proofs. It follows the cut-off technique of \cite{BCL23}: the solution is first constructed for the noise $\xi_I^{(\alpha)}$ with jump sizes in $I=(a,b]$ or $I=(a,\infty)$, and $u^{(\beta)}$ is obtained by letting $a\downarrow0$ \cite[Theorem~2.1]{BCL23}. Section~\ref{sec:cutoff} introduces the solution $u_I$ of the equation driven by $\xi_I^{(\alpha)}$, and Section~\ref{sec:green} its point-to-point partition function $\mathcal Z_I$. Their series \eqref{eq:cutoff-series} and \eqref{eq:green-series} over the atoms of $N$ are those of \cite[(1.18), (1.20), and (1.27)]{BCL23}, and the composition identity \eqref{eq:green-composition} is from \cite[proof of Proposition~2.10(ii)]{BCL23}. Section~\ref{sec:existence} states the existence of $u^{(\beta)}$, Theorem~\ref{thm:existence}, which is \cite[Theorems~2.1, 2.6, and~2.8]{BCL23}. Section~\ref{sec:moments} contains the moment bounds \eqref{eq:moments-uniform}, from \cite[Corollary~6.5 and Lemma~5.2]{BCL23}, and the expansion \eqref{eq:large-positive} over the jumps of size larger than $1$, from \cite[(7.1)]{BCL23}.

\subsection{Cut-off solutions}\label{sec:cutoff}

Fix $\beta>0$ and deterministic cut-offs $0<a<b\le\infty$. Set $I=(a,b]$ when $b<\infty$ and $I=(a,\infty)$ when $b=\infty$, and define
\[
\xi_I^{(\alpha)}(A):=\int_{A\times I}z\,\Nt(\mathrm dr,\mathrm dy,\mathrm dz),\qquad A\in\calB_b.
\]
Since $a>0$ and $\alpha>1$,
\[
m_I=\frac{\alpha\beta}{\alpha-1}\big(a^{1-\alpha}-b^{1-\alpha}\big)<\infty,
\]
where $b^{1-\alpha}=0$ when $b=\infty$.

Since $a>0$, the expected number of atoms $\mathbf e_i$ with $(\tau_i,\eta_i)\in A$ and $\zeta_i\in I$ is $\leb(A)\,\nu_\alpha(I)<\infty$ for every $A\in\calB_b$. Hence, almost surely, $\beta\,\xi_I^{(\alpha)}$ is the signed measure
\begin{equation}\label{eq:signed-measure}
\beta\,\xi_I^{(\alpha)}(\mathrm ds,\mathrm dy)=\sum_{i:\,\zeta_i\in I}\beta\zeta_i\,\delta_{(\tau_i,\eta_i)}(\mathrm ds,\mathrm dy)-m_I\,\mathrm ds\,\mathrm dy\qquad\text{on }\calB_b,
\end{equation}
where $\delta_{(s,y)}$ is the delta distribution at $(s,y)$. Because $\xi_I^{(\alpha)}$ is a signed measure, the equation driven by $\xi_I^{(\alpha)}$ can be solved pathwise. This is the key point of the truncation approach of \cite[Section~1.3]{BCL23}, and it gives the series \eqref{eq:cutoff-series} and \eqref{eq:green-series} below: the factors $\beta\zeta_{i_j}$ come from the delta distributions in \eqref{eq:signed-measure} and the factors $e^{-m_Ir}$ and $e^{-m_I(t-s)}$ from the term $-m_I\,\mathrm ds\,\mathrm dy$.

Fix $T>0$ and $\theta>2m_I$. For $H\in\calP$, write
\[
\|H\|_{\theta,1}:=\sup_{0\le r\le T,\,x\in\R^d}e^{-\theta r}\E[|H(r,x)|].
\]
For $\|H\|_{\theta,1}<\infty$, set
\[
(\mathcal T_IH)(r,x):=\beta\int_{(0,r)\times\R^d\times I}
\rho_{r-v}(x-w)H(v,w)z\,\Nt(\mathrm dv,\mathrm dw,\mathrm dz).
\]
The integrals of $\beta\rho_{r-v}(x-w)H(v,w)z$ against $N$ and against $\mu$ over $(0,r)\times\R^d\times I$ are absolutely integrable. Restricting the spatial variables to bounded boxes and requiring $r-v>\varepsilon$ gives jointly measurable, left-continuous adapted approximations. These converge in $\mathbb{L}^1(\Pp)$, uniformly on compact sets of $(r,x)$, so along a subsequence with summable errors we get a predictable version of $\mathcal T_IH$.

For $H,G\in\calP$ of finite norm, predictable compensation, that is, $\E\bigl[\int G\,\mathrm dN\bigr]=\E\bigl[\int G\,\mathrm d\mu\bigr]$ for nonnegative predictable $G$, and $\int_{\R^d}\rho_v(w)\,\mathrm dw=1$ give
\[
\|\mathcal T_IH-\mathcal T_IG\|_{\theta,1}
\le\frac{2m_I}{\theta}\|H-G\|_{\theta,1}.
\]
Thus the Picard iterates $u_{I,0}=1$ and $u_{I,n+1}=1+\mathcal T_Iu_{I,n}$ converge in this norm. Their summable increments give a predictable limit $u_I$, which satisfies, for each fixed $0\le t\le T$ and $x\in\R^d$, almost surely,
\begin{equation}\label{eq:cutoff-mild}
\LeanMarkDisplay{eq:cutoff-mild}{Covered}u_I(t,x)=1+\beta\int_0^t\int_{\R^d}\rho_{t-r}(x-w)\,u_I(r,w)\,\xi_I^{(\alpha)}(\mathrm dr,\mathrm dw),
\end{equation}
with initial condition $u_I(0,x)=1$. The bound on $\|\mathcal T_IH-\mathcal T_IG\|_{\theta,1}$ gives uniqueness up to modification among predictable solutions whose first absolute moment is bounded on $[0,T]\times\R^d$. For $T=1,2,\ldots$, these solutions agree up to modification on common time intervals and define a predictable solution for all $t\ge0$. We call $u_I$ the cut-off solution with marks in $I$. In particular, $u_{(a,b]}$ solves \eqref{eq:cutoff-mild} with the compensated jumps of sizes $a<z\le b$.

For $n\ge1$, write $\boldsymbol{i}=(i_1,\ldots,i_n)\in\mathbb N^n$ for an ordered tuple of indices. For $r\ge0$, let
\begin{equation}\label{eq:Lambda}
\Lambda_n^I(r):=\big\{\boldsymbol{i}\in\mathbb N^n:
0<\tau_{i_1}<\cdots<\tau_{i_n}<r,\ \zeta_{i_j}\in I\text{ for }1\le j\le n\big\}.
\end{equation}
For $\boldsymbol i\in\Lambda_n^I(r)$ we call the atoms $\mathbf e_{i_1},\ldots,\mathbf e_{i_n}$ a chain. We set $\Lambda_0^I(r)=\{\emptyset\}$. For initial condition $1$ and the compensated noise restricted to $I$, \cite[(1.18), (1.20), and (1.27)]{BCL23} give, for every fixed $r\ge0$ and $x\in\R^d$,
\begin{equation}\label{eq:cutoff-series}
u_I(r,x)=e^{-m_Ir}\sum_{n=0}^\infty\;
\sum_{\boldsymbol{i}\in\Lambda_n^I(r)}
\prod_{j=1}^n\Big[\beta \zeta_{i_j}\,
\rho_{\tau_{i_{j+1}}-\tau_{i_j}}(\eta_{i_{j+1}}-\eta_{i_j})\Big]\qquad\Pp\text{-a.s.},
\end{equation}
where $(\tau_{i_{n+1}},\eta_{i_{n+1}})=(r,x)$ and the term $n=0$ is $1$. We use the predictable version given by this series, set equal to zero wherever the series is infinite. By the series \eqref{eq:cutoff-series}, $u_I$ solves \eqref{eq:cutoff-mild} pathwise, with the integral in \eqref{eq:cutoff-mild} being the integral with respect to $\xi_I^{(\alpha)}$, obtained by dividing \eqref{eq:signed-measure} by $\beta$: for each $t>0$ and $x\in\R^d$, the integrand is integrable with respect to the total variation $|\xi_I^{(\alpha)}|$,
\[
\int_0^t\!\!\int_{\R^d}\rho_{t-r}(x-w)\,u_I(r,w)\,|\xi_I^{(\alpha)}|(\mathrm dr,\mathrm dw)<\infty\qquad\Pp\text{-a.s.}
\]

By the Mecke formula \cite[Theorem~4.4]{LP}, the inner sum with $n$ atoms has mean $(m_Ir)^n/n!$, and therefore
\[
\E[u_I(r,x)]=e^{-m_Ir}\sum_{n=0}^\infty\frac{(m_Ir)^n}{n!}=1,\qquad r\ge0,\ x\in\R^d.
\]
Every term is nonnegative and uses only atoms in $(0,r)\times\R^d\times I$. Spatial shifts of the atoms shift the series, and the intensity $\mu$ is invariant under these shifts, so $u_I(r,\cdot)$ is stationary in space. All cut-off solutions are constructed from the same $N$ by \eqref{eq:cutoff-series}.

\LeanMark{lem:cutoff-delete}{Covered}
\begin{lemma}\label{lem:cutoff-delete}
Let $0<a<b<\infty$ and $\beta>0$. For every fixed $r\ge0$ and $x\in\R^d$, almost surely,
\[
u_{(a,\infty)}(r,x)\ge e^{-r m_{(b,\infty)}}u_{(a,b]}(r,x).
\]
Moreover,
\begin{equation}\label{eq:cutoff-delete}
\E\bigl[\big|u_{(a,\infty)}(r,x)-u_{(a,b]}(r,x)\big|\bigr]
\le2\big(1-e^{-r m_{(b,\infty)}}\big)
\le\frac{2\alpha\beta r}{\alpha-1}b^{1-\alpha}.
\end{equation}
\end{lemma}

\begin{proof}
Keep in the series for $u_{(a,\infty)}$ only the terms whose marks belong to $(a,b]$. All terms are nonnegative, and $m_{(a,\infty)}=m_{(a,b]}+m_{(b,\infty)}$, so the first inequality of Lemma~\ref{lem:cutoff-delete} follows. Put
\[
V:=u_{(a,\infty)}(r,x)-e^{-r m_{(b,\infty)}}u_{(a,b]}(r,x)\ge0.
\]
Both cut-off solutions have mean one. Hence $\E[V]=1-e^{-r m_{(b,\infty)}}$, and
\[
\big|u_{(a,\infty)}(r,x)-u_{(a,b]}(r,x)\big|
\le V+\big(1-e^{-r m_{(b,\infty)}}\big)u_{(a,b]}(r,x).
\]
Taking expectations proves \eqref{eq:cutoff-delete}, since $m_{(b,\infty)}=\alpha\beta b^{1-\alpha}/(\alpha-1)$.
\end{proof}

For the moment estimates, assume $1<\alpha<\min(2,1+2/d)$ and fix
\begin{equation}\label{eq:p-choice}
\alpha<p<\min(2,1+2/d).
\end{equation}

\LeanMark{lem:cutoff-small}{Covered}
\begin{lemma}\label{lem:cutoff-small}
For each $t>0$, there is a constant $C=C(d,\alpha,p,t)$ such that, for $0<\beta\le1$ and $0<a'<a<1$,
\begin{align}
\sup_{0\le r\le t,\,x\in\R^d}\|u_{(a,1]}(r,x)-1\|_{\mathbb{L}^p(\Pp)}
&\le C\beta,\label{eq:cutoff-small}\\
\sup_{0\le r\le t,\,x\in\R^d}\|u_{(a',1]}(r,x)-u_{(a,1]}(r,x)\|_{\mathbb{L}^p(\Pp)}
&\le C\beta a^{(p-\alpha)/p}.\label{eq:cutoff-cauchy}
\end{align}
In particular, $u_{(a,1]}$ converges in $\mathbb{L}^p(\Pp)$ as $a\downarrow0$, uniformly over $0\le r\le t$ and $x\in\R^d$.
\end{lemma}

\begin{proof}
The proof uses the point-to-point partition function $\mathcal Z_{(a,1]}(s,y;t,x)$: for fixed $s\ge0$ and $y\in\R^d$, it is the mild solution \eqref{eq:green-mild}, with $I=(a,1]$, of the equation driven by $\xi^{(\alpha)}_{(a,1]}$ and started at time $s$ from the delta distribution $\delta_y$. It also uses the bounds \eqref{eq:green-small} and \eqref{eq:green-cauchy} of Lemma~\ref{lem:green-small}, whose proof does not use the present lemma.

Fix $0<r\le t$ and $x\in\R^d$. By \eqref{eq:u-from-Z} with $I=(a,1]$,
\[
u_{(a,1]}(r,x)=\int_{\R^d}\mathcal Z_{(a,1]}(0,y;r,x)\,\mathrm dy .
\]
Since $\int_{\R^d}\rho_r(x-y)\,\mathrm dy=1$, Minkowski's inequality and \eqref{eq:green-small} with $T=t$ give
\[
\begin{aligned}
\|u_{(a,1]}(r,x)-1\|_{\mathbb L^p(\Pp)}
&\le\int_{\R^d}
\|\mathcal Z_{(a,1]}(0,y;r,x)-\rho_r(x-y)\|_{\mathbb L^p(\Pp)}
\,\mathrm dy\\
&\le C\beta\int_{\R^d}\rho_r(x-y)\,\mathrm dy=C\beta.
\end{aligned}
\]
In the same way, \eqref{eq:green-cauchy} with $T=t$ gives
\[
\begin{aligned}
\|u_{(a',1]}(r,x)-u_{(a,1]}(r,x)\|_{\mathbb L^p(\Pp)}
&\le\int_{\R^d}
\|\mathcal Z_{(a',1]}(0,y;r,x)-\mathcal Z_{(a,1]}(0,y;r,x)\|_{\mathbb L^p(\Pp)}
\,\mathrm dy\\
&\le C\beta a^{(p-\alpha)/p}.
\end{aligned}
\]
Both bounds are uniform over $0<r\le t$ and $x\in\R^d$, and at $r=0$ the differences vanish. The bound \eqref{eq:cutoff-cauchy} gives the convergence of $u_{(a,1]}$ as $a\downarrow0$.
\end{proof}

\subsection{The point-to-point partition function}\label{sec:green}

For fixed $s\ge0$ and $y\in\R^d$, the point-to-point partition function $\mathcal Z_I(s,y;t,x)$ is the mild solution of
\[
\begin{cases}
\left(\partial_t-\frac12\Delta_x\right)\mathcal Z_I(s,y;t,x)
=\beta\mathcal Z_I(s,y;t,x)\,\xi_I^{(\alpha)},
& t>s,\ x\in\R^d,\\[2mm]
\mathcal Z_I(s,y;s,\cdot)=\delta_y.
\end{cases}
\]
The initial condition is understood in the sense of measures, with $\delta_y$ the delta distribution at $y$. The mild formulation is
\begin{equation}\label{eq:green-mild}
\LeanMarkDisplay{eq:green-mild}{Covered}\begin{aligned}
\mathcal Z_I(s,y;t,x)
&=\rho_{t-s}(x-y)\\
&\quad+\beta\int_s^t\int_{\R^d}\rho_{t-r}(x-w)\,\mathcal Z_I(s,y;r,w)\,\xi_I^{(\alpha)}(\mathrm dr,\mathrm dw).
\end{aligned}
\end{equation}
Equations~\eqref{eq:cutoff-mild} and~\eqref{eq:green-mild} hold almost surely for each fixed choice of their space-time arguments, with predictable integrands. For a bounded nonnegative Borel function $f$, the mild solution with initial data $f$ at time $s$ is $\int_{\R^d}\mathcal Z_I(s,y;t,x)f(y)\,\mathrm dy$ \cite[(1.18)]{BCL23}. In particular,
\begin{equation}\label{eq:u-from-Z}
\LeanMarkDisplay{eq:u-from-Z}{Covered}u_I(t,x)=\int_{\R^d}\mathcal Z_I(0,y;t,x)\,\mathrm dy.
\end{equation}
For $0\le s<t$ and $n\ge1$, let
\[
\Lambda_n^I(s,t):=\big\{\boldsymbol{i}\in\mathbb N^n:
s<\tau_{i_1}<\cdots<\tau_{i_n}<t,\ \zeta_{i_j}\in I\text{ for }1\le j\le n\big\}.
\]
Set $\Lambda_0^I(s,t)=\{\emptyset\}$ and, for each tuple, $(\tau_{i_0},\eta_{i_0})=(s,y)$ and $(\tau_{i_{n+1}},\eta_{i_{n+1}})=(t,x)$. The representation in \cite[(1.20) and (1.27)]{BCL23}, with the L\'evy measure restricted to $I$, gives, for each fixed $0\le s<t$ and $x,y\in\R^d$,
\begin{equation}\label{eq:green-series}
\begin{aligned}
\mathcal Z_I(s,y;t,x)
&=e^{-m_I(t-s)}\sum_{n=0}^\infty\;\sum_{\boldsymbol{i}\in\Lambda_n^I(s,t)}
\Big(\prod_{j=1}^n\beta \zeta_{i_j}\Big)\\
&\qquad\times\prod_{j=0}^n
\rho_{\tau_{i_{j+1}}-\tau_{i_j}}(\eta_{i_{j+1}}-\eta_{i_j})\qquad\Pp\text{-a.s.}
\end{aligned}
\end{equation}
The empty product is $1$, so the $n=0$ summand is $\rho_{t-s}(x-y)$.
The fields $\mathcal Z_I$ and $u_I$ depend on $\beta$, but we do not write $\beta$ in the notation.
In \eqref{eq:u-from-Z}, \eqref{eq:green-composition} and \eqref{eq:green-propagation}, $\mathcal Z_I$ is the series \eqref{eq:green-series}, which is jointly measurable in $(\omega,s,y,t,x)$ because its terms are nonnegative.
In stochastic integrals, we use predictable versions of $\mathcal Z_I$ and $u_I$.

As in \cite[(1.19), (1.20), and the proof of Lemma~5.2]{BCL23}, for each fixed $0\le s<t$ and $x,y\in\R^d$,
\begin{equation}\label{eq:green-mean}
\LeanMarkDisplay{eq:green-mean}{Covered}\mathcal Z_I(s,y;t,x)\ge0\quad\Pp\text{-a.s.},\qquad
\E[\mathcal Z_I(s,y;t,x)]=\rho_{t-s}(x-y).
\end{equation}
The series \eqref{eq:green-series} uses only the restriction of $N$ to $(s,t)\times\R^d\times I$. Hence $\mathcal Z_I(s,y;t,x)$ and $\mathcal Z_I(s',y';t',x')$ are independent when the deterministic intervals $(s,t)$ and $(s',t')$ are disjoint.

The composition identity used in \cite[proof of Proposition~2.10(ii)]{BCL23} takes the following form: for fixed deterministic $0\le s<r<t$ and $x,y\in\R^d$,
\begin{equation}\label{eq:green-composition}
\LeanMarkDisplay{eq:green-composition}{Covered}\mathcal Z_I(s,y;t,x)
=\int_{\R^d}\mathcal Z_I(s,y;r,w)\mathcal Z_I(r,w;t,x)\,\mathrm dw
\qquad\Pp\text{-a.s.}
\end{equation}
For $\xi_I^{(\alpha)}$, this follows by splitting each tuple in \eqref{eq:green-series} at $r$ and using the heat semigroup identity. Integrating over the starting point, using \cite[(1.18)]{BCL23} and Tonelli's theorem, gives, for fixed $0<r<t$ and $x\in\R^d$,
\begin{equation}\label{eq:green-propagation}
\LeanMarkDisplay{eq:green-propagation}{Covered}u_I(t,x)=\int_{\R^d}u_I(r,w)\mathcal Z_I(r,w;t,x)\,\mathrm dw
\qquad\Pp\text{-a.s.}
\end{equation}

By \cite[Theorem~2.1]{BCL23}, applied to $\nu_\alpha$ restricted to $(0,1]$, the kernels $\mathcal Z_{(a,1]}(s,y;t,x)$ converge in $\mathbb{L}^p(\Pp)$ as $a\downarrow0$ for each fixed $s<t$ and $x,y\in\R^d$. We denote the limit by $\mathcal Z_{(0,1]}(s,y;t,x)$. Lemma~\ref{lem:green-small} gives estimates uniform in $a$ and $\beta$.

\LeanMark{lem:green-small}{Covered}
\begin{lemma}\label{lem:green-small}
For each $T>0$, there is a constant $C=C(d,\alpha,p,T)$ such that, for $0<\beta\le1$, $0<a'<a<1$, $0\le s<t\le s+T$, and $x,y\in\R^d$,
\begin{align}
\|\mathcal Z_{(a,1]}(s,y;t,x)-\rho_{t-s}(x-y)\|_{\mathbb{L}^p(\Pp)}
&\le C\beta\rho_{t-s}(x-y),\label{eq:green-small}\\
\|\mathcal Z_{(a',1]}(s,y;t,x)-\mathcal Z_{(a,1]}(s,y;t,x)\|_{\mathbb{L}^p(\Pp)}
&\le C\beta a^{(p-\alpha)/p}\rho_{t-s}(x-y).\label{eq:green-cauchy}
\end{align}
\end{lemma}

\begin{proof}
For an interval $J\subset(0,1]$ bounded away from zero, set $K_{J,0}(s,y;t,x)=\rho_{t-s}(x-y)$ and, for $n\ge0$, define
\[
K_{J,n+1}(s,y;t,x)
=\beta\int_s^t\int_{\R^d}\rho_{t-r}(x-w)K_{J,n}(s,y;r,w)\,\xi_J^{(\alpha)}(\mathrm dr,\mathrm dw).
\]
These are iterated stochastic integrals with predictable integrands. The compensated series in \cite[(1.28)]{BCL23} gives
\[
\mathcal Z_J(s,y;t,x)=\sum_{n=0}^\infty K_{J,n}(s,y;t,x)\qquad\Pp\text{-a.s.}
\]

Put $\gamma=1-d(p-1)/2>0$ and $h_p=p^{-d/2}(2\pi)^{-d(p-1)/2}$. Iterating \eqref{eq:cutoff-poisson-p}, using
\[
\rho_r(x)^p=h_pr^{\gamma-1}\rho_{r/p}(x),\qquad
\int_Jz^p\,\nu_\alpha(\mathrm dz)\le\frac{\alpha}{p-\alpha},
\]
and integrating the ordered time variables gives, for $0<t-s\le T$,
\begin{equation}\label{eq:green-series-moment}
\|K_{J,n}(s,y;t,x)\|_{\mathbb{L}^p(\Pp)}
\le\beta^n c_n(T)\rho_{t-s}(x-y),
\end{equation}
where
\begin{equation}\label{eq:cnT}
c_n(T):=\left[
\frac{\big(B_ph_p\alpha/(p-\alpha)\big)^n
\Gamma(\gamma)^{n+1}T^{n\gamma}}{\Gamma((n+1)\gamma)}
\right]^{1/p}.
\end{equation}
Stirling's formula gives $\sum_{n\ge1}n c_n(T)<\infty$. Thus the series converges in $\mathbb{L}^p(\Pp)$, and summing \eqref{eq:green-series-moment} over $n\ge1$ proves \eqref{eq:green-small}, since $\beta^n\le\beta$.

For $n\ge1$, the integral $K_{J,n}$ is linear in each of its $n$ integrators $\xi_J^{(\alpha)}$, so $K_{(a',1],n}-K_{(a,1],n}$ is a sum of $n$ iterated integrals. Each has one integration over the marks $(a',a]$; the remaining mark intervals are $(a,1]$ or $(a',1]$. Since
\[
\int_{(a',a]}z^p\,\nu_\alpha(\mathrm dz)
\le\frac{\alpha}{p-\alpha}a^{p-\alpha},
\]
the calculation that gave \eqref{eq:green-series-moment} and Minkowski's inequality give
\[
\|K_{(a',1],n}(s,y;t,x)-K_{(a,1],n}(s,y;t,x)\|_{\mathbb{L}^p(\Pp)}
\le n\beta^n c_n(T)a^{(p-\alpha)/p}\rho_{t-s}(x-y).
\]
Summing over $n\ge1$ proves \eqref{eq:green-cauchy}. Both estimates hold with $C=\sum_{n\ge1}n c_n(T)$.
\end{proof}

\subsection{Existence of the solution}\label{sec:existence}

We work with the solution of \cite[Theorems~2.1, 2.6, and~2.8]{BCL23} rather than the one of \cite{Ch17}. For $a>0$, each bounded region of $(0,\infty)\times\R^d$ contains finitely many atoms with marks in $(a,\infty)$. The field $u_{(a,\infty)}$ has mean one and a series representation with nonnegative terms. The solution $u^{(\beta)}$ of Theorem~\ref{thm:existence} below is the $\mathbb{L}^1(\Pp)$ limit of $u_{(a,\infty)}$ as $a\downarrow0$. We first prove the estimates for the cut-off solutions and then let $a\downarrow0$. The solution of \cite{Ch17} is built instead by truncating the large jumps, and to identify it with $u^{(\beta)}$ one has to check the hypotheses of the uniqueness theorem \cite[Theorem~2.8]{BCL23}; we do not use this identification.

Remark~\ref{rem:noncentered} gives the relation between the solution $\widehat u^{(\beta)}$ of \cite{BCL23} and our solution $u^{(\beta)}$. The restriction $\alpha<1+2/d$ is exactly the condition $\int_0^t\int_{\R^d}\rho_s(x)^\alpha\,\mathrm dx\,\mathrm ds<\infty$, which is the condition for $\int_0^t\!\int_{\R^d}\rho_{t-s}(x-y)\,\xi^{(\alpha)}(\mathrm ds,\mathrm dy)$ to exist. Theorem~\ref{thm:existence} states the results of \cite{BCL23} for $\nu_\alpha$, with all jumps compensated.

\LeanMark{thm:existence}{Covered}
\begin{theorem}[{\cite[Theorems~2.1, 2.6, and~2.8]{BCL23}}]\label{thm:existence}
Let $1<\alpha<\min(2,1+2/d)$ and $\beta>0$. For every $t>0$ and $x\in\R^d$, $u_{(a,\infty)}(t,x)$ converges in $\mathbb{L}^1(\Pp)$ as $a\downarrow0$ to a limit $u^{(\beta)}(t,x)$. The field $u^{(\beta)}$ has a predictable version, which is a mild solution of \eqref{eq:pam}. Moreover, $u^{(\beta)}\ge0$, $\E[u^{(\beta)}(t,x)]=1$, $u^{(\beta)}(t,\cdot)$ is stationary in space, and $\sup_{x}\E[u^{(\beta)}(t,x)^q]<\infty$ for every $0<q<\alpha$.
\end{theorem}

\begin{proof}
For $\nu_\alpha$, $\int_0^1z^r(1+|\log z|)\,\nu_\alpha(\mathrm dz)<\infty$ for every $r>\alpha$, and $\int_1^\infty z^q\,\nu_\alpha(\mathrm dz)=\alpha/(\alpha-q)<\infty$ for $1\le q<\alpha$. Hence conditions (1.15), (2.1) and (1.22) of \cite{BCL23} hold. The initial condition $u(0,\cdot)\equiv1$ satisfies their growth condition (2.7) on every finite time interval. By \cite[Theorem~2.6(ii) and (1.27)]{BCL23}, multiplying their solution $\widehat u^{(\beta)}$ by $e^{-\beta\alpha t/(\alpha-1)}$ gives a predictable mild solution of \eqref{eq:mild}.

The kernel convergence of \cite[Theorem~2.1]{BCL23} and the moment bounds of \cite[Corollary~6.5]{BCL23} pass to initial condition $1$ by integrating over $y$ in \cite[(1.18)]{BCL23}, using the translation invariance in law of the kernel \cite[(1.19)]{BCL23} and Minkowski's inequality. This gives convergence in $\mathbb{L}^q(\Pp)$ and the bound $\sup_x\E[u^{(\beta)}(t,x)^q]<\infty$ for $1\le q<\alpha$. By Section~\ref{sec:cutoff}, $u_{(a,\infty)}(t,x)\ge0$, $\E[u_{(a,\infty)}(t,x)]=1$, and $u_{(a,\infty)}(t,\cdot)$ is stationary in space.
Since $u_{(a,\infty)}(t,x)\to u^{(\beta)}(t,x)$ in $\mathbb L^1(\Pp)$ for every $x$, the limit $u^{(\beta)}$ has the same three properties. For $0<q<1$, Jensen's inequality gives $\E[u^{(\beta)}(t,x)^q]\le1$.
\end{proof}

\subsection{Moment estimates}\label{sec:moments}

Throughout this subsection, $1<\alpha<\min(2,1+2/d)$ and $\alpha<p<\min(2,1+2/d)$.
For every $q\in(1,\alpha)$ and $T>0$, \cite[Corollary~6.5 and Lemma~5.2]{BCL23} give a constant $C=C(d,\alpha,q,T)$ such that
\begin{equation}\label{eq:moments-uniform}
\LeanMarkDisplay{eq:moments-uniform}{Covered}\sup_{0<\beta\le1}\ \sup_{0<a<1}\ \sup_{0\le r\le T,\,x\in\R^d}
\Big(\E[u_{(a,\infty)}(r,x)^q]+\E[u^{(\beta)}(r,x)^q]\Big)\le C.
\end{equation}
Indeed, Corollary~6.5 bounds the moments of the kernel $\mathcal Z_{(a,\infty)}$ of \eqref{eq:green-series}, divided by the heat kernel, uniformly in the lower cut-off, time, and spatial endpoint. By \cite[Lemma~5.2]{BCL23}, applied with the convex function $\varphi(x)=x^q$, and \cite[(1.19)]{BCL23}, the moment $\E\big[\big(\mathcal Z_{(a,\infty)}(s,y;t,x)/\rho_{t-s}(x-y)\big)^q\big]$ is nondecreasing in $\beta$, so the bound for $\beta=1$ holds for all $0<\beta\le1$. Integrating over the starting point in \cite[(1.18)]{BCL23} and applying Minkowski's inequality gives the bound for initial condition $1$. The bound for $u^{(\beta)}$ follows from Theorem~\ref{thm:existence} and Fatou's lemma.

We next write the solution as a series over jumps larger than $1$. Fix $\beta>0$ and $0<a<1<b\le\infty$. Set $J=(1,b]$ and $I=(a,b]$ if $b<\infty$, and $J=(1,\infty)$ and $I=(a,\infty)$ if $b=\infty$. Let $U_0(r,x):=u_{(a,1]}(r,x)$. For $n\ge1$, let $\Lambda_n^J(r)$ be defined by \eqref{eq:Lambda} with $J$ in place of $I$, set $(\tau_{i_{n+1}},\eta_{i_{n+1}})=(r,x)$, and put
\begin{equation}\label{eq:large-terms}
\LeanMarkDisplay{eq:large-terms}{Covered}U_n(r,x):=\sum_{\boldsymbol{i}\in\Lambda_n^J(r)}
u_{(a,1]}(\tau_{i_1},\eta_{i_1})
\prod_{j=1}^n\Big[\beta \zeta_{i_j}\,
\mathcal Z_{(a,1]}(\tau_{i_j},\eta_{i_j};\tau_{i_{j+1}},\eta_{i_{j+1}})\Big].
\end{equation}
As in \cite[(7.1)]{BCL23}, splitting each chain of \eqref{eq:cutoff-series} at its atoms with marks in $J$ gives, for each fixed $r\ge0$ and $x\in\R^d$,
\begin{equation}\label{eq:large-positive}
\LeanMarkDisplay{eq:large-positive}{Covered}u_I(r,x)=e^{-m_Jr}\sum_{n=0}^\infty U_n(r,x)\qquad\Pp\text{-a.s.}
\end{equation}
The factor $e^{-m_Jr}$ does not appear in \cite[(7.1)]{BCL23}, because there the jumps of size larger than $1$ are not compensated. The factors in $U_n$ are evaluated using the nonnegative series \eqref{eq:cutoff-series} and \eqref{eq:green-series}. The restrictions of $N$ to the mark ranges $(a,1]$ and $J$ are independent, so Fubini's theorem and the Mecke formula justify using \eqref{eq:cutoff-series} and \eqref{eq:green-series}, which hold almost surely for fixed endpoints, at the atoms with marks in $J$. Applying the Mecke formula and then using independence on disjoint time intervals, together with \eqref{eq:green-mean}, gives
\begin{equation}\label{eq:large-positive-mean}
\LeanMarkDisplay{eq:large-positive-mean}{Covered}\E[U_n(r,x)]=\frac{(m_Jr)^n}{n!},\qquad n\ge0.
\end{equation}

\begin{figure}[ht]
\centering
\begin{tikzpicture}[>=stealth,font=\footnotesize]
  \fill[gray!38] (0,1.0) rectangle (8.6,2.4);
  \fill[gray!14] (0,2.4) rectangle (8.6,4.0);
  \draw[->] (0,0) -- (9.1,0) node[below left] {$(s,y)\in(0,\infty)\times\R^d$};
  \draw[->] (0,0) -- (0,5.1) node[above] {mark $z$};
  \foreach \h/\l in {1.0/a,2.4/1,4.0/b}{
    \draw[densely dashed] (0,\h) -- (8.6,\h);
    \node[left] at (0,\h) {$\l$};
  }
  \node[left] at (0,0) {$0$};
  \foreach \p in {(0.5,0.3),(1.1,0.7),(1.6,0.2),(2.2,0.55),(2.9,0.35),(3.4,0.8),(4.0,0.15),(4.6,0.6),(5.3,0.4),(5.9,0.75),(6.5,0.25),(7.2,0.5),(7.9,0.3),(8.3,0.7)}
    \fill[gray!70] \p circle (0.03);
  \foreach \p in {(0.8,1.3),(1.9,1.9),(2.7,1.2),(3.6,2.1),(4.4,1.5),(5.5,1.75),(6.2,1.25),(7.0,2.0),(8.0,1.45)}
    \fill \p circle (0.05);
  \foreach \p in {(1.4,2.9),(3.1,3.5),(5.0,2.75),(6.8,3.3)}
    \draw[thick] \p circle (0.07);
  \foreach \p in {(2.4,4.5),(7.5,4.7)}
    \fill[gray!70] \p circle (0.05);
  \node[right,align=left] at (8.75,1.7) {marks in $(a,1]$:\\ these atoms generate $\mathcal G_a$};
  \node[right,align=left] at (8.75,3.2) {marks in $J=(1,b]$:\\ the atoms of $N_J$};
  \node[right,align=left,gray!60!black] at (8.75,0.5) {marks in $(0,a]$:\\ not used by $u_{(a,b]}$};
  \node[right,align=left,gray!60!black] at (8.75,4.55) {marks in $(b,\infty)$:\\ not used by $u_{(a,b]}$};
\end{tikzpicture}
\caption{The atoms of $N$, placed according to their marks, for $b<\infty$. Filled dots in the dark band are the atoms with marks in $(a,1]$; they generate the $\sigma$-field $\mathcal G_a$ of \eqref{eq:Ga}, and $u_{(a,1]}$ and $\mathcal Z_{(a,1]}$ are functions of them. Circles in the light band are the atoms with marks in $J=(1,b]$, that is, the atoms of $N_J$. The two bands are disjoint subsets of $(0,\infty)\times\R^d\times(0,\infty)$, so $N_J$ is independent of $\mathcal G_a$.}
\label{fig:marks}
\end{figure}
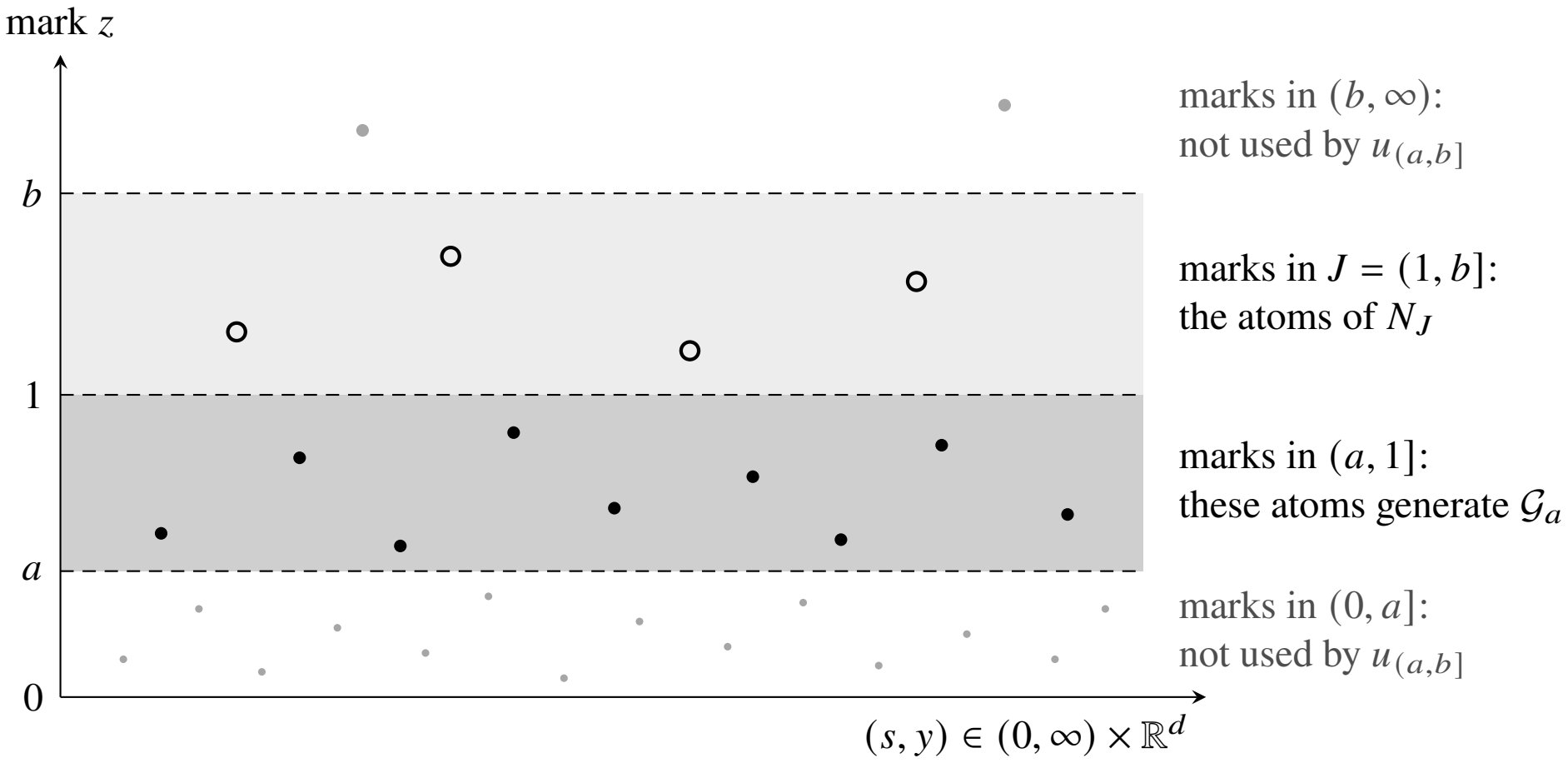

Lemma~\ref{lem:large-compensated} gives the corresponding expansion with compensated jumps. It separates the atoms with marks in $(a,1]$ from the atoms with marks in $J$. Let
\begin{equation}\label{eq:Ga}
\mathcal G_a:=\sigma\big(N(A):\ A\subset(0,\infty)\times\R^d\times(a,1]\ \text{Borel}\big)
\end{equation}
be the $\sigma$-field generated by the restriction of $N$ to $(0,\infty)\times\R^d\times(a,1]$. Write $N_J$ and $\mu_J$ for the restrictions of $N$ and $\mu$ to $(0,\infty)\times\R^d\times J$, and $\Nt_J=N_J-\mu_J$. The sets $(0,\infty)\times\R^d\times(a,1]$ and $(0,\infty)\times\R^d\times J$ are disjoint, and the restrictions of a Poisson random measure to disjoint sets are independent \cite[Theorem~5.2]{LP}. Hence $N_J$ is independent of $\mathcal G_a$; see Figure~\ref{fig:marks}. The field $u_{(a,1]}$ and the kernels $\mathcal Z_{(a,1]}$ are $\mathcal G_a$-measurable, because the series \eqref{eq:cutoff-series} and \eqref{eq:green-series} with $I=(a,1]$ use only the atoms with marks in $(a,1]$.

This separation is the one of \cite[Section~1.1]{BCL23}. There the Poisson point process $\omega$ is split into its points $\omega_<$ with marks $z<1$ and its points $\omega_\ge$ with marks $z\ge1$, and $\Pp=\Pp_<\otimes\Pp_\ge$. In that notation, $\mathcal G_a$ is generated by the points of $\omega_<$ with marks larger than $a$, and $N_J$ is the restriction of $\omega_\ge$ to the marks in $J$. The mark $z=1$ has $\nu_\alpha$-measure zero, so it does not matter to which of the two parts it is assigned. The symbol $\mathcal G_a$ is used in \cite[Section~1.3]{BCL23} for a different $\sigma$-field, generated by the points with marks in $[a,\infty)$.

\LeanMark{lem:large-compensated}{Covered}
\begin{lemma}\label{lem:large-compensated}
Let $a,b,I,J$ be as in \eqref{eq:large-terms} and \eqref{eq:large-positive}, let $\mathcal G_a$ be the $\sigma$-field \eqref{eq:Ga}, let $N_J$ and $\mu_J$ be the restrictions of $N$ and $\mu$ to $(0,\infty)\times\R^d\times J$, and let $\Nt_J=N_J-\mu_J$. In the natural filtration of $N_J$ enlarged at time zero by $\mathcal G_a$, define $V_0=U_0$ and, for $n\ge0$,
\begin{equation}\label{eq:large-recursion}
V_{n+1}(r,x):=\beta\int_{(0,r)\times\R^d\times J}
V_n(s,y)\mathcal Z_{(a,1]}(s,y;r,x)z\,\Nt_J(\mathrm ds,\mathrm dy,\mathrm dz).
\end{equation}
These integrals are well defined with predictable integrands. For every fixed $r\ge0$ and $x\in\R^d$,
\begin{equation}\label{eq:large-compensated}
u_I(r,x)=\sum_{n=0}^\infty V_n(r,x)
\qquad\text{in }\mathbb{L}^1(\Pp).
\end{equation}
\end{lemma}

\begin{proof}
The measure $N_J$ is independent of $\mathcal G_a$, so its compensator in the enlarged filtration is still $\mu_J$. The kernels $\mathcal Z_{(a,1]}$ and the field $u_{(a,1]}$ are $\mathcal G_a$-measurable, hence measurable at time zero in this filtration. The iterated integrals over $0<r_1<\cdots<r_n<s$ that define $V_n(s,y)$ use $N_J$ only before $s$; approximation by simple integrands therefore gives predictable versions of the integrands in \eqref{eq:large-recursion}.

To check absolute integrability, replace each of the $n$ integrators $\Nt_J$ by $N_J+\mu_J$ and denote the resulting nonnegative ordered integral by $H_n(r,x)$. Expanding this product and using \eqref{eq:green-composition} and \eqref{eq:green-propagation} to integrate the compensator variables gives
\[
H_n(r,x)=\sum_{k=0}^n\frac{(m_Jr)^{n-k}}{(n-k)!}U_k(r,x),\qquad
\E[H_n(r,x)]=\frac{(2m_Jr)^n}{n!}.
\]
Here \eqref{eq:green-composition} and \eqref{eq:green-propagation} are used at Lebesgue-almost every value of the time variable of each integration against $\mu_J$. At the atoms with marks in $J$ they are justified by the independence of $N_J$ and $\mathcal G_a$ and the Mecke formula \cite[Theorem~4.4]{LP}, as for \eqref{eq:large-positive}.

More explicitly, if the $k$ atoms with marks in $J$ divide $(0,r)$ into gaps of lengths $g_0,\ldots,g_k$, then the time variables of the $n-k$ integrations against $\mu_J$ range over a set of volume
\[
\sum_{j_0+\cdots+j_k=n-k}\ \prod_{\ell=0}^k\frac{g_\ell^{j_\ell}}{j_\ell!}
=\frac{r^{n-k}}{(n-k)!}.
\]
Each integration against $\mu_J$ also contributes the factor $m_J$. This proves the formula for $H_n$; its expectation follows from \eqref{eq:large-positive-mean}. Thus, for every fixed $n$, the signed iterated integral defining $V_n(r,x)$ is absolutely integrable. Expanding $\Nt_J=N_J-\mu_J$ in the same way gives
\[
V_n(r,x)=\sum_{k=0}^n\frac{(-m_Jr)^{n-k}}{(n-k)!}U_k(r,x).
\]
Since $\sum_{n\ge0}\E[H_n(r,x)]=e^{2m_Jr}<\infty$, we can sum in either order in $\mathbb{L}^1(\Pp)$. Equation~\eqref{eq:large-positive} then gives
\[
\sum_{n=0}^\infty V_n(r,x)
=e^{-m_Jr}\sum_{k=0}^\infty U_k(r,x)=u_I(r,x).
\]
\end{proof}

For $b>1$, the moment of order $\alpha$ of the jumps of $\beta\xi^{(\alpha)}$ larger than $\beta$ and at most $\beta b$ is
\[
m_{(1,b]}^{(\alpha)}=\beta^\alpha\int_1^b z^\alpha\,\nu_\alpha(\mathrm dz)
=\alpha\beta^\alpha\log b.
\]
The bound of Proposition~\ref{prop:alpha} depends on $b$ only through $m_{(1,b]}^{(\alpha)}$.

\LeanMark{prop:alpha}{Covered}
\begin{proposition}\label{prop:alpha}
For each $T>0$, there is a constant $C=C(d,\alpha,p,T)$ such that, for $0<\beta\le1$ and $b>1$ with $m_{(1,b]}^{(\alpha)}\le1$,
\begin{equation}\label{eq:cutoff-alpha}
\sup_{0<a<1}\ \sup_{0\le r\le T,\,x\in\R^d}
\|u_{(a,b]}(r,x)-1\|_{\mathbb{L}^\alpha(\Pp)}
\le C\Big(\beta+\big(m_{(1,b]}^{(\alpha)}\big)^{1/\alpha}\Big).
\end{equation}
\end{proposition}

\begin{proof}
Fix $a\in(0,1)$ and set $J=(1,b]$. Since $\alpha<p$, Lemmas~\ref{lem:cutoff-small} and~\ref{lem:green-small} give constants $C_0,K$, depending only on $d,\alpha,p,T$, such that
\[
\begin{aligned}
\|u_{(a,1]}(s,y)-1\|_{\mathbb{L}^\alpha(\Pp)}&\le C_0\beta,\qquad
\|u_{(a,1]}(s,y)\|_{\mathbb{L}^\alpha(\Pp)}\le K,\\
\|\mathcal Z_{(a,1]}(s,y;r,x)\|_{\mathbb{L}^\alpha(\Pp)}
&\le K\rho_{r-s}(x-y),\qquad 0\le s<r\le T.
\end{aligned}
\]
Use the expansion in Lemma~\ref{lem:large-compensated}. The proof of \eqref{eq:cutoff-poisson-p} applies with exponent $\alpha\in(1,2)$ and also conditionally on $\mathcal G_a$, since $N_J$ is independent of $\mathcal G_a$. Thus, for a constant $B_\alpha$ depending only on $\alpha$,
\[
\begin{aligned}
\E\big[|V_{n+1}(r,x)|^\alpha\mid\mathcal G_a\big]
&\le B_\alpha m_J^{(\alpha)}\int_0^r\int_{\R^d}
\E\big[|V_n(s,y)|^\alpha\mid\mathcal G_a\big]\\
&\hspace{35mm}\times\mathcal Z_{(a,1]}(s,y;r,x)^\alpha\,\mathrm dy\,\mathrm ds.
\end{aligned}
\]

We first apply the conditional bound on $\E[|V_{n+1}(r,x)|^\alpha\mid\mathcal G_a]$ with $V_n(s,y)$ replaced by $V_n(s,y)\one_{\{|V_n(s,y)|\le k\}}$, and then let $k\to\infty$. The truncated integrals converge to $V_{n+1}(r,x)$ in $\mathbb{L}^1(\Pp)$ by the absolute integrability proved in Lemma~\ref{lem:large-compensated}, so Fatou's lemma applies without assuming the moment on the left is finite. Iterating this conditional bound and taking expectations leaves products of $u_{(a,1]}(r_1,y_1)$ and the variables $\mathcal Z_{(a,1]}$ on the time intervals $(r_1,r_2),\ldots,(r_n,r)$, where $0<r_1<\cdots<r_n<r$. These factors are functions of the restrictions of $N$ to the marks $(a,1]$ and to the disjoint time intervals $(0,r_1),(r_1,r_2),\ldots,(r_n,r)$, so they are independent. For $n\ge1$, set $(r_{n+1},y_{n+1})=(r,x)$ and write $\mathrm d\boldsymbol y=\mathrm dy_1\cdots\mathrm dy_n$ and $\mathrm d\boldsymbol r=\mathrm dr_1\cdots\mathrm dr_n$. We obtain
\[
\begin{aligned}
\E[|V_n(r,x)|^\alpha]
&\le K^{\alpha(n+1)}\big(B_\alpha m_J^{(\alpha)}\big)^n\\
&\quad\times
\int_{0<r_1<\cdots<r_n<r}\int_{(\R^d)^n}
\prod_{j=1}^n\rho_{r_{j+1}-r_j}(y_{j+1}-y_j)^\alpha\,
\mathrm d\boldsymbol y\,\mathrm d\boldsymbol r.
\end{aligned}
\]

Put $\gamma_\alpha=1-d(\alpha-1)/2>0$ and $h_\alpha=\alpha^{-d/2}(2\pi)^{-d(\alpha-1)/2}$. The spatial integrals use $\int_{\R^d}\rho_v(w)^\alpha\,\mathrm dw=h_\alpha v^{\gamma_\alpha-1}$, and the time integral is
\[
\int_{0<r_1<\cdots<r_n<r}
\prod_{j=1}^n(r_{j+1}-r_j)^{\gamma_\alpha-1}\,\mathrm d\boldsymbol r
=\frac{\Gamma(\gamma_\alpha)^n r^{n\gamma_\alpha}}{\Gamma(1+n\gamma_\alpha)}.
\]
With $c_1:=K\big(B_\alpha h_\alpha\Gamma(\gamma_\alpha)T^{\gamma_\alpha}\big)^{1/\alpha}$, we obtain
\begin{equation}\label{eq:Vn-alpha}
\|V_n(r,x)\|_{\mathbb{L}^\alpha(\Pp)}
\le\frac{Kc_1^n\big(m_J^{(\alpha)}\big)^{n/\alpha}}{\Gamma(1+n\gamma_\alpha)^{1/\alpha}},\qquad n\ge1.
\end{equation}
Since $m_J^{(\alpha)}\le1$ and $\sum_{n\ge1}c_1^n\Gamma(1+n\gamma_\alpha)^{-1/\alpha}<\infty$, summing gives
\[
\sum_{n\ge1}\|V_n(r,x)\|_{\mathbb{L}^\alpha(\Pp)}
\le C_1\big(m_J^{(\alpha)}\big)^{1/\alpha},
\]
with $C_1$ depending only on $d,\alpha,p,T$. The series therefore converges in $\mathbb{L}^\alpha(\Pp)$ to its $\mathbb{L}^1(\Pp)$ limit $u_{(a,b]}(r,x)$. Finally, $V_0=u_{(a,1]}$, so Minkowski's inequality and the bound $\|u_{(a,1]}(s,y)-1\|_{\mathbb{L}^\alpha(\Pp)}\le C_0\beta$ prove \eqref{eq:cutoff-alpha}.
\end{proof}

\section{Proof of the sufficiency}\label{sec:suff}

Throughout this section, $t>0$ is fixed.
Lemmas~\ref{lem:averaged}, \ref{lem:remainder}, \ref{lem:boundary-step} and~\ref{lem:remove-cutoffs} hold for every $\beta$ in the range stated in each of them, with $u_R^{(\beta)}(t)$ as in Theorem~\ref{thm:wasserstein-rates}.
In the rest of this section, $\beta=\beta_R$, so that $u_R^{(\beta)}(t)=u_R(t)$.
We prove the sufficiency in Theorem~\ref{thm:main} by comparing $u_R(t)$ with $R^{-d/\alpha}\xi^{(\alpha)}(D_t^R)$.
The Wasserstein bounds are proved in Section~\ref{sec:wasserstein}, and the necessity in Section~\ref{sec:necessity}.

Assume that $\beta_R^\alpha\log R\to0$. By \eqref{eq:window-law}, $R^{-d/\alpha}\xi^{(\alpha)}(D_t^R)$ has the law of $Z_t$ for every $R$. Hence it suffices to prove
\[
u_R(t)-R^{-d/\alpha}\xi^{(\alpha)}(D_t^R)
\longrightarrow0\qquad\text{in }\mathbb{L}^1(\Pp).
\]
We first work with the cut-off solution $u_I$, where $I=(a,b]$ and $0<a<1<b<\infty$. Lemma~\ref{lem:averaged} writes the integral of $u_I(t,\cdot)-1$ over $Q_R$ as the stochastic integral of $\Phi_R\,u_I$ with respect to $\xi_I^{(\alpha)}$. Writing $u_I=1+(u_I-1)$ in \eqref{eq:averaged} and dividing by $A_R=\beta R^{d/\alpha}$ gives
\begin{equation}\label{eq:averaged-split}
\begin{aligned}
\frac1{A_R}\int_{Q_R}\big(u_I(t,x)-1\big)\,\mathrm dx
&=R^{-d/\alpha}\int_0^t\int_{\R^d}\Phi_R(s,y)\,\xi_I^{(\alpha)}(\mathrm ds,\mathrm dy)\\
&\quad+R^{-d/\alpha}\int_0^t\int_{\R^d}\Phi_R(s,y)\big(u_I(s,y)-1\big)\,\xi_I^{(\alpha)}(\mathrm ds,\mathrm dy).
\end{aligned}
\end{equation}
The first term on the right-hand side of \eqref{eq:averaged-split} does not involve $u_I$. By Lemma~\ref{lem:boundary-step}, its distance in $\mathbb{L}^1(\Pp)$ to $R^{-d/\alpha}\xi_I^{(\alpha)}(D_t^R)$ is at most $CR^{-1/\alpha}$. By Lemma~\ref{lem:remainder}, the second term is bounded in $\mathbb{L}^1(\Pp)$ by $C\big(\beta+(\alpha\beta^\alpha\log b)^{1/\alpha}\big)$. Lemma~\ref{lem:remove-cutoffs} replaces $u_I$ by $u^{(\beta)}$ and $\xi_I^{(\alpha)}$ by $\xi^{(\alpha)}$: the terms from the marks in $(0,a]$ tend to zero as $a\downarrow0$, and the marks larger than $b$ add an error of at most $C(R^{d/\alpha}/b)^{\alpha-1}$. With $b=R^{c_*}$ as in \eqref{eq:bR}, these bounds give Theorem~\ref{thm:quant}:
\[
\E\Bigl[\Big|u_R^{(\beta)}(t)-R^{-d/\alpha}\xi^{(\alpha)}(D_t^R)\Big|\Bigr]
\le C\Big(\big(\beta^\alpha\log R\big)^{1/\alpha}+R^{-1/\alpha}\Big).
\]
For $\beta=\beta_R$ the right-hand side tends to zero. This gives the convergence in $\mathbb{L}^1(\Pp)$, and therefore $u_R(t)\overset{d}{\Longrightarrow}Z_t$.

\subsubsection*{Step 1. The integral of $u_I(t,\cdot)-1$ over $Q_R$}
We first work with a cut-off solution, for which the stochastic integral in \eqref{eq:cutoff-mild} is an absolutely convergent sum over atoms minus its compensator. In this step we integrate \eqref{eq:cutoff-mild} over $x\in Q_R$ and write $\int_{Q_R}(u_I(t,x)-1)\,\mathrm dx$ as an integral against $\xi_I^{(\alpha)}$ with integrand $\beta\Phi_Ru_I$, where $\Phi_R$ is defined in \eqref{eq:PhiR}.

\LeanMark{lem:averaged}{Covered}
\begin{lemma}\label{lem:averaged}
Let $\beta>0$, $0<a<b\le\infty$, and let $I=(a,b]$ if $b<\infty$ and $I=(a,\infty)$ if $b=\infty$. For every $R>0$, almost surely,
\begin{equation}\label{eq:averaged}
\int_{Q_R}\big(u_I(t,x)-1\big)\,\mathrm dx
=\beta\int_0^t\int_{\R^d}\Phi_R(s,y)\,u_I(s,y)\,\xi_I^{(\alpha)}(\mathrm ds,\mathrm dy).
\end{equation}
\end{lemma}

\begin{proof}
We apply the stochastic Fubini theorem \cite[Theorem~A.3, part~1]{CDH19} with $p=1$. In the notation of \cite[Appendix~A]{CDH19}, the time horizon is $T=t$, the space is $E=\R^d$, and the random measure is $M=\xi_I^{(\alpha)}$, which is the compensated Poisson integral of $W(s,y,z)=z\,\one_I(z)$ with respect to $N$, that is, case~(b) of \cite[Appendix~A]{CDH19}. The parameter space is $Q_R$ with the Lebesgue measure, and the integrand is
\[
H(s,y,x):=\beta\rho_{t-s}(x-y)\,u_I(s,y),\qquad 0<s<t,\ y\in\R^d,\ x\in Q_R,
\]
where $u_I$ is the predictable version given by the series \eqref{eq:cutoff-series}. By \cite[(A.3)]{CDH19} with $p=1$, there is a constant $C_1$ such that the Daniell mean $\|H(\cdot,\cdot,x)\|_{\xi_I^{(\alpha)},1}$ of \cite[Appendix~A]{CDH19} satisfies
\[
\|H(\cdot,\cdot,x)\|_{\xi_I^{(\alpha)},1}
\le C_1\int_0^t\int_{\R^d}\int_I\beta\rho_{t-s}(x-y)\,\E[u_I(s,y)]\,z\,\nu_\alpha(\mathrm dz)\,\mathrm dy\,\mathrm ds
=C_1m_It,
\]
because $\E[u_I]\equiv1$ and $\int_{\R^d}\rho_{t-s}(x-y)\,\mathrm dy=1$. Hence $\int_{Q_R}\|H(\cdot,\cdot,x)\|_{\xi_I^{(\alpha)},1}\,\mathrm dx\le C_1m_It\,\leb(Q_R)<\infty$, and \cite[Theorem~A.3, part~1]{CDH19} gives, almost surely,
\[
\int_{Q_R}\Big(\int_0^t\int_{\R^d}H(s,y,x)\,\xi_I^{(\alpha)}(\mathrm ds,\mathrm dy)\Big)\mathrm dx
=\int_0^t\int_{\R^d}\Big(\int_{Q_R}H(s,y,x)\,\mathrm dx\Big)\xi_I^{(\alpha)}(\mathrm ds,\mathrm dy).
\]
By \eqref{eq:cutoff-mild}, for each fixed $x$ the inner integral on the left-hand side is almost surely equal to $u_I(t,x)-1$. Both are jointly measurable in $(\omega,x)$, so by Fubini's theorem, almost surely, they are equal for Lebesgue-almost every $x\in Q_R$. On the right-hand side, $\int_{Q_R}\rho_{t-s}(x-y)\,\mathrm dx=(\rho_{t-s}*\one_{Q_R})(y)=\Phi_R(s,y)$ for $0<s<t$. This is \eqref{eq:averaged}.
\end{proof}

\subsubsection*{Step 2. The remainder}
We now bound the first absolute moment of the second term in \eqref{eq:averaged-split}, uniformly in the lower cut-off $a$ and in $R$.

\LeanMark{lem:remainder}{Covered}
\begin{lemma}\label{lem:remainder}
There is a constant $C=C(d,\alpha,p,t)$ such that, for $0<\beta\le1$, $0<a<1<b<\infty$ with $m_{(1,b]}^{(\alpha)}\le1$, $I=(a,b]$ and every $R>0$,
\begin{equation}\label{eq:remainder}
\E\Bigl[\Big|R^{-d/\alpha}\int_0^t\int_{\R^d}\Phi_R(s,y)\big(u_I(s,y)-1\big)\,\xi_I^{(\alpha)}(\mathrm ds,\mathrm dy)\Big|\Bigr]
\le C\Big(\beta+\big(m_{(1,b]}^{(\alpha)}\big)^{1/\alpha}\Big).
\end{equation}
\end{lemma}

\begin{proof}
Lemma~\ref{lem:amplitude} bounds the first absolute moment of the integral in \eqref{eq:remainder} by the $\alpha$-th root of the space-time integral of $\E[|\Phi_R\,(u_I-1)|^\alpha]$. The integral of $\Phi_R$ is $2^dR^dt$, which gives the factor $R^{d/\alpha}$, and Proposition~\ref{prop:alpha} bounds $u_I-1$ in $\mathbb{L}^\alpha(\Pp)$.

Put $F(s,y):=\Phi_R(s,y)\big(u_I(s,y)-1\big)$, which is in $\calP$. The integral in \eqref{eq:remainder} is the integral of $F(s,y)\,z\,\one_I(z)$ with respect to $\Nt$. Since $u_I\ge0$ and $\E[u_I]\equiv1$, we have $\E[|u_I-1|]\le2$. Together with $\int_0^\infty\!\!\int_{\R^d}\Phi_R(s,y)\,\mathrm dy\,\mathrm ds=\leb(D_t^R)=2^dR^dt$ and $\int_Iz\,\nu_\alpha(\mathrm dz)=m_I/\beta$, this gives
\[
\E\Bigl[\int|F(s,y)|\,z\,\one_I(z)\,\mu(\mathrm ds,\mathrm dy,\mathrm dz)\Bigr]\le\frac{2m_I}{\beta}\,2^dR^dt<\infty .
\]
Hence Lemma~\ref{lem:amplitude} applies to $F$ and $I$ and gives
\[
\E\Bigl[\Big|\int_0^t\int_{\R^d}F(s,y)\,\xi_I^{(\alpha)}(\mathrm ds,\mathrm dy)\Big|\Bigr]
\le C_\alpha\Big(\E\Bigl[\int_0^\infty\!\!\int_{\R^d}|F(s,y)|^\alpha\,\mathrm dy\,\mathrm ds\Bigr]\Big)^{1/\alpha}.
\]
Since $0\le\Phi_R\le1$ and $\alpha>1$, we have $\Phi_R^\alpha\le\Phi_R$, so
\[
\begin{aligned}
\E\Bigl[\int_0^\infty\!\!\int_{\R^d}|F(s,y)|^\alpha\,\mathrm dy\,\mathrm ds\Bigr]
&\le\int_0^\infty\!\!\int_{\R^d}\Phi_R(s,y)\,\E[|u_I(s,y)-1|^\alpha]\,\mathrm dy\,\mathrm ds\\
&\le2^dR^dt\sup_{s\le t,\,y\in\R^d}\E[|u_I(s,y)-1|^\alpha] .
\end{aligned}
\]
Taking the power $1/\alpha$,
\[
\E\Bigl[\Big|\int_0^t\int_{\R^d}F(s,y)\,\xi_I^{(\alpha)}(\mathrm ds,\mathrm dy)\Big|\Bigr]
\le C_\alpha\,(2^dt)^{1/\alpha}R^{d/\alpha}\sup_{s\le t,\,y\in\R^d}\|u_I(s,y)-1\|_{\mathbb{L}^\alpha(\Pp)} .
\]
The factor $R^{d/\alpha}$ cancels the factor $R^{-d/\alpha}$ in \eqref{eq:remainder}. By \eqref{eq:cutoff-alpha} with $T=t$, the supremum is at most $C\big(\beta+(m_{(1,b]}^{(\alpha)})^{1/\alpha}\big)$, uniformly in $a\in(0,1)$. This proves \eqref{eq:remainder}.
\end{proof}

\subsubsection*{Step 3. The boundary error}
The integrand of the first term in \eqref{eq:averaged-split} is $\Phi_R$ and not $\one_{D_t^R}$. By Lemma~\ref{lem:boundary}, $\int_0^t\int_{\R^d}|\Phi_R-\one_{D_t^R}|^\alpha\,\mathrm dy\,\mathrm ds\le c_dR^{d-1}t^{3/2}$.

\LeanMark{lem:boundary-step}{Covered}
\begin{lemma}\label{lem:boundary-step}
Let $\beta>0$, $0<a<b\le\infty$, and let $I=(a,b]$ if $b<\infty$ and $I=(a,\infty)$ if $b=\infty$. For every $R>0$,
\[
R^{-d/\alpha}\,\E\Bigl[\Big|\int_0^t\!\!\int_{\R^d}\Phi_R(s,y)\,\xi_I^{(\alpha)}(\mathrm ds,\mathrm dy)-\xi_I^{(\alpha)}(D_t^R)\Big|\Bigr]
\le C_\alpha\big(c_dt^{3/2}\big)^{1/\alpha}R^{-1/\alpha},
\]
where $C_\alpha$ is the constant of Lemma~\ref{lem:amplitude} and $c_d$ is the constant of Lemma~\ref{lem:boundary}.
\end{lemma}

\begin{proof}
By Lemma~\ref{lem:boundary}, the space-time integral of $|\Phi_R-\one_{D_t^R}|^\alpha$ is at most $c_dR^{d-1}t^{3/2}$, which is of order $R^{d-1}$ and not $R^d$. Lemma~\ref{lem:amplitude} turns this into a bound of order $R^{(d-1)/\alpha}$ for the difference of the two integrals.

Since $\xi_I^{(\alpha)}(D_t^R)=\int_0^t\int_{\R^d}\one_{D_t^R}(s,y)\,\xi_I^{(\alpha)}(\mathrm ds,\mathrm dy)$, the difference of the two integrals is the integral with respect to $\Nt$ of
\[
G(s,y,z):=\big(\Phi_R(s,y)-\one_{D_t^R}(s,y)\big)\,z\,\one_I(z).
\]
Since $|\Phi_R-\one_{D_t^R}|\le\Phi_R+\one_{D_t^R}$ and both $\Phi_R$ and $\one_{D_t^R}$ have integral $\leb(D_t^R)=2^dR^dt$,
\[
\int|G|\,\mathrm d\mu\le2\cdot2^dR^dt\int_Iz\,\nu_\alpha(\mathrm dz)<\infty,
\]
because $a>0$. Hence Lemma~\ref{lem:amplitude} applies to the deterministic field $F=\Phi_R-\one_{D_t^R}$ and to $I$. Together with Lemma~\ref{lem:boundary}, it gives
\[
\E\Bigl[\Big|\int G\,\mathrm d\Nt\Big|\Bigr]
\le C_\alpha\Big(\int_0^\infty\!\!\int_{\R^d}\big|\Phi_R(s,y)-\one_{D_t^R}(s,y)\big|^\alpha\,\mathrm dy\,\mathrm ds\Big)^{1/\alpha}
\le C_\alpha\big(c_dR^{d-1}t^{3/2}\big)^{1/\alpha}.
\]
Multiplying by $R^{-d/\alpha}$ and using $R^{-d/\alpha}R^{(d-1)/\alpha}=R^{-1/\alpha}$ gives the claim.
\end{proof}

The bound of Lemma~\ref{lem:boundary-step} does not depend on $\beta$ or on the cut-offs $a,b$.

\subsubsection*{Step 4. Removal of the cut-offs}
Steps 1--3 concern $u_I$ and $\xi_I^{(\alpha)}$ with $I=(a,b]$. We now let $a\downarrow0$ and keep $b$ finite. Removing the jumps above $b$ changes both $u_{(a,\infty)}$ and $\xi^{(\alpha)}_{(a,\infty)}$.

\LeanMark{lem:remove-cutoffs}{Covered}
\begin{lemma}\label{lem:remove-cutoffs}
There is a constant $C=C(d,\alpha,p,t)$ such that, for $0<\beta\le1$, $1<b<\infty$ with $m^{(\alpha)}_{(1,b]}\le1$, and every $R>0$,
\begin{equation}\label{eq:remove-cutoffs}
\E\Bigl[\Big|u_R^{(\beta)}(t)-R^{-d/\alpha}\xi^{(\alpha)}(D_t^R)\Big|\Bigr]
\le C\Big(\beta+\big(m^{(\alpha)}_{(1,b]}\big)^{1/\alpha}+R^{-1/\alpha}+\Big(\frac{R^{d/\alpha}}b\Big)^{\alpha-1}\Big).
\end{equation}
\end{lemma}

\begin{proof}
Lemmas~\ref{lem:averaged}, \ref{lem:remainder} and~\ref{lem:boundary-step} compare $u_I$ with $\xi_I^{(\alpha)}$ for $I=(a,b]$. To compare $u^{(\beta)}$ with $\xi^{(\alpha)}$, we add the marks in $(0,a]$ and the marks in $(b,\infty)$, both in the solution and in the noise, and bound the resulting differences. The marks in $(0,a]$ give terms that tend to zero as $a\downarrow0$, and the marks in $(b,\infty)$ give the term $(R^{d/\alpha}/b)^{\alpha-1}$.

Fix $a\in(0,1)$ and put $I=(a,b]$. For $A\in\calB_b$, define $\xi^{(\alpha)}_{(0,a]}(A):=\int_{A\times(0,a]}z\,\mathrm d\Nt$ as a compensated $\mathbb{L}^2(\Pp)$ integral. Since the compensated integrals over disjoint sets of marks add up,
\[
\xi^{(\alpha)}(D_t^R)=\xi^{(\alpha)}_{(0,a]}(D_t^R)+\xi^{(\alpha)}_I(D_t^R)+\xi^{(\alpha)}_{(b,\infty)}(D_t^R).
\]
Hence $u_R^{(\beta)}(t)-R^{-d/\alpha}\xi^{(\alpha)}(D_t^R)=\mathcal R_1+\mathcal R_2+\mathcal R_3-\mathcal R_4-\mathcal R_5$, where
\begin{equation}\label{eq:R-decomp}
\begin{aligned}
\mathcal R_1&:=\frac1{A_R}\int_{Q_R}\big(u^{(\beta)}(t,x)-u_{(a,\infty)}(t,x)\big)\,\mathrm dx,\\
\mathcal R_2&:=\frac1{A_R}\int_{Q_R}\big(u_{(a,\infty)}(t,x)-u_I(t,x)\big)\,\mathrm dx,\\
\mathcal R_3&:=\frac1{A_R}\int_{Q_R}\big(u_I(t,x)-1\big)\,\mathrm dx-R^{-d/\alpha}\xi_I^{(\alpha)}(D_t^R),\\
\mathcal R_4&:=R^{-d/\alpha}\xi^{(\alpha)}_{(0,a]}(D_t^R),\qquad
\mathcal R_5:=R^{-d/\alpha}\xi^{(\alpha)}_{(b,\infty)}(D_t^R).
\end{aligned}
\end{equation}

By \eqref{eq:averaged-split}, $\mathcal R_3$ is the sum of the second term on the right-hand side of \eqref{eq:averaged-split} and of the difference between the first term and $R^{-d/\alpha}\xi_I^{(\alpha)}(D_t^R)$. Lemmas~\ref{lem:remainder} and~\ref{lem:boundary-step} give
\[
\E[|\mathcal R_3|]\le C\Big(\beta+\big(m^{(\alpha)}_{(1,b]}\big)^{1/\alpha}+R^{-1/\alpha}\Big).
\]
For $\mathcal R_2$, \eqref{eq:cutoff-delete} with $r=t$ gives $\E[|u_{(a,\infty)}(t,x)-u_I(t,x)|]\le\frac{2\alpha\beta t}{\alpha-1}b^{1-\alpha}$. Integrating over $Q_R$, which has Lebesgue measure $2^dR^d$, and dividing by $A_R=\beta R^{d/\alpha}$, we get
\begin{equation}\label{eq:R2-bound}
\E[|\mathcal R_2|]\le\frac{2^{d+1}\alpha t}{\alpha-1}R^{d-d/\alpha}b^{1-\alpha}
=\frac{2^{d+1}\alpha t}{\alpha-1}\Big(\frac{R^{d/\alpha}}b\Big)^{\alpha-1}.
\end{equation}
For $\mathcal R_5$, \eqref{eq:poisson-L1} and $\int_b^\infty z\,\nu_\alpha(\mathrm dz)=\alpha b^{1-\alpha}/(\alpha-1)$ give
\[
\E[|\mathcal R_5|]\le R^{-d/\alpha}\cdot2\cdot2^dR^dt\,\frac{\alpha}{\alpha-1}b^{1-\alpha}
=\frac{2^{d+1}\alpha t}{\alpha-1}\Big(\frac{R^{d/\alpha}}b\Big)^{\alpha-1}.
\]
For $\mathcal R_4$, \eqref{eq:poisson-L2} and $\int_0^az^2\,\nu_\alpha(\mathrm dz)=\alpha a^{2-\alpha}/(2-\alpha)$ give
\[
\E[|\mathcal R_4|]\le R^{-d/\alpha}\Big(2^dR^dt\,\frac{\alpha}{2-\alpha}\,a^{2-\alpha}\Big)^{1/2},
\]
which tends to zero as $a\downarrow0$ with $R$ fixed. For $\mathcal R_1$, Theorem~\ref{thm:existence} gives $u_{(a,\infty)}(t,x)\to u^{(\beta)}(t,x)$ in $\mathbb{L}^1(\Pp)$ for every $x$, and $\E[|u^{(\beta)}(t,x)-u_{(a,\infty)}(t,x)|]\le2$. Dominated convergence over $x\in Q_R$ gives $\E[|\mathcal R_1|]\to0$ as $a\downarrow0$.

The left-hand side of \eqref{eq:remove-cutoffs} does not depend on $a$, and the bounds on $\E[|\mathcal R_2|]$, $\E[|\mathcal R_3|]$ and $\E[|\mathcal R_5|]$ hold for every $a\in(0,1)$. Letting $a\downarrow0$ with $R$, $\beta$ and $b$ fixed, the triangle inequality proves \eqref{eq:remove-cutoffs}.
\end{proof}

\emph{Choice of the upper cut-off.} The last two terms in \eqref{eq:remove-cutoffs} are balanced by taking
\begin{equation}\label{eq:bR}
b_R:=R^{c_*},\qquad c_*:=\frac d\alpha+\frac1{\alpha(\alpha-1)},
\end{equation}
so that $(R^{d/\alpha}/b_R)^{\alpha-1}=R^{-1/\alpha}$. Then $\log b_R=c_*\log R$, and
\[
m^{(\alpha)}_{(1,b_R]}=\alpha c_*\,\beta^\alpha\log R .
\]
Thus the term $(m^{(\alpha)}_{(1,b]})^{1/\alpha}$ in \eqref{eq:remove-cutoffs}, with $b=b_R$, is a constant multiple of $(\beta^\alpha\log R)^{1/\alpha}$.

\subsubsection*{Step 5. Convergence in distribution}

Theorem~\ref{thm:quant} implies the sufficiency in Theorem~\ref{thm:main}. Indeed, if $\beta_R^\alpha\log R\to0$, then $\beta_R\le1$ and $\alpha c_*\beta_R^\alpha\log R\le1$ for all large $R$, and Theorem~\ref{thm:quant} with $\beta=\beta_R$ gives $\E[|u_R(t)-R^{-d/\alpha}\xi^{(\alpha)}(D_t^R)|]\to0$. By \eqref{eq:window-law}, $R^{-d/\alpha}\xi^{(\alpha)}(D_t^R)$ has the law of $Z_t$ for every $R$. Since convergence in $\mathbb{L}^1(\Pp)$ implies convergence in probability, $u_R(t)\overset{d}{\Longrightarrow}Z_t$. The bound \eqref{eq:main-wasserstein} is the upper bound in Theorem~\ref{thm:wasserstein-rates}, proved in Section~\ref{sec:wasserstein}.

\LeanMark{thm:quant}{Covered}
\begin{theorem}\label{thm:quant}
Let $1<\alpha<\min(2,1+2/d)$ and let $c_*$ be as in \eqref{eq:bR}. There is a constant $C=C(d,\alpha,p,t)$ such that, for $0<\beta\le1$ and $R\ge e$ with $\alpha c_*\beta^\alpha\log R\le1$,
\[
\E\Bigl[\Big|u_R^{(\beta)}(t)-R^{-d/\alpha}\xi^{(\alpha)}(D_t^R)\Big|\Bigr]
\le C\Big(\big(\beta^\alpha\log R\big)^{1/\alpha}+R^{-1/\alpha}\Big).
\]
\end{theorem}

\begin{proof}
We apply \eqref{eq:remove-cutoffs} with $b=b_R$ from \eqref{eq:bR}; $b_R>1$ because $R\ge e$. Since $\log b_R=c_*\log R$, we have $m^{(\alpha)}_{(1,b_R]}=\alpha c_*\beta^\alpha\log R\le1$, so Lemma~\ref{lem:remove-cutoffs} applies. By the definition of $c_*$, $(R^{d/\alpha}/b_R)^{\alpha-1}=R^{-1/\alpha}$. Since $\log R\ge1$, also $\beta\le(\beta^\alpha\log R)^{1/\alpha}$. Hence the right-hand side of \eqref{eq:remove-cutoffs} is at most
\[
C\Big(\big(1+(\alpha c_*)^{1/\alpha}\big)\big(\beta^\alpha\log R\big)^{1/\alpha}+2R^{-1/\alpha}\Big),
\]
which is the bound of Theorem~\ref{thm:quant} with a larger constant.
\end{proof}

\section{Wasserstein estimates}\label{sec:wasserstein}

We prove Theorem~\ref{thm:wasserstein-rates}. Throughout this section, $t>0$ is fixed,
\begin{equation}\label{eq:wass-setup}
p:=\frac{\alpha+\min(2,1+2/d)}2,\qquad
\widehat c_*:=\frac d\alpha+\frac1{\alpha-1},\qquad
b:=R^{\widehat c_*},\qquad I:=(a,b],\quad 0<a<1.
\end{equation}
We take $0<\beta\le1$, $R\ge e$ and $\lambda_R=\beta^\alpha\log R\le c_0$, where $c_0\le(\alpha\widehat c_*)^{-1}$. Thus $m_{(1,b]}^{(\alpha)}\le1$. Constants in this section depend only on $d,\alpha,t$, unless another dependence is stated. Proposition~\ref{prop:alpha} gives
\begin{equation}\label{eq:rate-moments}
\LeanMarkDisplay{eq:rate-moments}{Covered}\sup_{0<a<1}\sup_{s\le t,\,y\in\R^d}\E[u_I(s,y)^\alpha]\le C,
\qquad
\sup_{0<a<1}\sup_{s\le t,\,y\in\R^d}\E[|u_I(s,y)-1|^\alpha]
\le C\beta^\alpha(1+\log b).
\end{equation}

\subsection{The stable semigroup}\label{sec:semigroup}

Put
\[
\kappa_R(s,y):=R^{-d/\alpha}\Phi_R(s,y),\qquad
g_R(s):=\int_{\R^d}\kappa_R(s,y)^\alpha\,\mathrm dy,
\qquad
\sigma_R(s):=\left(c_\alpha\int_s^t g_R(r)\,\mathrm dr\right)^{1/\alpha}.
\]
The bound \eqref{eq:heat-layer}, and $|x^\alpha-y^\alpha|\le\alpha|x-y|$ for $x,y\in[0,1]$, imply
\[
2^d-C R^{-1}\sqrt{t-s}\le g_R(s)\le2^d,\qquad 0<s<t.
\]
Consequently, after increasing $R_0=R_0(d,\alpha,t)$,
\begin{equation}\label{eq:rate-clock}
\LeanMarkDisplay{eq:rate-clock}{Covered}2^{d-1}\le g_R(s)\le2^d,\qquad
c(t-s)^{1/\alpha}\le\sigma_R(s)\le C(t-s)^{1/\alpha},
\qquad 0<s<t,\quad R\ge R_0.
\end{equation}
Here $c_\alpha$ is the constant in \eqref{eq:c-alpha}.

Let $X\sim S_\alpha(1,1,0)$, and let $\mathcal A$ denote the infinitesimal generator of the centered $\alpha$-stable L\'evy process with only positive jumps and L\'evy measure $\nu_\alpha$.
For a smooth test function $\varphi$,
\[
(\mathcal A\varphi)(x)=\int_0^\infty
\big(\varphi(x+z)-\varphi(x)-z\varphi'(x)\big)\,\nu_\alpha(\mathrm dz).
\]

Write $(P_r)_{r\ge0}$ for the stable semigroup. For $f$ in the domain of $\mathcal A$, the Kolmogorov backward equation is $\partial_r P_r f=\mathcal A P_r f$ \cite[Theorem~19.6, p.~372]{Kal}. In Lemma~\ref{lem:stable-smoothing}, $\Psi(s,\cdot)=P_{\tau_R(s)}f$ with $\tau_R(s)=\sigma_R(s)^\alpha/c_\alpha=\int_s^t g_R(r)\,\mathrm dr$. Differentiating with respect to $s$ gives
\[
\partial_s \Psi(s,\cdot)
=\tau_R'(s)\,\mathcal A P_{\tau_R(s)}f
=-g_R(s)\,\mathcal A \Psi(s,\cdot).
\]

\LeanMark{lem:stable-smoothing}{Covered}
\begin{lemma}\label{lem:stable-smoothing}
For a $1$-Lipschitz function $f$, set $\Psi(s,x):=\E[f(x+\sigma_R(s)X)]$, $0\le s<t$.
Then $\partial_s \Psi(s,x)=-g_R(s)\,\big(\mathcal A \Psi(s,\cdot)\big)(x)$ for $0<s<t$ and $x\in\R$, and
\begin{equation}\label{eq:stable-smoothing}
\begin{aligned}
\|\Psi_x(s,\cdot)\|_\infty&\le1,&
\|\Psi_{xx}(s,\cdot)\|_\infty&\le C(t-s)^{-1/\alpha},\\
\|\mathcal A \Psi(s,\cdot)\|_\infty&\le C(t-s)^{-(\alpha-1)/\alpha},&
\operatorname{Lip}(\mathcal A \Psi(s,\cdot))&\le C(t-s)^{-1}.
\end{aligned}
\end{equation}
Moreover,
\[
\int_0^t\|\partial_s \Psi(s,\cdot)\|_\infty\,\mathrm ds\le\E[|X|]\,\sigma_R(0),
\qquad
\|\Psi(s,\cdot)-f\|_\infty\le\E[|X|]\,\sigma_R(s).
\]
All these bounds are uniform over $1$-Lipschitz $f$ and $R\ge R_0$.
\end{lemma}

\begin{proof}
Fourier inversion gives a bounded smooth density $\varpi$ for $X$, i.e.,
$\varpi$ is a bounded, infinitely differentiable function on $\R$ such that
\[
\Pp(X\in A)=\int_A\varpi(x)\,\mathrm dx
\qquad\text{for every Borel set }A\subset\R.
\]

By \cite[Lemma~A.1, (A.2), p.~1403]{CNX21}, applied with skewness $1$ and time $1$,
\[
|\varpi'(x)|\le C(1+|x|)^{-1-\alpha}.
\]
Hence $\varpi'$, $x\varpi'$ and $(x\varpi)'$ are integrable. Also $\E[|X|]<\infty$, since $\alpha>1$.

First take a smooth $1$-Lipschitz $f$ whose derivatives of positive order are bounded. Differentiation and integration by parts give, writing $\sigma=\sigma_R(s)$,
\[
\|\Psi_{xx}(s,\cdot)\|_\infty\le\sigma^{-1}\|\varpi'\|_1,
\qquad
\|\partial_s \Psi(s,\cdot)\|_\infty\le|\sigma_R'(s)|\E[|X|],
\]
and
\[
\partial_x\partial_s \Psi(s,x)
=-\frac{\sigma_R'(s)}{\sigma_R(s)}
\int_\R f'(x+\sigma_R(s)z)(z\varpi(z))'\,\mathrm dz.
\]
Let $L=(L_r)_{r\ge0}$ be the one-dimensional centered $\alpha$-stable L\'evy process with $L_0=0$, only positive jumps, and L\'evy measure $\nu_\alpha$. For each $r>0$, $L_r$ has the same law as $\xi^{(\alpha)}((0,r]\times[0,1]^d)$. Since the cube has volume one, \eqref{eq:cf} gives $L_r\sim S_\alpha((c_\alpha r)^{1/\alpha},1,0)$. The semigroup of $L$ is given by $P_r f(x)=\E[f(x+L_r)]$.

Let $\varphi\in C^2(\R)$ have bounded first and second derivatives, and write $\Delta L_r=L_r-L_{r-}$. Since the continuous martingale part of $L$ is zero, It\^o's formula \cite[Theorem~I.4.57]{JS03} gives, for $h>0$,
\begin{equation}\label{eq:ito-stable-process}
\begin{aligned}
\varphi(x+L_h)-\varphi(x)
&=\int_0^h\varphi'(x+L_{r-})\,\mathrm dL_r\\
&\quad+\sum_{0<r\le h}
\big[\varphi(x+L_r)-\varphi(x+L_{r-})-\varphi'(x+L_{r-})\Delta L_r\big].
\end{aligned}
\end{equation}
At a jump of size $z=\Delta L_r$ from $y=x+L_{r-}$, Taylor's formula and the bound on $\varphi'$ give
\begin{equation}\label{eq:stable-jump-majorant}
\big|\varphi(y+z)-\varphi(y)-z\varphi'(y)\big|
\le D_\varphi(z):=
\begin{cases}
\tfrac12\|\varphi''\|_\infty z^2,&0<z\le1,\\
2\|\varphi'\|_\infty z,&z>1.
\end{cases}
\end{equation}
Since $\nu_\alpha(\mathrm dz)=\alpha z^{-1-\alpha}\,\mathrm dz$ and $1<\alpha<2$,
\[
\int_0^1 z^2\,\nu_\alpha(\mathrm dz)
=\alpha\int_0^1 z^{1-\alpha}\,\mathrm dz=\frac{\alpha}{2-\alpha},
\qquad
\int_1^\infty z\,\nu_\alpha(\mathrm dz)
=\alpha\int_1^\infty z^{-\alpha}\,\mathrm dz=\frac{\alpha}{\alpha-1}.
\]
Integrating the Taylor bound therefore gives, uniformly in $y\in\R$,
\[
\int_0^\infty\big|\varphi(y+z)-\varphi(y)-z\varphi'(y)\big|\,\nu_\alpha(\mathrm dz)
\le \frac{\alpha}{2(2-\alpha)}\|\varphi''\|_\infty
+\frac{2\alpha}{\alpha-1}\|\varphi'\|_\infty .
\]
Let $\widetilde N_L$ be the compensated jump measure of $L$. Split the stochastic integral at jump size $1$ by writing
\[
\int_0^h\varphi'(x+L_{r-})\,\mathrm dL_r=J_1(h)+J_2(h),\qquad
J_i(h):=\int_{(0,h]\times I_i}\varphi'(x+L_{r-})z\,\widetilde N_L(\mathrm dr,\mathrm dz),
\]
where $I_1=(0,1]$ and $I_2=(1,\infty)$. The It\^o isometry \eqref{eq:poisson-L2} and the first-moment bound \eqref{eq:poisson-L1} give, respectively,
\[
\begin{aligned}
\E\big[|J_1(h)|^2\big]
&=\int_0^h\E\big[|\varphi'(x+L_{r-})|^2\big]\,\mathrm dr
  \int_0^1 z^2\,\nu_\alpha(\mathrm dz)
  \le \frac{\alpha h}{2-\alpha}\|\varphi'\|_\infty^2,\\
\E\big[|J_2(h)|\big]
&\le 2\int_0^h\E\big[|\varphi'(x+L_{r-})|\big]\,\mathrm dr
  \int_1^\infty z\,\nu_\alpha(\mathrm dz)
  \le \frac{2\alpha h}{\alpha-1}\|\varphi'\|_\infty .
\end{aligned}
\]
Thus the small-jump integral is a square-integrable martingale, and the large-jump integral has mean zero by predictable compensation. Taking expectations in \eqref{eq:ito-stable-process} and integrating the jump correction against $\mathrm dr\,\nu_\alpha(\mathrm dz)$ gives
\[
P_h\varphi(x)-\varphi(x)=\int_0^h P_r(\mathcal A\varphi)(x)\,\mathrm dr.
\]
By \eqref{eq:stable-jump-majorant} and dominated convergence, $\mathcal A\varphi$ is bounded and continuous. Since $L_r\to0$ almost surely as $r\downarrow0$, it follows that $(P_h\varphi(x)-\varphi(x))/h\to(\mathcal A\varphi)(x)$ as $h\downarrow0$. Taking $\varphi=P_r f$ and using $P_hP_r=P_{r+h}$ yields $\partial_r P_r f=\mathcal A P_r f$ for the smooth $f$ considered here. Substituting $r=\tau_R(s)$ gives $\partial_s \Psi=-g_R\mathcal A \Psi$. Since
\[
\sigma_R'(s)=-\frac{c_\alpha g_R(s)}\alpha\sigma_R(s)^{1-\alpha},
\]
the bounds on $\partial_s\Psi$ and $\partial_x\partial_s\Psi$ yield
\[
\|\mathcal A \Psi(s,\cdot)\|_\infty\le C\sigma_R(s)^{1-\alpha},
\qquad
\operatorname{Lip}(\mathcal A \Psi(s,\cdot))\le C\sigma_R(s)^{-\alpha}.
\]
Equation~\eqref{eq:rate-clock} proves \eqref{eq:stable-smoothing}. Integrating $|\sigma_R'|$ gives the bound on $\int_0^t\|\partial_s\Psi(s,\cdot)\|_\infty\,\mathrm ds$, and $|f(x+\sigma X)-f(x)|\le\sigma|X|$ gives the bound on $\|\Psi(s,\cdot)-f\|_\infty$. Finally, mollifying $f$ preserves its Lipschitz constant and approximates it uniformly. The integral representations of $\Psi_{xx}$, $\partial_s\Psi$ and $\partial_x\partial_s\Psi$ in terms of $\varpi$, with $f'$ interpreted almost everywhere, justify passage to an arbitrary Lipschitz $f$ on compact subintervals of $[0,t)$.
\end{proof}

Let
\[
\mathcal L_R(t):=\int_0^t\int_{\R^d}\kappa_R(s,y)\,\xi^{(\alpha)}(\mathrm ds,\mathrm dy).
\]
The stable integral exists because, by the definition of $g_R$ and \eqref{eq:rate-clock},
\[
\int_0^t\int_{\R^d}\kappa_R(s,y)^\alpha\,\mathrm dy\,\mathrm ds
=\int_0^t g_R(s)\,\mathrm ds\le 2^d t<\infty.
\]
It can also be constructed using \eqref{eq:poisson-L2} for marks in $(0,1]$ and \eqref{eq:poisson-L1} for marks in $(1,\infty)$, since $\kappa_R$ is bounded and
$\int_0^t\int_{\R^d}\kappa_R(s,y)\,\mathrm dy\,\mathrm ds=tR^{-d/\alpha}\leb(Q_R)<\infty$.
By \eqref{eq:cf}, $\mathcal L_R(t)\overset d=\sigma_R(0)X$, and hence $\Psi(0,0)=\E[f(\mathcal L_R(t))]$. If
\[
\ell_R:=\left(\frac{\int_0^t\int_{\R^d}\Phi_R(s,y)^\alpha\,\mathrm dy\,\mathrm ds}{2^dtR^d}\right)^{1/\alpha},
\]
then $\mathcal L_R(t)\overset d=\ell_R Z_t$ and $0\le\ell_R\le1$. The bound \eqref{eq:heat-layer} gives
\[
0\le1-\ell_R\le1-\ell_R^\alpha
\le\frac{\alpha c_d\sqrt t}{2^dR}.
\]
Consequently,
\begin{equation}\label{eq:stable-law-boundary}
\LeanMarkDisplay{eq:stable-law-boundary}{Covered}d_{\mathbb W}(\mathcal L_R(t),Z_t)
\le(1-\ell_R)\E[|Z_t|]\le CR^{-1}.
\end{equation}

\subsection{Comparison of \texorpdfstring{$M_t$}{M\_t} with \texorpdfstring{$\mathcal L_R(t)$}{L\_R(t)}}\label{sec:comparison}

Use the version of $u_I$ given by the series \eqref{eq:cutoff-series}, and let
\begin{equation}\label{eq:Ms}
M_s:=\int_{(0,s]\times\R^d\times I}
\kappa_R(r,w)u_I(r,w)z\,\Nt(\mathrm dr,\mathrm dw,\mathrm dz),
\qquad 0\le s\le t,
\end{equation}
with its c\`adl\`ag version. In particular, Lemma~\ref{lem:averaged} gives
\[
M_t=\frac1{\beta R^{d/\alpha}}\int_{Q_R}(u_I(t,x)-1)\,\mathrm dx.
\]
For a $1$-Lipschitz function $f$, let $\Psi$ be as in Lemma~\ref{lem:stable-smoothing}, put
\[
h_s(x):=(\mathcal A \Psi(s,\cdot))(x),\qquad
\mathcal V(s,x;c):=\Psi(s,x+c)-\Psi(s,x)-c\,\Psi_x(s,x),
\]
and define $\psi(x):=x^\alpha-1-\alpha(x-1)$ for $x\ge0$.

\LeanMark{lem:stable-comparison}{Covered}
\begin{lemma}\label{lem:stable-comparison}
Let $0<a<1$, $0<\beta\le1$, $R\ge R_0$ and $\lambda_R\le c_0$. Then
\begin{equation}\label{eq:stable-comparison-identity}
\E[f(M_t)]-\E[f(\mathcal L_R(t))]=T_1+T_2-E_a-E_b,
\end{equation}
where
\[
\begin{aligned}
T_1&:=\E\Bigl[\int_0^t\int_{\R^d}
\kappa_R(s,y)^\alpha\psi(u_I(s,y))h_s(M_s)\,\mathrm dy\,\mathrm ds\Bigr],\\
T_2&:=\alpha\E\Bigl[\int_0^t\int_{\R^d}
\kappa_R(s,y)^\alpha(u_I(s,y)-1)h_s(M_s)\,\mathrm dy\,\mathrm ds\Bigr],\\
E_a&:=\E\Bigl[\int_0^t\int_{\R^d}\int_{(0,a]}
\mathcal V(s,M_s;\kappa_R(s,y)u_I(s,y)z)\,
\nu_\alpha(\mathrm dz)\,\mathrm dy\,\mathrm ds\Bigr],\\
E_b&:=\E\Bigl[\int_0^t\int_{\R^d}\int_{(b,\infty)}
\mathcal V(s,M_s;\kappa_R(s,y)u_I(s,y)z)\,
\nu_\alpha(\mathrm dz)\,\mathrm dy\,\mathrm ds\Bigr].
\end{aligned}
\]
These integrals converge absolutely, and
\begin{align}
|T_1|&\le C\beta^\alpha(1+\log b),\label{eq:stable-comparison-T1}\\
|T_2|&\le C\beta R^{-d(\alpha-1)/\alpha},\label{eq:stable-comparison-T2}\\
|E_a|&\le C(b,R)a^{p-\alpha},\qquad
|E_b|\le C\left(\frac{R^{d/\alpha}}b\right)^{\alpha-1}.
\label{eq:stable-comparison-cutoffs}
\end{align}
The constant $C(b,R)$ does not depend on $a$, $\beta$ or $f$. If $f$ is convex, then $T_1,E_a,E_b\ge0$.
\end{lemma}

\begin{proof}
\emph{Integrability and the comparison identity.}
Since $u_I\ge0$ and $\E[u_I]=1$, predictable compensation gives
\begin{equation}\label{eq:M-integrable}
\E\Bigl[\int_{(0,t)\times\R^d\times I}
\kappa_R(s,y)u_I(s,y)z\,(N+\mu)(\mathrm ds,\mathrm dy,\mathrm dz)\Bigr]
=2tR^{-d/\alpha}\leb(Q_R)\int_Iz\,\nu_\alpha(\mathrm dz)<\infty.
\end{equation}
Thus $M$ is an integrable martingale of finite variation; its possibly infinitely many jumps are absolutely summable. By Lemma~\ref{lem:amplitude} and \eqref{eq:rate-moments},
\begin{equation}\label{eq:rate-martingale-moment}
\sup_{0\le s\le t}\E[|M_s|]\le C,
\qquad
\E[|M_t-M_{t'}|]\le C(t-t')^{1/\alpha},\quad 0<t'<t.
\end{equation}
Indeed, the space-time integral of the $\alpha$-moment of the integrand over $(t',t)$ is at most $C\int_{t'}^t g_R(s)\,\mathrm ds\le C(t-t')$.

For $c\ge0$,
\[
|\mathcal V(s,x;c)|\le
\min\left(\tfrac12\|\Psi_{xx}(s,\cdot)\|_\infty c^2,\,2c\right).
\]
Consequently,
\[
\int_0^\infty|\mathcal V(s,x;cz)|\,\nu_\alpha(\mathrm dz)
\le C\|\Psi_{xx}(s,\cdot)\|_\infty^{\alpha-1}c^\alpha.
\]
Together with \eqref{eq:rate-moments} and \eqref{eq:stable-smoothing}, this shows that the expected integral of $|\mathcal V|$ over all marks and all $0<s<t$ is finite, since
\[
\int_0^t g_R(s)(t-s)^{-(\alpha-1)/\alpha}\,\mathrm ds<\infty.
\]

Fix $0<t'<t$. The process $M$ of \eqref{eq:Ms} starts at $M_0=0$, has finite variation and has no continuous martingale part. It can jump only at the times $\tau_i\le t$ of the atoms $\mathbf e_i=(\tau_i,\eta_i,\zeta_i)$ with $\zeta_i\in I$, and its jump at time $\tau_i$ is
\[
M_{\tau_i}-M_{\tau_i-}=\kappa_R(\tau_i,\eta_i)\,u_I(\tau_i,\eta_i)\,\zeta_i,
\qquad\text{where }M_{s-}:=\lim_{r\uparrow s}M_r .
\]
It\^o's formula \cite[Theorem~I.4.57]{JS03}, applied to the semimartingale $(s,M_s)$, $0\le s\le t'$, and to the function $\Psi$, gives
\begin{equation}\label{eq:ito-M}
\begin{aligned}
\Psi(t',M_{t'})-\Psi(0,0)
&=\int_0^{t'}\partial_s\Psi(s,M_{s-})\,\mathrm ds\\
&\quad+\int_{(0,t']\times\R^d\times I}\Psi_x(s,M_{s-})\,\kappa_R(s,y)\,u_I(s,y)\,z\,\Nt(\mathrm ds,\mathrm dy,\mathrm dz)\\
&\quad+\int_{(0,t']\times\R^d\times I}\mathcal V\big(s,M_{s-};\kappa_R(s,y)u_I(s,y)z\big)\,N(\mathrm ds,\mathrm dy,\mathrm dz).
\end{aligned}
\end{equation}
The second term on the right-hand side of \eqref{eq:ito-M} is the stochastic integral $\int_{(0,t']}\Psi_x(s,M_{s-})\,\mathrm dM_s$. By the definition of $\mathcal V$, the third term is the sum, over the jump times $s\le t'$ of $M$, of $\Psi(s,M_s)-\Psi(s,M_{s-})-\Psi_x(s,M_{s-})(M_s-M_{s-})$. There is no term with $\Psi_{xx}$, because $M$ has no continuous martingale part.

We take expectations in \eqref{eq:ito-M}. The integrands of the second and third terms are in $\calP$, because $s\mapsto M_{s-}$ is left-continuous and adapted and $u_I$ is predictable. In the second term, $|\Psi_x|\le1$ by \eqref{eq:stable-smoothing}, so by \eqref{eq:M-integrable} the integrand is integrable with respect to $\mu$, and by predictable compensation (Section~\ref{sec:cutoff}) the integral with respect to $\Nt=N-\mu$ has expectation zero. In the third term, the integrand is integrable with respect to $\mu$ by the bound on $\int_0^\infty|\mathcal V(s,x;cz)|\,\nu_\alpha(\mathrm dz)$ above; by predictable compensation, applied to its positive and negative parts, the expectation of the third term is
\[
\E\Bigl[\int_0^{t'}\!\!\int_{\R^d}\int_I\mathcal V\big(s,M_{s-};\kappa_R(s,y)u_I(s,y)z\big)\,\nu_\alpha(\mathrm dz)\,\mathrm dy\,\mathrm ds\Bigr].
\]
A c\`adl\`ag path has at most countably many jumps, so $M_{s-}=M_s$ for Lebesgue-almost every $s$, and $M_{s-}$ can be replaced by $M_s$ in the first term of \eqref{eq:ito-M} and in the expectation of the third term. Hence
\[
\E[\Psi(t',M_{t'})]-\Psi(0,0)
=\E\Bigl[\int_0^{t'}\Big(
\partial_s \Psi(s,M_s)+\int_{\R^d}\int_I
\mathcal V\big(s,M_s;\kappa_R(s,y)u_I(s,y)z\big)\,
\nu_\alpha(\mathrm dz)\,\mathrm dy\Big)\mathrm ds\Bigr].
\]
The bound on $\|\Psi(s,\cdot)-f\|_\infty$ in Lemma~\ref{lem:stable-smoothing} and \eqref{eq:rate-martingale-moment} give
\[
\E\bigl[\big|\Psi(t',M_{t'})-f(M_t)\big|\bigr]\le C(t-t')^{1/\alpha}.
\]
We can therefore let $t'\uparrow t$, obtaining
\[
\E[f(M_t)]-\E[f(\mathcal L_R(t))]
=\E\Bigl[\int_0^t\left(
\partial_s \Psi(s,M_s)+\int_{\R^d}\int_I
\mathcal V(s,M_s;\kappa_R(s,y)u_I(s,y)z)\,
\nu_\alpha(\mathrm dz)\,\mathrm dy\right)\mathrm ds\Bigr].
\]
Here $\Psi(0,0)=\E[f(\mathcal L_R(t))]$, and the time derivative is integrable by Lemma~\ref{lem:stable-smoothing}. By the definition of $\nu_\alpha$ after \eqref{eq:noise} and the change of variables $z\mapsto z/c$,
\[
\int_0^\infty\mathcal V(s,x;cz)\,\nu_\alpha(\mathrm dz)
=c^\alpha h_s(x),\qquad c\ge0.
\]
Subtracting the integrals over the marks in $(0,a]$ and $(b,\infty)$, using $\partial_s \Psi=-g_Rh_s$ and $\int\kappa_R^\alpha=g_R$, and writing $u_I^\alpha-1=\psi(u_I)+\alpha(u_I-1)$ proves \eqref{eq:stable-comparison-identity}. Also $0\le\psi(x)\le|x-1|^\alpha$ for $x\ge0$, by the subadditivity of $x\mapsto x^{\alpha-1}$. Hence \eqref{eq:rate-moments} and \eqref{eq:stable-smoothing} imply \eqref{eq:stable-comparison-T1}.

\emph{The effect of inserting one atom.}
For each fixed deterministic $s\in(0,t)$, integrating \eqref{eq:cutoff-mild}, written at time $s$, against $\Phi_R(s,\cdot)$ and using the heat semigroup identity gives, almost surely,
\begin{equation}\label{eq:weighted-cutoff-mass}
M_s=\frac{R^{-d/\alpha}}\beta
\int_{\R^d}\Phi_R(s,x)(u_I(s,x)-1)\,\mathrm dx.
\end{equation}
The exchange of integrals is justified by applying Tonelli to the nonnegative integrals against $N$ and $\mu$: their combined expectation before dividing by $\beta R^{d/\alpha}$ is
\[
2\beta s\,\leb(Q_R)\int_Iz\,\nu_\alpha(\mathrm dz)<\infty,
\]
and $\rho_{s-r}*\Phi_R(s,\cdot)=\Phi_R(r,\cdot)$ for $r<s<t$. The time $s$ must be deterministic: $u_I(s,\cdot)$ uses the atoms strictly before $s$, whereas $M_s$ includes a jump at time $s$.

For a random variable of the form $F=f(N)$, where $f$ is a measurable function on the space of counting measures on $(0,\infty)\times\R^d\times(0,\infty)$, write $D_{\mathbf x}F:=f(N+\delta_{\mathbf x})-f(N)$, keeping the deterministic compensator $\mu$ fixed. Let ${\mathbf x}=(r,w,z)$ with $0<r<s$ and $z\in I$. Splitting the chains of \eqref{eq:cutoff-series} at the inserted atom gives
\begin{equation}\label{eq:add-one-u}
u_I^{N+\delta_{\mathbf x}}(s,x)-u_I^N(s,x)
=\beta z\,u_I(r,w)\mathcal Z_I(r,w;s,x).
\end{equation}
The factors on the right are computed with $N$. Combining this with \eqref{eq:weighted-cutoff-mass} yields
\begin{equation}\label{eq:add-one-mass}
D_{\mathbf x} M_s=R^{-d/\alpha}z\,u_I(r,w)\mathcal H_s(r,w)\ge0,
\qquad
\mathcal H_s(r,w):=\int_{\R^d}
\mathcal Z_I(r,w;s,x)\Phi_R(s,x)\,\mathrm dx.
\end{equation}
Identities \eqref{eq:add-one-u} and \eqref{eq:add-one-mass} hold for $\Pp\otimes\mu$-almost every $(\omega,\mathbf x)$ with $\mathbf x\in(0,s)\times\R^d\times I$.
To obtain \eqref{eq:add-one-mass}, we apply \eqref{eq:weighted-cutoff-mass} with $N$ replaced by $N+\delta_{\mathbf x}$.
This is justified by the Mecke formula \cite[Theorem~4.4]{LP}, applied on each set of a countable cover of $(0,s)\times\R^d\times I$ by sets of finite $\mu$-measure: an identity that holds $\Pp$-a.s.\ for $N$ also holds for $N+\delta_{\mathbf x}$, for $\Pp\otimes\mu$-almost every $(\omega,\mathbf x)$.
In particular, for $\Pp\otimes\mu$-almost every $(\omega,\mathbf x)$, $M_s$ and $u_I(s,\cdot)$ computed with $N+\delta_{\mathbf x}$ are finite.

The random variables $u_I(r,w)$ and $\mathcal H_s(r,w)$ depend on the disjoint deterministic time intervals $(0,r)$ and $(r,s)$ and are independent. By \eqref{eq:green-mean} and the heat semigroup identity,
\begin{equation}\label{eq:add-one-mean}
\LeanMarkDisplay{eq:add-one-mean}{Covered}\E[\mathcal H_s(r,w)]=\Phi_R(r,w)\le1,
\qquad
\E[D_{\mathbf x} M_s]=R^{-d/\alpha}z\Phi_R(r,w)\le R^{-d/\alpha}z.
\end{equation}

\emph{The term $T_2$.}
Fix deterministic $s\in(0,t)$ and $y\in\R^d$, and put $h=h_s$. This is a bounded Lipschitz function. Multiply \eqref{eq:cutoff-mild} at $(s,y)$ by $h(M_s)$ and apply the Mecke formula. Inserting an atom at time $r$ does not change the predictable value $u_I(r,w)$, so
\[
\begin{aligned}
\E[(u_I(s,y)-1)h(M_s)]
&=\beta\int_0^s\int_{\R^d}\int_I\rho_{s-r}(y-w)z
\\
&\qquad\times
\E\left[u_I(r,w)\big(h(M_s+D_{\mathbf x} M_s)-h(M_s)\big)\right]
\nu_\alpha(\mathrm dz)\,\mathrm dw\,\mathrm dr.
\end{aligned}
\]
Every term before subtraction is integrable because $h$ is bounded and $\int_Iz\,\nu_\alpha(\mathrm dz)<\infty$.

Use
\[
|h(M_s+D_{\mathbf x} M_s)-h(M_s)|
\le\min\big(2\|h\|_\infty,\operatorname{Lip}(h)D_{\mathbf x} M_s\big)
\]
and, for $A,B\ge0$,
\[
\int_0^\infty z\min(A,Bz)\,\nu_\alpha(\mathrm dz)
=\frac{\alpha}{(2-\alpha)(\alpha-1)}A^{2-\alpha}B^{\alpha-1}.
\]
Extending this nonnegative bound from $I$ to all marks, and applying \eqref{eq:add-one-mass}, leaves the moment
\[
\E\big[u_I(r,w)^\alpha\mathcal H_s(r,w)^{\alpha-1}\big]
=\E[u_I(r,w)^\alpha]\,\E[\mathcal H_s(r,w)^{\alpha-1}]
\le C\big(\E[\mathcal H_s(r,w)]\big)^{\alpha-1}\le C.
\]
Here we used independence, \eqref{eq:rate-moments}, and Jensen's inequality, since $0<\alpha-1<1$. Therefore
\[
\big|\E[(u_I(s,y)-1)h_s(M_s)]\big|
\le C\beta R^{-d(\alpha-1)/\alpha}
\|h_s\|_\infty^{2-\alpha}\operatorname{Lip}(h_s)^{\alpha-1},
\]
where $\int_0^s\int\rho_{s-r}(y-w)\,\mathrm dw\,\mathrm dr=s\le t$ has been absorbed into the constant. By \eqref{eq:stable-smoothing}, the product $\|h_s\|_\infty^{2-\alpha}\operatorname{Lip}(h_s)^{\alpha-1}$ is bounded by
\[
C(t-s)^{-2(\alpha-1)/\alpha}.
\]
This is integrable on $(0,t)$ because $\alpha<2$. Integrating against $\alpha\kappa_R(s,y)^\alpha\,\mathrm dy\,\mathrm ds$ and using $g_R\le2^d$ proves \eqref{eq:stable-comparison-T2}.

\emph{The cut-off errors $E_a,E_b$.}
The inequality $|\mathcal V(s,x;c)|\le2c$ and $\E[u_I]=1$ give
\[
|E_b|\le\frac{2\alpha}{\alpha-1}b^{1-\alpha}
\int_0^t\int_{\R^d}\kappa_R(s,y)\,\mathrm dy\,\mathrm ds
=C\left(\frac{R^{d/\alpha}}b\right)^{\alpha-1}.
\]
To bound $E_a$, which involves only the marks in $(0,a]$, we use a bound on $\mathcal V(s,x;c)$ of order $c^p$, where $1<p<2$ is the exponent in \eqref{eq:wass-setup}. Since $|\mathcal V(s,x;c)|\le\min\big(\tfrac12\|\Psi_{xx}(s,\cdot)\|_\infty c^2,\,2c\big)$ and $\min(A,B)\le A^{p-1}B^{2-p}$ for $A,B\ge0$,
\[
|\mathcal V(s,x;c)|\le2^{3-2p}\|\Psi_{xx}(s,\cdot)\|_\infty^{p-1}c^p,\qquad c\ge0.
\]
For each fixed $b$, \cite[Corollary~6.5 and Lemma~5.2]{BCL23}, applied to $\nu_\alpha|_{(0,b]}$ at exponent $p$, bound the kernels divided by the heat kernel uniformly over $0<\beta\le1$ and $0<a<1$. Here $\int_0^b z^p\,\nu_\alpha(\mathrm dz)=\alpha b^{p-\alpha}/(p-\alpha)<\infty$. Integration over the starting point using \cite[(1.18) and (1.19)]{BCL23} and Minkowski's inequality gives
\[
\sup_{0<a<1}\sup_{s\le t,\,y\in\R^d}\E[u_I(s,y)^p]\le C(b).
\]
Since $\int\kappa_R(s,y)^p\,\mathrm dy\le2^dR^{d-dp/\alpha}$, it follows that
\[
|E_a|\le C(b)R^{d-dp/\alpha}a^{p-\alpha}
\int_0^t(t-s)^{-(p-1)/\alpha}\,\mathrm ds
\le C(b,R)a^{p-\alpha}.
\]
The time integral is finite because $p<2<\alpha+1$, and $p>\alpha$ makes the bound on $|E_a|$ tend to zero as $a\downarrow0$. Finally, for convex $f$, the function $\Psi(s,\cdot)$ is convex. Hence $\mathcal V\ge0$, $h_s\ge0$ and $\psi\ge0$, which proves $T_1,E_a,E_b\ge0$.
\end{proof}

To pass from $u_I$ to $u^{(\beta)}$, note that $u_R^{(\beta)}(t)-M_t=\mathcal R_1+\mathcal R_2$, with $\mathcal R_1$ and $\mathcal R_2$ defined in \eqref{eq:R-decomp}. Theorem~\ref{thm:existence} and dominated convergence in $x$ give $\E[|\mathcal R_1|]\to0$ as $a\downarrow0$, and \eqref{eq:R2-bound} bounds $\E[|\mathcal R_2|]$. Hence, for fixed $R$ and $\beta$ and with $b=R^{\widehat c_*}$,
\begin{equation}\label{eq:rate-cutoff-removal}
\E[|u_R^{(\beta)}(t)-M_t|]
\le o_a(1)+C\left(\frac{R^{d/\alpha}}b\right)^{\alpha-1}
=o_a(1)+CR^{-1},
\end{equation}
where $o_a(1)$ tends to zero as $a\downarrow0$. Thus the bounds obtained from \eqref{eq:stable-comparison-identity} for $M_t$ also hold for $u_R^{(\beta)}(t)$, with an additional error $CR^{-1}$, after letting $a\downarrow0$: $E_a$ vanishes by \eqref{eq:stable-comparison-cutoffs}, and all other bounds are uniform in $a$.

\subsection{The upper bound}\label{sec:upper}

\begin{proof}[Proof of the upper bound in Theorem~\ref{thm:wasserstein-rates}]
Let $f$ be $1$-Lipschitz. Lemma~\ref{lem:stable-comparison}, with $b=R^{\widehat c_*}$, gives
\[
\limsup_{a\downarrow0}
\big|\E[f(M_t)]-\E[f(\mathcal L_R(t))]\big|
\le C\left(\beta^\alpha(1+\log b)
+\beta R^{-d(\alpha-1)/\alpha}+R^{-1}\right).
\]
Together with \eqref{eq:rate-cutoff-removal} and \eqref{eq:stable-law-boundary}, this proves
\[
\big|\E[f(u_R^{(\beta)}(t))]-\E[f(Z_t)]\big|
\le C\left(\lambda_R+\beta R^{-d(\alpha-1)/\alpha}+R^{-1}\right).
\]
Young's inequality yields
\[
\beta R^{-d(\alpha-1)/\alpha}
\le\frac{\beta^\alpha}\alpha+\frac{\alpha-1}\alpha R^{-d}
\le C(\lambda_R+R^{-1}),\qquad R\ge e.
\]
The constants do not depend on $f$. By the Kantorovich--Rubinstein formula \cite[Theorem~1.14]{Vil03}, $d_{\mathbb W}(u_R^{(\beta)}(t),Z_t)$ is the supremum of $|\E[f(u_R^{(\beta)}(t))]-\E[f(Z_t)]|$ over $1$-Lipschitz $f$. This proves the upper bound.
\end{proof}

\subsection{The lower bound}\label{sec:lower-wasserstein}

\begin{proof}[Proof of the lower bound in Theorem~\ref{thm:wasserstein-rates}]
Fix $0<a<1$, with $b=R^{\widehat c_*}$ and $I=(a,b]$ as in \eqref{eq:wass-setup}. Let $M_s$ and
$\psi(x)=x^\alpha-1-\alpha(x-1)$ be as in
Lemma~\ref{lem:stable-comparison}. We apply its comparison identity with
$f(x)=|x|$. This is allowed: $\Psi(s,\cdot)$ has bounded first and second derivatives for $s<t$, and the passage $t'\uparrow t$ uses only that $f$ is $1$-Lipschitz.
The bounds on $T_2$, $E_a$ and $E_b$ in Lemma~\ref{lem:stable-comparison}, together with \eqref{eq:rate-cutoff-removal} and \eqref{eq:stable-law-boundary}, give
\begin{equation}\label{eq:rate-lower-reduction}
d_{\mathbb W}(u_R^{(\beta)}(t),Z_t)
\ge \E[|u_R^{(\beta)}(t)|]-\E[|Z_t|]
\ge T_1-C\beta R^{-d(\alpha-1)/\alpha}-CR^{-1}-o_a(1),
\end{equation}
where $o_a(1)\ge0$ tends to zero as $a\downarrow0$ for each fixed $R,\beta,b$.
We will bound $T_1$ from below uniformly in $a$.

\emph{The function $\mathcal Av$ on $[t/2,3t/4]$.}
Set $\Theta:=[t/2,3t/4]$. Write
\[
\Psi(s,x)=\E[|x+\sigma_R(s)X|],
\qquad X\sim S_\alpha(1,1,0),\qquad
\sigma_R(s)^\alpha=c_\alpha\int_s^t g_R(r)\,\mathrm dr,
\]
where $g_R(r)=R^{-d}\int_{\R^d}\Phi_R(r,y)^\alpha\,\mathrm dy$.
For sufficiently large $R$, \eqref{eq:rate-clock} implies
\[
0<\sigma_-:=\big(c_\alpha2^{d-1}t/4\big)^{1/\alpha}
\le\sigma_R(s)\le
\big(c_\alpha2^dt/2\big)^{1/\alpha}=: \sigma_+<\infty,
\qquad s\in\Theta.
\]
For $x\ne0$, direct integration gives
\[
\int_0^\infty\big(|x+z|-|x|-z\sgn(x)\big)\,\nu_\alpha(\mathrm dz)
=\begin{cases}
\dfrac2{\alpha-1}(-x)^{1-\alpha},&x<0,\\
0,&x>0.
\end{cases}
\]
The integrand is nonnegative. Since $X$ has a density, Tonelli's theorem
therefore gives
\begin{equation}\label{eq:absolute-generator}
\LeanMarkDisplay{eq:absolute-generator}{Covered}(\mathcal A \Psi)(s,x)=\frac2{\alpha-1}
\E\Big[(-x-\sigma_R(s)X)^{1-\alpha};\ x+\sigma_R(s)X<0\Big]\ge0.
\end{equation}

Since $1<\alpha<2$, the law of $X$ has support $\R$; see \cite[p.~16]{ST94}.
Consequently, for any fixed $K>0$, we can choose
$A>(K+1)/\sigma_-$ and $B>A$ with
$\Pp(-B\le X\le-A)>0$. On this event, for $s\in\Theta$ and $|x|\le K$,
\[
1\le -x-\sigma_R(s)X\le K+\sigma_+B.
\]
It follows from \eqref{eq:absolute-generator} that
\begin{equation}\label{eq:absolute-generator-positive}
\LeanMarkDisplay{eq:absolute-generator-positive}{Covered}\inf_{s\in\Theta,\,|x|\le K}(\mathcal A \Psi)(s,x)
\ge c_K:=\frac2{\alpha-1}(K+\sigma_+B)^{1-\alpha}
\Pp(-B\le X\le-A)>0.
\end{equation}
The constants $\sigma_\pm$, $A$, $B$ and $c_K$ do not depend on $R\ge R_0$.

\emph{A lower bound from the terms of $U_1$.}
Let $\Theta':=[t/8,t/4]$. For $s\in\Theta$, $r\in\Theta'$ and $w\in y+[-1,1]^d$,
we have $s-r\in[t/4,5t/8]$ and $|y-w|\le\sqrt d$, so
\[
\rho_{s-r}(y-w)\ge
\underline\rho:=\big(5\pi t/4\big)^{-d/2}e^{-2d/t}>0.
\]
Define the event, depending only on atoms with marks in $(a,1]$,
\[
G_{a;s,y}(r,w):=
\left\{u_{(a,1]}(r,w)\ge\frac12,\quad
\mathcal Z_{(a,1]}(r,w;s,y)\ge\frac12\rho_{s-r}(y-w)\right\}.
\]
Lemmas~\ref{lem:cutoff-small} and~\ref{lem:green-small} and Markov's
inequality give
\begin{equation}\label{eq:lower-coefficient-probability}
\Pp\big(G_{a;s,y}(r,w)^c\big)\le C_1\beta^p
\end{equation}
uniformly in $0<a<1$, $s\in\Theta$, $y\in\R^d$, $r\in\Theta'$ and $w\in y+[-1,1]^d$.
Put
\begin{equation}\label{eq:lower-constants}
c_1:=\frac{\underline\rho}{4}e^{-\alpha t/(\alpha-1)},
\qquad K_0:=\max(2,2/c_1),\qquad
\iota_1:=\frac3{4\alpha},\qquad \iota_2:=\frac1{8\alpha}.
\end{equation}
First suppose that $\beta\ge R^{-\iota_1}$.
For fixed $s\in\Theta$ and $y\in\R^d$, retain the atoms $\mathbf e_i=(\tau_i,\eta_i,\zeta_i)$
satisfying
\[
\tau_i\in\Theta',\qquad \eta_i\in y+[-1,1]^d,\qquad
K_0\le\beta \zeta_i\le R^{\iota_2},\qquad G_{a;s,y}(\tau_i,\eta_i).
\]
Denote their finite set of indices by $\mathcal J_{a;s,y}$.
For sufficiently large $R$, all these marks belong to $(1,b]$, since
\[
1<K_0/\beta\le \zeta_i\le R^{\iota_2}/\beta
\le R^{\iota_1+\iota_2}=R^{7/(8\alpha)}<b.
\]
Keeping these terms of $U_1$ in \eqref{eq:large-positive}, and using
$m_{(1,b]}\le\alpha\beta/(\alpha-1)\le\alpha/(\alpha-1)$, gives
\[
u_I(s,y)\ge c_1\sum_{i\in\mathcal J_{a;s,y}}\beta \zeta_i
\qquad\text{almost surely}.
\]
The function $x\mapsto\psi(x)/x^\alpha$ is increasing for $x\ge1$.
Thus $c_\psi:=\psi(2)/2^\alpha>0$ satisfies
$\psi(x)\ge c_\psi x^\alpha$ for $x\ge2$.
If $\mathcal J_{a;s,y}$ is nonempty, then $u_I(s,y)\ge c_1K_0\ge2$.
Using $(\sum_i a_i)^\alpha\ge\sum_i a_i^\alpha$ for nonnegative $a_i$,
we obtain in both the empty and nonempty cases
\begin{equation}\label{eq:lower-psi-sum}
\psi(u_I(s,y))\ge
c_\psi c_1^\alpha\sum_{i\in\mathcal J_{a;s,y}}(\beta \zeta_i)^\alpha.
\end{equation}

\emph{The event $\{|M_s|\le K\}$.}
By Lemma~\ref{lem:stable-comparison}, there is a constant $C_M$ such that
\[
\sup_{0\le s\le t}\E[|M_s|]\le C_M,
\]
uniformly in $0<a<1$, $0<\beta\le1$ and $R\ge R_0$ with $\lambda_R\le c_0$.
Choose $K\ge1$ with $2C_M/K\le1/8$.
For $\mu$-almost every $\mathbf x=(r,w,z)$ with $r\in\Theta'$, $w\in y+[-1,1]^d$ and $K_0\le\beta z\le R^{\iota_2}$, \eqref{eq:add-one-mass} and \eqref{eq:add-one-mean} give
\[
D_{\mathbf x}M_s:=M_s(N+\delta_{\mathbf x})-M_s(N)\ge0,
\qquad
\E[D_{\mathbf x}M_s]\le R^{-d/\alpha}z
\le R^{-(d-7/8)/\alpha}\le R^{-1/(8\alpha)}.
\]
Insertion of $\mathbf x$ does not change $G_{a;s,y}(r,w)$, because
$z>1$. If $|M_s|\le K/2$ and $D_{\mathbf x}M_s\le K/2$, then
$|M_s(N+\delta_{\mathbf x})|\le K$. Hence Markov's inequality and
\eqref{eq:lower-coefficient-probability} imply
\[
\begin{aligned}
&\Pp\big(G_{a;s,y}(r,w),\ |M_s(N+\delta_{\mathbf x})|\le K\big)\\
&\qquad\ge1-C_1\beta^p-\frac{2C_M}{K}
-\frac2K R^{-1/(8\alpha)}\ge\frac12
\end{aligned}
\]
for sufficiently large $R$. Here $C_1\beta^p\le\frac14$ for large $R$, because $\lambda_R\le c_0$.

Multiply \eqref{eq:lower-psi-sum} by $\one_{\{|M_s|\le K\}}$ and apply
the Mecke formula to the retained atoms. With the lower bound $\frac12$ just proved, this gives, uniformly for $s\in\Theta$ and $y\in\R^d$,
\[
\begin{aligned}
\E\big[\psi(u_I(s,y));\ |M_s|\le K\big]
&\ge\frac{c_\psi c_1^\alpha}{2}
\int_{\Theta'}\!\int_{y+[-1,1]^d}\!\int_{K_0/\beta}^{R^{\iota_2}/\beta}
(\beta z)^\alpha\,\nu_\alpha(\mathrm dz)\,\mathrm dw\,\mathrm dr\\
&=\frac{c_\psi c_1^\alpha}{2}\,\frac t8\,2^d\alpha\beta^\alpha
\big(\iota_2\log R-\log K_0\big)\\
&\ge c_2\lambda_R,
\end{aligned}
\]
where the last inequality holds after increasing $R_0$.
The constants do not depend on the lower cut-off $a$.
Since $\psi\ge0$ and $\mathcal A \Psi\ge0$, we may restrict the integral defining
$T_1$ to $s\in\Theta$ and $|M_s|\le K$.
By \eqref{eq:absolute-generator-positive} and $g_R(s)\ge2^{d-1}$,
\begin{equation}\label{eq:rate-T1-lower}
\begin{aligned}
T_1
&\ge c_K R^{-d}\int_\Theta \!\int_{\R^d}\Phi_R(s,y)^\alpha
\E\big[\psi(u_I(s,y));\ |M_s|\le K\big]\,\mathrm dy\,\mathrm ds\\
&\ge c_Kc_2\lambda_R\int_\Theta g_R(s)\,\mathrm ds
\ge c_3\lambda_R.
\end{aligned}
\end{equation}

\emph{The two ranges of $\beta$.}
For $\beta\ge R^{-\iota_1}$, substitute \eqref{eq:rate-T1-lower} into
\eqref{eq:rate-lower-reduction} and let $a\downarrow0$, with
$R,\beta,b$ fixed. This yields
\[
d_{\mathbb W}(u_R^{(\beta)}(t),Z_t)
\ge c_3\lambda_R-C\beta R^{-d(\alpha-1)/\alpha}-CR^{-1}.
\]
For every $\varepsilon>0$, Young's inequality gives
\begin{equation}\label{eq:young-lower}
C\beta R^{-d(\alpha-1)/\alpha}
\le\varepsilon\lambda_R
+C_\varepsilon R^{-d}(\log R)^{-1/(\alpha-1)}.
\end{equation}
Take $\varepsilon=c_3/2$. Since $d\ge1$ and $R\ge e$, it follows that
\[
d_{\mathbb W}(u_R^{(\beta)}(t),Z_t)
\ge\frac{c_3}{2}\lambda_R-CR^{-1}
\qquad\text{when }\beta\ge R^{-\iota_1}.
\]
If instead $0<\beta<R^{-\iota_1}$, then
\[
\lambda_R\le R^{-3/4}\log R\le C R^{-1/2}.
\]
The nonnegativity of $d_{\mathbb W}$ therefore gives the lower bound in \eqref{eq:wasserstein-two-sided} for $\beta<R^{-\iota_1}$ as well. Combining the two ranges and enlarging $C$ proves
\[
d_{\mathbb W}(u_R^{(\beta)}(t),Z_t)
\ge c\lambda_R-CR^{-1/2}.
\]
\end{proof}

\section{Proof of the necessity}\label{sec:necessity}

Fix $t>0$ and write $\bar\beta:=\sup_{R\ge e}\beta_R<\infty$ and $\lambda_R:=\beta_R^\alpha\log R$.
Assume that $u_R(t)\overset{d}{\Longrightarrow}Z_t$.
Proposition~\ref{prop:unbounded} rules out convergence along any subsequence on which $\lambda_R\to\infty$, so $\lambda_R$ is bounded for all sufficiently large $R$.
Since $\lambda_R$ is bounded, Lemma~\ref{lem:ui} gives uniform integrability, so that $\E[|u_R(t)|]\to\E[|Z_t|]$.
The lower bound \eqref{eq:abs-moment-lower} then implies $\lambda_R\to0$.

\subsection{The case \texorpdfstring{$\limsup_{R}\beta_R^\alpha\log R=\infty$}{unbounded case}: proof by contradiction}\label{sec:nec}

\LeanMark{prop:unbounded}{Covered}
\begin{proposition}\label{prop:unbounded}
Let $1<\alpha<\min(2,1+2/d)$, let $\beta_R>0$ be deterministic with $\bar\beta:=\sup_{R\ge e}\beta_R<\infty$, and let $R_n\to\infty$ with $\beta_{R_n}^\alpha\log R_n\to\infty$. Then $u_{R_n}(t)$ does not converge in distribution to $Z_t$.
\end{proposition}

Lemmas~\ref{lem:localization}, \ref{lem:thin}, \ref{lem:bounded-coupling-moments}, \ref{lem:coeff} and~\ref{lem:atoms} and Proposition~\ref{prop:blocks} hold for every $\beta$ in the range stated in each of them.
In the rest of this subsection, we write $\beta=\beta_R$ and $A_R=\beta R^{d/\alpha}$, and limits in $R$ are taken along the sequence $R_n$ of Proposition~\ref{prop:unbounded}. The proof of Proposition~\ref{prop:unbounded} has two parts. In Section~\ref{sec:blocks} we divide $\R^d$ into blocks of side $R^\phi$ (see Figure~\ref{fig:blocks}) and show that $u_R(t)$ is close in $\mathbb L^1(\Pp)$ to a sum of independent random variables $W_{k,R}(t)$, one for each block near $Q_R$ (Lemma~\ref{lem:step1}). If $u_R(t)\overset{d}{\Longrightarrow}Z_t$, the criterion of \cite[Theorem~15.28(i)]{Kal} for sums of independent random variables $W_{k,R}(t)$ with $\max_k\Pp(|W_{k,R}(t)|>\delta)\to0$ for every $\delta>0$ then gives $\sum_k\Pp(W_{k,R}(t)>\theta)\to2^dt\,\theta^{-\alpha}$ for every $\theta>0$. In Section~\ref{sec:pairs} we show that this sum tends to infinity instead (Proposition~\ref{prop:pairs}): a pair of atoms with marks larger than $1$ in the same block can make $W_{k,R}(t)$ larger than $\theta$, and the expected number of such pairs is of order $\beta^\alpha\log R$. The proof of Proposition~\ref{prop:unbounded} at the end of this subsection combines the two parts.

\subsubsection{Independent blocks}\label{sec:blocks}

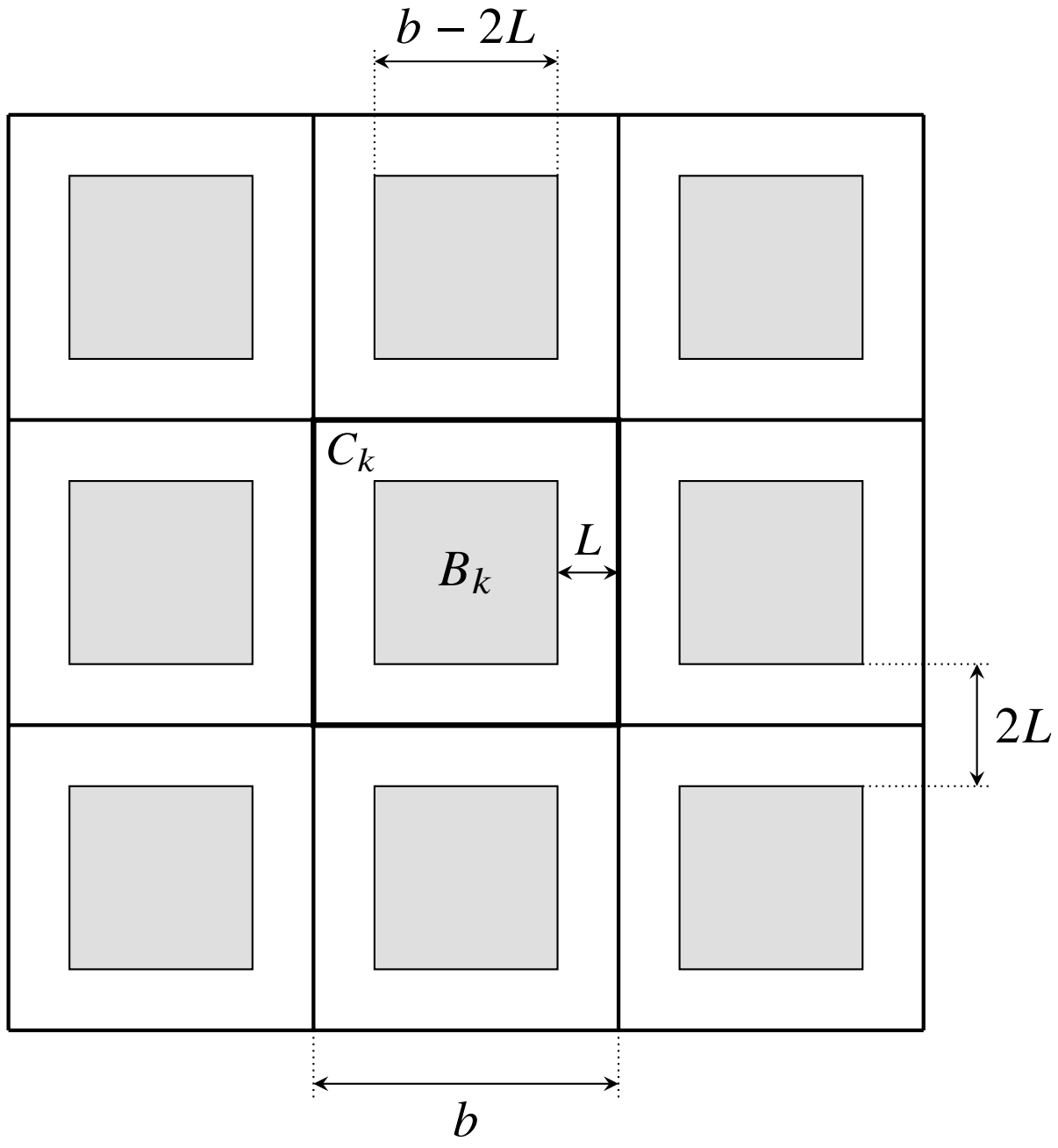
\begin{figure}[t]
\centering
\begin{tikzpicture}[scale=1.15,>=stealth]
  \def\Cside{2}
  \def\Cgap{0.4}
  \foreach \i in {0,1,2}{
    \foreach \j in {0,1,2}{
      \fill[gray!25] (\i*\Cside+\Cgap,\j*\Cside+\Cgap) rectangle (\i*\Cside+\Cside-\Cgap,\j*\Cside+\Cside-\Cgap);
      \draw[thin] (\i*\Cside+\Cgap,\j*\Cside+\Cgap) rectangle (\i*\Cside+\Cside-\Cgap,\j*\Cside+\Cside-\Cgap);
    }
  }
  \draw[thick] (0,0) grid[step=\Cside] (3*\Cside,3*\Cside);
  \node at (1.5*\Cside,1.5*\Cside) {$B_k$};
  \draw[very thick] (\Cside,\Cside) rectangle (2*\Cside,2*\Cside);
  \node[anchor=north west,font=\small,inner sep=1.5pt] at (\Cside+0.03,2*\Cside-0.03) {$C_k$};
  \draw[<->] (\Cside,-0.35) -- node[below] {$b$} (2*\Cside,-0.35);
  \draw[densely dotted] (\Cside,0) -- (\Cside,-0.45);
  \draw[densely dotted] (2*\Cside,0) -- (2*\Cside,-0.45);
  \draw[<->] (\Cside+\Cgap,3*\Cside+0.35) -- node[above] {$b-2L$} (2*\Cside-\Cgap,3*\Cside+0.35);
  \draw[densely dotted] (\Cside+\Cgap,3*\Cside-\Cgap) -- (\Cside+\Cgap,3*\Cside+0.45);
  \draw[densely dotted] (2*\Cside-\Cgap,3*\Cside-\Cgap) -- (2*\Cside-\Cgap,3*\Cside+0.45);
  \draw[<->] (2*\Cside-\Cgap,1.5*\Cside) -- node[above,font=\small] {$L$} (2*\Cside,1.5*\Cside);
  \draw[<->] (3*\Cside+0.35,\Cside-\Cgap) -- node[right] {$2L$} (3*\Cside+0.35,\Cside+\Cgap);
  \draw[densely dotted] (3*\Cside-\Cgap,\Cside-\Cgap) -- (3*\Cside+0.45,\Cside-\Cgap);
  \draw[densely dotted] (3*\Cside-\Cgap,\Cside+\Cgap) -- (3*\Cside+0.45,\Cside+\Cgap);
\end{tikzpicture}
\caption{The cubes $C_k$ and $B_k$, shown for $d=2$. Each cube $C_k=b(k+(0,1)^d)$ of side $b=R^\phi$ contains the smaller shaded cube $B_k=bk+(L,b-L)^d$ of side $b-2L$, at distance $L=(2td\log R)^{1/2}$ from the boundary of $C_k$. Neighbouring cubes $B_k$ are at distance $2L$.}
\label{fig:blocks}
\end{figure}
Fix $q$ and $\phi$ with
\begin{equation}\label{eq:q-phi}
\max\Big(1,\alpha-\frac1d\Big)<q<\alpha,\qquad d\Big(1-\frac q\alpha\Big)<\phi<\frac1\alpha;
\end{equation}
such a $\phi$ exists, because $q>\alpha-\frac1d$ is equivalent to $d(1-q/\alpha)<1/\alpha$. Let
\[
b:=R^\phi,\qquad L:=(2td\log R)^{1/2},\qquad\text{so that}\qquad e^{-L^2/(2t)}=R^{-d},
\]
and note that $R\ge b\ge4L$ for large $R$. In this subsection $b$ is the side of the cubes $C_k$ defined next, not the upper cut-off of the marks in $u_{(a,b]}$. For $k\in\mathbb Z^d$ consider the cube $C_k$, which we call a block, and the smaller cube $B_k$,
\begin{equation}\label{eq:blocks}
C_k:=b\big(k+(0,1)^d\big),\qquad B_k:=bk+(L,b-L)^d;
\end{equation}
the cube $B_k$ lies at distance $L$ from the boundary of $C_k$ (see Figure~\ref{fig:blocks}). The cubes $C_k$ are disjoint and cover $\R^d$ up to their boundaries, which have Lebesgue measure zero. The cubes $B_k$ do not cover $\R^d$: neighbouring $B_k$ are at distance $2L$, and $C_k\setminus B_k$ has volume $b^d-(b-2L)^d\le2dLb^{d-1}$. We use the index sets
\begin{equation}\label{eq:KR}
\mathcal K_R:=\{k\in\mathbb Z^d:\ B_k\cap Q_R\ne\emptyset\},\qquad
\mathcal K_R^{\mathrm{full}}:=\{k\in\mathbb Z^d:\ \overline{C_k}\subset Q_R\}\subset\mathcal K_R,
\end{equation}
where $Q_R=[-R,R]^d$: $\mathcal K_R$ contains the indices of the blocks whose cube $B_k$ meets $Q_R$, and $\mathcal K_R^{\mathrm{full}}$ the indices of the blocks whose closure lies in $Q_R$.

Let $(\widehat N_k)_{k\in\mathbb Z^d}$ be independent Poisson random measures with intensity $\mu$, independent of $N$, and let
\begin{equation}\label{eq:Nk}
N^{(k)}:=N\ \text{ on }(0,\infty)\times C_k\times(0,\infty),\qquad
N^{(k)}:=\widehat N_k\ \text{ on }(0,\infty)\times(\R^d\setminus C_k)\times(0,\infty).
\end{equation}
So $N^{(k)}$ keeps the atoms of $N$ with positions in $C_k$ and replaces the atoms with positions outside $C_k$ by the atoms of $\widehat N_k$.
Let $\tilde u_k$ be the predictable mild solution given by Theorem~\ref{thm:existence}, with $N^{(k)}$ in place of $N$, and define the process
\begin{equation}
\label{eq:WkR}
W_{k,R}(s):=\frac1{A_R}\int_{B_k\cap Q_R}\big(\tilde u_k(s,x)-1\big)\,\mathrm dx,\qquad s\ge0.
\end{equation}

The measures $N^{(k)}$ are independent Poisson random measures with intensity $\mu$, because the restrictions of $N$ to the disjoint sets $(0,\infty)\times C_k\times(0,\infty)$ are independent.
Hence the $\tilde u_k$ are independent and each has the law of $u$.
For $x\in B_k$, the solutions $u(t,x)$ and $\tilde u_k(t,x)$ use the same atoms in $C_k$.
Lemma~\ref{lem:localization}(i) with $U=C_k$ and \eqref{eq:exit} give $\E[|u(t,x)-\tilde u_k(t,x)|]\le4d\,e^{-L^2/(2t)}=4d\,R^{-d}$.
Together with Lemma~\ref{lem:thin}, which bounds the integral of $u(t,\cdot)-1$ over $Q_R\setminus\bigcup_kB_k$, this gives $u_R(t)-\sum_{k\in\mathcal K_R}W_{k,R}(t)\to0$ in $\mathbb L^1(\Pp)$.
This is Lemma~\ref{lem:step1}, and the rest of this subsection proves it.

\FloatBarrier

We first fix a version of $u^{(\beta)}(t,\cdot)$ that is a function of the atoms of $N$. Shifting all atoms in space shifts the series \eqref{eq:cutoff-series} and, in the limit, $u^{(\beta)}(t,\cdot)$; since $\mu$ does not change under spatial shifts, the law of the pair $\big(u_{(a,\infty)}(t,x),u^{(\beta)}(t,x)\big)$ does not depend on $x$. By Theorem~\ref{thm:existence} we can therefore choose deterministic $a_j\downarrow0$ with $\sum_j\E[|u_{(a_j,\infty)}(t,x)-u^{(\beta)}(t,x)|]<\infty$ for every $x$. Then, for every fixed $x$, $u_{(a_j,\infty)}(t,x)\to u^{(\beta)}(t,x)$ almost surely, and we use the version
\[
u^{(\beta)}(t,x):=\liminf_{j\to\infty}u_{(a_j,\infty)}(t,x),
\]
set equal to $0$ where the limit inferior is infinite. It is a jointly measurable function of $x$ and of the atoms of $N$. If $N'$ is another Poisson random measure with intensity $\mu$, the same function of the atoms of $N'$ is called the \emph{solution built from $N'$}. It has the law of $u^{(\beta)}$, and its cut-off solutions converge to it in $\mathbb L^1(\Pp)$ as in Theorem~\ref{thm:existence}. At the fixed time $t$, we use this representative for $\tilde u_k(t,\cdot)$.

Next we recall the killed heat kernel. Let $U\subset\R^d$ be a bounded open cube with faces parallel to the coordinate axes. Let $(\BM_s)_{s\ge0}$ be a Brownian motion with generator $\frac12\Delta$, started at $x$ under $\Pp_x$, and let $\sigma_U:=\inf\{s\ge0:\BM_s\notin U\}$. The killed heat kernel $\rho^U_s(x,y)$, $x,y\in U$, is defined by $\Pp_x(\BM_s\in\mathrm dy,\ \sigma_U>s)=\rho^U_s(x,y)\,\mathrm dy$. It satisfies \cite[Chapter~2]{CZ}
\begin{gather*}
0\le\rho^U_s(x,y)=\rho^U_s(y,x)\le\rho_s(x-y),\qquad\int_U\rho^U_s(x,y)\,\mathrm dy=\Pp_x(\sigma_U>s),\\
\int_U\rho^U_s(x,y')\,\rho^U_{s'}(y',y)\,\mathrm dy'=\rho^U_{s+s'}(x,y).
\end{gather*}
If $x\in U$ has distance at least $L$ from $\R^d\setminus U$, then leaving $U$ before time $s$ requires some coordinate of $\BM-x$ to reach $\pm L$ before time $s$. Since the faces of $U$ are parallel to the axes, the reflection principle and the bound $\Pp(\mathbf g_1\ge L/\sqrt s)\le\frac12e^{-L^2/(2s)}$ for a standard Gaussian $\mathbf g_1$ give
\begin{equation}\label{eq:exit}
\Pp_x(\sigma_U\le s)\le\sum_{i=1}^d\Pp\Big(\sup_{r\le s}\big|\BM^{(i)}_r-x_i\big|\ge L\Big)\le2d\,e^{-L^2/(2s)} .
\end{equation}
For a Borel set $U\subset\R^d$, let $\mathcal N_U$ be the $\sigma$-field generated by the restriction of $N$ to $(0,t)\times U\times(0,\infty)$. For disjoint sets $U$ these $\sigma$-fields are independent.

\LeanMark{lem:killed}{Not covered}
\begin{lemma}[Chains with positions in $U$]\label{lem:killed}
Let $U$ be a bounded open cube, $a>0$, $I=(a,\infty)$ and $x\in U$. Let $\Lambda^{I,U}_n(t)$ be the set of $\boldsymbol i\in\Lambda^I_n(t)$ with $\eta_{i_j}\in U$ for all $j$, and put
\[
v^U_a(t,x):=e^{-m_It}\Big(\Pp_x(\sigma_U>t)+\sum_{n\ge1}\ \sum_{\boldsymbol i\in\Lambda^{I,U}_n(t)}\Pp_{\eta_{i_1}}(\sigma_U>\tau_{i_1})\prod_{j=1}^n\beta \zeta_{i_j}\,\rho^U_{\tau_{i_{j+1}}-\tau_{i_j}}\big(\eta_{i_j},\eta_{i_{j+1}}\big)\Big),
\]
with $(\tau_{i_{n+1}},\eta_{i_{n+1}})=(t,x)$. Then $v^U_a(t,x)$ is $\mathcal N_U$-measurable,
\[
0\le v^U_a(t,x)\le u_{(a,\infty)}(t,x)\qquad\text{and}\qquad\E[v^U_a(t,x)]=\Pp_x(\sigma_U>t).
\]
\end{lemma}

\begin{proof}
The series defining $v^U_a(t,x)$ uses only atoms with time in $(0,t)$ and position in $U$, so $v^U_a(t,x)$ is $\mathcal N_U$-measurable.
Compare this series term by term with the series \eqref{eq:cutoff-series} for $u_{(a,\infty)}(t,x)$. The term $n=0$ is $\Pp_x(\sigma_U>t)\le1$. For $n\ge1$ the index set $\Lambda^{I,U}_n(t)$ is contained in $\Lambda^I_n(t)$, the first factor $\Pp_{\eta_{i_1}}(\sigma_U>\tau_{i_1})$ is at most $1$, and $\rho^U\le\rho$. This proves $0\le v^U_a\le u_{(a,\infty)}$.

For the mean, apply the Mecke formula \cite[Theorem~4.4]{LP} to the sum over $\Lambda^{I,U}_n(t)$. Its mean is $e^{-m_It}m_I^n$ times
\[
\int_{0<r_1<\dots<r_n<t}\int_{U^n}\Pp_{y_1}(\sigma_U>r_1)\prod_{j=1}^n\rho^U_{r_{j+1}-r_j}(y_j,y_{j+1})\,\mathrm d\boldsymbol y\,\mathrm d\boldsymbol r,\qquad(r_{n+1},y_{n+1})=(t,x).
\]
By symmetry and the semigroup identity,
\[
\int_U\Pp_{y_1}(\sigma_U>r_1)\,\rho^U_{r_2-r_1}(y_1,y_2)\,\mathrm dy_1=\int_U\!\int_U\rho^U_{r_1}(w,y_1)\,\rho^U_{r_2-r_1}(y_1,y_2)\,\mathrm dy_1\,\mathrm dw=\Pp_{y_2}(\sigma_U>r_2).
\]
Integrating $y_1,\dots,y_n$ in this order, the space integral equals $\Pp_x(\sigma_U>t)$, and the time integral equals $t^n/n!$. Summing over $n$ gives $\E[v^U_a(t,x)]=\Pp_x(\sigma_U>t)$.
\end{proof}

\LeanMark{lem:localization}{Partial}
\begin{lemma}[Localization]\label{lem:localization}
Let $0<\beta\le1$, let $U$ be a bounded open cube and $x\in U$.
\begin{enumerate}[label=(\roman*)]
\item Let $N''$ be a Poisson random measure with intensity $\mu$, independent of $N$. Let $N^U$ be equal to $N$ on $(0,\infty)\times U\times(0,\infty)$ and to $N''$ on $(0,\infty)\times(\R^d\setminus U)\times(0,\infty)$, and let $u^U$ be the solution built from $N^U$. Then
\[
\E\bigl[\big|u(t,x)-u^U(t,x)\big|\bigr]\le2\,\Pp_x(\sigma_U\le t).
\]
\item Let $E\subset U$ be a bounded Borel set, let $g$ be a bounded Borel function, and let $Y:=\int_Eg(x)\big(u(t,x)-1\big)\,\mathrm dx$. Then
\[
\E\bigl[\big|Y-\E[Y\,|\,\mathcal N_U]\big|\bigr]\le2\int_E|g(x)|\,\Pp_x(\sigma_U\le t)\,\mathrm dx .
\]
\end{enumerate}
\end{lemma}

\begin{proof}
(i) The restrictions of $N$ and $N''$ to disjoint sets are independent Poisson random measures, so $N^U$ is a Poisson random measure with intensity $\mu$ \cite[Chapters~3 and~5]{LP}. Let $a>0$. The field $v^U_a(t,x)$ of Lemma~\ref{lem:killed} uses only the atoms in $(0,t)\times U\times(0,\infty)$, which are the same for $N$ and for $N^U$. So $v^U_a(t,x)\le u_{(a,\infty)}(t,x)$ and $v^U_a(t,x)\le u^U_{(a,\infty)}(t,x)$, where $u^U_{(a,\infty)}$ is the cut-off solution built from $N^U$. The variables $v^U_a(t,x)$, $u_{(a,\infty)}(t,x)$ and $u^U_{(a,\infty)}(t,x)$ have means $\Pp_x(\sigma_U>t)$, $1$ and $1$. Hence
\[
\E\bigl[\big|u_{(a,\infty)}(t,x)-u^U_{(a,\infty)}(t,x)\big|\bigr]\le\E\bigl[\big(u_{(a,\infty)}-v^U_a\big)(t,x)\bigr]+\E\bigl[\big(u^U_{(a,\infty)}-v^U_a\big)(t,x)\bigr]=2\,\Pp_x(\sigma_U\le t).
\]
Let $a\downarrow0$ and use Theorem~\ref{thm:existence} for $N$ and for $N^U$.

(ii) Let $a>0$, $Y_a:=\int_Eg\,(u_{(a,\infty)}(t,x)-1)\,\mathrm dx$ and $V_a:=\int_Eg\,(v^U_a(t,x)-1)\,\mathrm dx$. Then $V_a$ is $\mathcal N_U$-measurable, and by Lemma~\ref{lem:killed}
\[
\E[|Y_a-V_a|]\le\int_E|g(x)|\,\E\bigl[\big(u_{(a,\infty)}-v^U_a\big)(t,x)\bigr]\,\mathrm dx=\int_E|g(x)|\,\Pp_x(\sigma_U\le t)\,\mathrm dx .
\]
Since conditional expectation is a contraction in $\mathbb L^1(\Pp)$,
\[
\E\bigl[\big|Y_a-\E[Y_a\,|\,\mathcal N_U]\big|\bigr]\le\E[|Y_a-V_a|]+\E\bigl[\big|\E[V_a-Y_a\,|\,\mathcal N_U]\big|\bigr]\le2\,\E[|Y_a-V_a|] .
\]
As $a\downarrow0$, $Y_a\to Y$ in $\mathbb L^1(\Pp)$ by Theorem~\ref{thm:existence} and dominated convergence in $x$, and then $\E[Y_a\,|\,\mathcal N_U]\to\E[Y\,|\,\mathcal N_U]$ in $\mathbb L^1(\Pp)$.
\end{proof}

From now on $q$ is the exponent fixed in \eqref{eq:q-phi}. By \eqref{eq:moments-uniform} with $T=t$ and $|u-1|^q\le2^{q-1}(u^q+1)$,
\[
M_q^*:=\sup_{0<\beta\le1}\ \sup_{x\in\R^d}\E\bigl[\big|u^{(\beta)}(t,x)-1\big|^q\bigr]<\infty .
\]

\LeanMark{lem:thin}{Covered}
\begin{lemma}[Integrals over bounded sets]\label{lem:thin}
Let $0<\beta\le1$, $L>0$, let $E\subset\R^d$ be a bounded Borel set and let $g$ be a bounded Borel function. Then, with $c_q:=2^{1/q}3^{d(1-1/q)}(M_q^*)^{1/q}$,
\[
\E\Bigl[\Big|\int_Eg(x)\big(u(t,x)-1\big)\,\mathrm dx\Big|\Bigr]\le4d\,e^{-L^2/(2t)}\int_E|g(x)|\,\mathrm dx+c_q\,\|g\|_\infty\,L^{d(1-1/q)}\leb(E)^{1/q}.
\]
\end{lemma}

\begin{proof}
For $j\in\mathbb Z^d$ let $K_j:=L\big(j+[0,1)^d\big)$ and $K^+_j:=L\big(j+(-1,2)^d\big)$, so that every point of $K_j$ has distance at least $L$ from $\R^d\setminus K^+_j$. Put
\[
Y_j:=\int_{E\cap K_j}g(x)\big(u(t,x)-1\big)\,\mathrm dx,\qquad\widehat Y_j:=\E\big[Y_j\,\big|\,\mathcal N_{K^+_j}\big].
\]
Only finitely many $Y_j$ are nonzero. By Lemma~\ref{lem:localization}(ii) and \eqref{eq:exit},
\[
\sum_j\E\bigl[\big|Y_j-\widehat Y_j\big|\bigr]\le4d\,e^{-L^2/(2t)}\int_E|g(x)|\,\mathrm dx .
\]
Since $\E[u(t,x)]=1$, we have $\E[\widehat Y_j]=\E[Y_j]=0$. By the conditional Jensen inequality and H\"older's inequality in $x$,
\[
\begin{aligned}
\E[|\widehat Y_j|^q]\le\E[|Y_j|^q]&\le\|g\|_\infty^q\,\leb(E\cap K_j)^{q-1}\int_{E\cap K_j}\E[|u(t,x)-1|^q]\,\mathrm dx\\
&\le\|g\|_\infty^q\,M_q^*\,L^{d(q-1)}\leb(E\cap K_j).
\end{aligned}
\]
Split $\mathbb Z^d$ into the $3^d$ classes of $j$ modulo $3$ in each coordinate. Within a class the cubes $K^+_j$ are disjoint, so the variables $\widehat Y_j$ are independent. By the convexity bound $|\sum_{c=1}^{3^d}w_c|^q\le3^{d(q-1)}\sum_c|w_c|^q$ and Lemma~\ref{lem:vBE},
\[
\E\Bigl[\Big|\sum_j\widehat Y_j\Big|^q\Bigr]\le3^{d(q-1)}\cdot2\sum_j\E[|\widehat Y_j|^q]\le2\cdot3^{d(q-1)}\,\|g\|_\infty^q\,M_q^*\,L^{d(q-1)}\leb(E).
\]
Take the $q$-th root and add the bound on $\sum_j\E[|Y_j-\widehat Y_j|]$.
\end{proof}

\LeanMark{prop:blocks}{Covered}
\begin{proposition}[Independent blocks]\label{prop:blocks}
Let $0<\beta\le1$ and $R\ge b\ge4L>0$, let $C_k$ and $B_k$ be as in \eqref{eq:blocks}, $\mathcal K_R$ as in \eqref{eq:KR}, $N^{(k)}$ as in \eqref{eq:Nk}, $\tilde u_k$ the solution of Theorem~\ref{thm:existence} with $N^{(k)}$ in place of $N$, and $W_{k,R}$ as in \eqref{eq:WkR}. Then the fields $\tilde u_k$, $k\in\mathbb Z^d$, are independent, each has the law of $u$, and
\[
A_R\,\E\Bigl[\Big|u_R^{(\beta)}(t)-\sum_{k\in\mathcal K_R}W_{k,R}(t)\Big|\Bigr]\le2^{d+3}d\,R^d\,e^{-L^2/(2t)}+c_q'\Big(\frac{R^dL^{1+d(q-1)}}{b}\Big)^{1/q},
\]
where $c_q':=c_q\,(2d\,4^d)^{1/q}$ and $c_q$ is the constant of Lemma~\ref{lem:thin}.
\end{proposition}

\begin{proof}
The restrictions of $N$ to the disjoint sets $(0,\infty)\times C_k\times(0,\infty)$ and the measures $\widehat N_k$ form an independent family, and each $N^{(k)}$ is a function of the restriction of $N$ to $C_k$ and of $\widehat N_k$. So the $N^{(k)}$ are independent Poisson random measures with intensity $\mu$, and the $\tilde u_k$ are independent with the law of $u$.

Let $E_R:=Q_R\setminus\bigcup_kB_k$. Since the $B_k$ are disjoint,
\[
A_R\Big(u_R^{(\beta)}(t)-\sum_{k\in\mathcal K_R}W_{k,R}(t)\Big)=\sum_{k\in\mathcal K_R}\int_{B_k\cap Q_R}\big(u(t,x)-\tilde u_k(t,x)\big)\,\mathrm dx+\int_{E_R}\big(u(t,x)-1\big)\,\mathrm dx .
\]
Every $x\in B_k$ has distance at least $L$ from $\R^d\setminus C_k$. By Lemma~\ref{lem:localization}(i) and \eqref{eq:exit},
\[
\E\Bigl[\Big|\sum_{k\in\mathcal K_R}\int_{B_k\cap Q_R}\big(u(t,x)-\tilde u_k(t,x)\big)\,\mathrm dx\Big|\Bigr]\le4d\,e^{-L^2/(2t)}\leb(Q_R).
\] The set $E_R$ is covered by the sets $\overline{C_k}\setminus B_k$ with $\overline{C_k}\cap Q_R\ne\emptyset$. There are at most $(2R/b+2)^d\le(4R/b)^d$ of them, and each has volume $b^d-(b-2L)^d\le2dLb^{d-1}$. Hence
\[
\leb(E_R)\le2d\,4^d\,\frac{R^dL}{b}.
\]
Lemma~\ref{lem:thin} with $g=1$ and $\leb(E_R)\le\leb(Q_R)$ bounds the $\mathbb L^1(\Pp)$ norm of $\int_{E_R}(u(t,x)-1)\,\mathrm dx$ by $4d\,e^{-L^2/(2t)}\leb(Q_R)+c_q'(R^dL^{1+d(q-1)}/b)^{1/q}$. Since $\leb(Q_R)=2^dR^d$, the two exponential terms add up to $2^{d+3}d\,R^de^{-L^2/(2t)}$.
\end{proof}

Lemma~\ref{lem:thin} and Proposition~\ref{prop:blocks} are stated for $0<\beta\le1$. Lemma~\ref{lem:bounded-coupling-moments} extends \eqref{eq:moments-uniform} and Lemmas~\ref{lem:cutoff-small} and~\ref{lem:green-small} to $0<\beta\le\bar\beta$.

\LeanMark{lem:bounded-coupling-moments}{Covered}
\begin{lemma}[{Moments for $0<\beta\le\bar\beta$}]\label{lem:bounded-coupling-moments}
Fix $\bar\beta,T>0$, $1<q<\alpha$, and $\alpha<p<\min(2,1+2/d)$. There are constants $C,K<\infty$, depending only on $d,\alpha,p,q,T,\bar\beta$, such that
\begin{equation}\label{eq:bounded-coupling-q}
\sup_{0<\beta\le\bar\beta}\ \sup_{0<a<1}\ \sup_{0\le r\le T,\,x\in\R^d}
\Big(\E[u_{(a,\infty)}(r,x)^q]+\E[u^{(\beta)}(r,x)^q]\Big)\le C,
\end{equation}
and, for $0<\beta\le\bar\beta$, $0<a'<a<1$, $0\le s<r\le T$, and $x,y\in\R^d$,
\begin{equation}\label{eq:bounded-coupling-small}
\|u_{(a,1]}(r,x)\|_{\mathbb L^p(\Pp)}\le K,\qquad
\|\mathcal Z_{(a,1]}(s,y;r,x)\|_{\mathbb L^p(\Pp)}
\le K\rho_{r-s}(x-y),
\end{equation}
\begin{equation}\label{eq:bounded-coupling-cauchy}
\begin{aligned}
\|u_{(a',1]}(r,x)-u_{(a,1]}(r,x)\|_{\mathbb L^p(\Pp)}&\le Ca^{(p-\alpha)/p},\\
\|\mathcal Z_{(a',1]}(s,y;r,x)-\mathcal Z_{(a,1]}(s,y;r,x)\|_{\mathbb L^p(\Pp)}&\le Ca^{(p-\alpha)/p}\rho_{r-s}(x-y).
\end{aligned}
\end{equation}
In particular, $u_{(a,1]}(r,x)$ and $\mathcal Z_{(a,1]}(s,y;r,x)$ converge in $\mathbb L^p(\Pp)$ as $a\downarrow0$, and \eqref{eq:bounded-coupling-small} holds for their limits, denoted by $u_{(0,1]}$ and $\mathcal Z_{(0,1]}$.
\end{lemma}

\begin{proof}
Apply \cite[Corollary~6.5 and Lemma~5.2]{BCL23} to $\nu_\alpha$ with exponent $q$, and to the restriction of $\nu_\alpha$ to $(0,1]$ with exponent $p$.
The moment $\int_1^\infty z^q\,\nu_\alpha(\mathrm dz)$ is finite because $q<\alpha$, and the restriction of $\nu_\alpha$ to $(0,1]$ has no jumps larger than $1$.
Comparing with $\beta=\bar\beta$ by the monotonicity in \cite[Lemma~5.2]{BCL23}, and using \cite[(1.19) and (1.27)]{BCL23}, we get bounds on the moments of $\mathcal Z_{(a,\infty)}(s,y;r,x)/\rho_{r-s}(x-y)$ and of $\mathcal Z_{(a,1]}(s,y;r,x)/\rho_{r-s}(x-y)$, uniform in $0<\beta\le\bar\beta$, $0<a<1$, $0\le s<r\le T$ and $x,y\in\R^d$.
The second of these gives the bound on $\mathcal Z_{(a,1]}$ in \eqref{eq:bounded-coupling-small}.
Integrating over $y$ as in \cite[(1.18)]{BCL23} and Minkowski's inequality give the bound on $u_{(a,\infty)}$ in \eqref{eq:bounded-coupling-q} and the bound on $u_{(a,1]}$ in \eqref{eq:bounded-coupling-small}.
Theorem~\ref{thm:existence} and Fatou's lemma give the bound on $u^{(\beta)}$ in \eqref{eq:bounded-coupling-q}.
For $r=0$ all these fields equal $1$.

The proof of Lemma~\ref{lem:green-small} applies for every $\beta>0$. With $c_n(T)$ as in \eqref{eq:cnT}, Stirling's formula gives
\[
\sum_{n\ge1}n\beta^n c_n(T)
\le\beta\sum_{n\ge1}n\bar\beta^{\,n-1}c_n(T)<\infty,
\qquad 0<\beta\le\bar\beta.
\]
Thus \eqref{eq:green-cauchy} holds for $0<\beta\le\bar\beta$ with a constant depending on $\bar\beta$.
Integrating \eqref{eq:green-cauchy} over $y$ as in \eqref{eq:u-from-Z} and Minkowski's inequality give \eqref{eq:cutoff-cauchy} for the same $\beta$.
Since $\beta\le\bar\beta$, \eqref{eq:green-cauchy} and \eqref{eq:cutoff-cauchy} give \eqref{eq:bounded-coupling-cauchy}.
By \eqref{eq:bounded-coupling-cauchy}, $u_{(a,1]}(r,x)$ and $\mathcal Z_{(a,1]}(s,y;r,x)$ converge in $\mathbb L^p(\Pp)$ as $a\downarrow0$, and \eqref{eq:bounded-coupling-small} holds for the limits.
\end{proof}

Since $\beta_R^\alpha\log R\to\infty$ along $R_n$ and $\beta_R\le\bar\beta$, we have, for large $R$,
\begin{equation}\label{eq:beta-range}
(\log R)^{-1/\alpha}\le\beta\le\bar\beta,\qquad
R^{d/\alpha}(\log R)^{-1/\alpha}\le A_R\le\bar\beta R^{d/\alpha}.
\end{equation}

\LeanMark{lem:step1}{Covered}
\begin{lemma}[Reduction to independent blocks]\label{lem:step1}
Let $\beta_R$ and $R_n$ be as in Proposition~\ref{prop:unbounded}, let $q$ and $\phi$ be as in \eqref{eq:q-phi}, and let $b=R^\phi$ and $L=(2td\log R)^{1/2}$. Then, along $R=R_n$,
\[
\E\Bigl[\Big|u_R(t)-\sum_{k\in\mathcal K_R}W_{k,R}(t)\Big|\Bigr]\longrightarrow0 .
\]
\end{lemma}

\begin{proof}
The proofs of Lemmas~\ref{lem:killed} and~\ref{lem:localization} apply for every $\beta>0$. With \eqref{eq:bounded-coupling-q} in place of \eqref{eq:moments-uniform}, the proofs of Lemma~\ref{lem:thin} and Proposition~\ref{prop:blocks} apply for $0<\beta\le\bar\beta$, with $M_q^*$ replaced by $\sup_{0<\beta\le\bar\beta}\sup_{x\in\R^d}\E[|u^{(\beta)}(t,x)-1|^q]$. Dividing the bound of Proposition~\ref{prop:blocks} by $A_R$ and using \eqref{eq:beta-range}, we get a constant $C$, depending only on $d,\alpha,q,t,\bar\beta$, such that
\[
\E\Bigl[\Big|u_R(t)-\sum_{k\in\mathcal K_R}W_{k,R}(t)\Big|\Bigr]\le\frac{2^{d+3}d}{A_R}+C\,R^{\frac{d-\phi}{q}-\frac d\alpha}\,(\log R)^{\frac{1+d(q-1)}{2q}+\frac1\alpha}.
\]
The right-hand side tends to zero, because $A_R\to\infty$, and because $\frac{d-\phi}q<\frac d\alpha$ is equivalent to $\phi>d(1-q/\alpha)$, which holds by \eqref{eq:q-phi}.
\end{proof}

\subsubsection{Pairs of large atoms}\label{sec:pairs}

\begin{figure}[ht]
\centering
\begin{tikzpicture}[scale=1.1,>=stealth]
  \def\Cleft{0.5}\def\Cright{8.1}
  \def\Bleft{1.5}\def\Bright{7.1}
  \def\tmax{3.2}
  \def\yi{3.4}\def\ri{0.93}
  \def\yj{4.4}\def\rj{2.27}
  \colorlet{first}{blue!70!black}
  \colorlet{second}{red!75!black}
  \fill[gray!12] (\Bleft,0) rectangle (\Bright,\tmax);
  \draw[densely dashed,gray] (\Bleft,0) -- (\Bleft,\tmax);
  \draw[densely dashed,gray] (\Bright,0) -- (\Bright,\tmax);
  \node[gray!70!black,font=\small] at (\Bright-0.75,0.22) {$(0,t)\times B_k$};
  \fill[gray!28] (\Bleft,0.8) rectangle (\Bright,1.0667);
  \fill[gray!28] (\Bleft,2.1333) rectangle (\Bright,2.4);
  \draw[densely dotted] (0,0.8) -- (\Bleft,0.8);      \draw[densely dotted] (0,1.0667) -- (\Bleft,1.0667);
  \draw[densely dotted] (0,2.1333) -- (\Bleft,2.1333); \draw[densely dotted] (0,2.4) -- (\Bleft,2.4);
  \node[left,font=\scriptsize] at (0,0.75) {$t/4$};
  \node[left,font=\scriptsize] at (0,1.12) {$t/3$};
  \node[left,font=\scriptsize] at (0,2.08) {$2t/3$};
  \node[left,font=\scriptsize] at (0,2.45) {$3t/4$};
  \draw[->] (-0.3,0) -- (8.7,0) node[right] {$x$};
  \draw[->] (0,-0.2) -- (0,4.7) node[above] {time};
  \node[below left] at (0,0) {$0$};
  \draw[dashed] (0,\tmax) -- (8.4,\tmax);
  \node[left] at (0,\tmax) {$t$};
  \draw[very thick] (\Bleft,0) -- (\Bright,0);
  \draw (\Bleft,-0.12) -- (\Bleft,0.12);  \draw (\Bright,-0.12) -- (\Bright,0.12);
  \draw (\Cleft,-0.12) -- (\Cleft,0.12);  \draw (\Cright,-0.12) -- (\Cright,0.12);
  \draw[decorate,decoration={brace,mirror,amplitude=4pt}] (\Bleft,-0.25) -- node[below=4pt] {$B_k$} (\Bright,-0.25);
  \draw[decorate,decoration={brace,mirror,amplitude=4pt}] (\Cleft,-0.85) -- node[below=4pt] {$C_k$} (\Cright,-0.85);
  \foreach \p in {(0.8,1.9),(2.1,1.6),(2.4,0.4),(5.6,0.5),(6.3,2.8),(7.6,1.3),(1.8,0.3),(6.0,1.5),(6.6,1.9),(2.6,2.9)}
    \fill[gray] \p circle (0.035);
  \draw[first,densely dashed,->] (\yi,\ri+0.1) -- (\yi,\tmax-0.05);
  \draw[first,densely dashed,->] (\yj-0.1,\rj+0.1) -- (\yj-0.1,\tmax-0.05);
  \draw[second,thick,->] (\yi+0.08,\ri+0.1) .. controls (\yi+0.5,\ri+0.5) and (\yj-0.2,\rj-0.6) .. (\yj-0.03,\rj-0.1);
  \draw[second,thick,->] (\yj+0.1,\rj+0.1) -- (\yj+0.1,\tmax-0.05);
  \fill (\yi,\ri) circle (0.07);
  \node[below right,font=\small] at (\yi,\ri) {$(\tau_i,\eta_i,\zeta_i)$};
  \node[left,font=\small] at (\yi-0.08,\ri) {$\beta \zeta_i$};
  \fill (\yj,\rj) circle (0.07);
  \node[right,font=\small] at (\yj+0.12,\rj-0.12) {$(\tau_j,\eta_j,\zeta_j)$};
  \node[left,font=\small] at (\yj-0.08,\rj-0.05) {$\beta \zeta_j$};
  \draw[first,densely dashed,thick,domain=-2.4:2.4,samples=60,smooth] plot ({\yi+\x},{\tmax+0.35*exp(-\x*\x/(2*0.9))});
  \draw[first,densely dashed,thick,domain=-1.8:1.8,samples=60,smooth] plot ({\yj+\x},{\tmax+0.3*exp(-\x*\x/(2*0.2))});
  \draw[second,very thick,domain=-1.8:1.8,samples=80,smooth] plot ({\yj+\x},{\tmax+1.2*exp(-\x*\x/(2*0.2))});
  \begin{scope}[shift={(5.9,4.1)}]
    \draw[first,densely dashed,very thick] (0,0.3) -- (0.6,0.3);
    \node[right,font=\scriptsize] at (0.65,0.3) {one atom};
    \draw[second,very thick] (0,0) -- (0.6,0);
    \node[right,font=\scriptsize] at (0.65,0) {two atoms};
  \end{scope}
\end{tikzpicture}
\caption{Two atoms $\mathbf e_i$, $\mathbf e_j$ with $\zeta_i,\zeta_j>1$, drawn in dimension $d=1$. The space axis shows the cube $C_k$ and the cube $B_k\subset C_k$ from Figure~\ref{fig:blocks}; the shaded strip is $(0,t)\times B_k$. Dashed: the functions $x\mapsto\beta \zeta_i\rho_{t-\tau_i}(x-\eta_i)$ and $x\mapsto\beta \zeta_j\rho_{t-\tau_j}(x-\eta_j)$, obtained from the terms of $e^{-m_Jt}U_1$ with indices $i$ and $j$ in \eqref{eq:large-positive} by replacing $u_{(a,1]}$ and $e^{-m_Jt}$ by $1$ and $\mathcal Z_{(a,1]}$ by $\rho$; their integrals over $\R$ are $\beta \zeta_i$ and $\beta \zeta_j$. Solid: the function $x\mapsto\beta \zeta_i\,\rho_{\tau_j-\tau_i}(\eta_j-\eta_i)\,\beta \zeta_j\,\rho_{t-\tau_j}(x-\eta_j)$ for the chain $\mathbf e_i,\mathbf e_j$, with $\tau_i\in[t/4,t/3)$, $\tau_j\in[2t/3,3t/4)$ and $|\eta_j-\eta_i|\le\sqrt d$. Its integral over $B_k$ is $\beta^2\zeta_i\zeta_j\rho_{\tau_j-\tau_i}(\eta_j-\eta_i)\int_{B_k}\rho_{t-\tau_j}(x-\eta_j)\,\mathrm dx$, which can exceed $A_R\theta$ even when $\beta \zeta_i\le A_R\theta$ and $\beta \zeta_j\le A_R\theta$.}
\label{fig:two-atoms}
\end{figure}
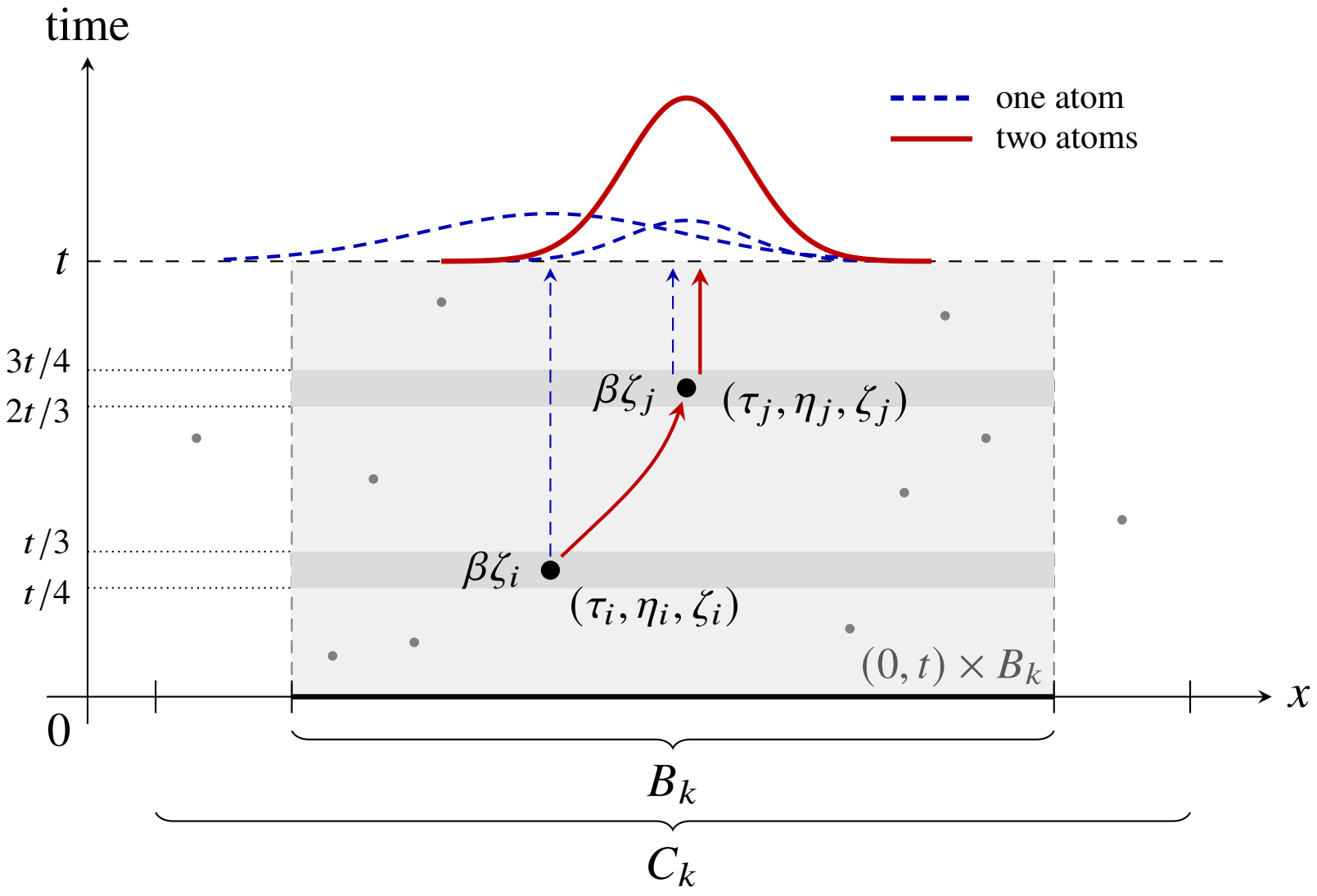

Fix $0<a<1$ and set $J=(1,\infty)$. For atoms $\mathbf e_i$, $\mathbf e_j$ with $\zeta_i,\zeta_j>1$ and $\tau_i<\tau_j<t$, the term of $e^{-m_Jt}U_2$ with indices $(i,j)$ in \eqref{eq:large-positive} contributes
\[
e^{-m_Jt}\beta^2\zeta_i\zeta_j\,u_{(a,1]}(\tau_i,\eta_i)\,\mathcal Z_{(a,1]}(\tau_i,\eta_i;\tau_j,\eta_j)\int_{B_k}\mathcal Z_{(a,1]}(\tau_j,\eta_j;t,x)\,\mathrm dx
\]
to $\int_{B_k}u_{(a,\infty)}(t,x)\,\mathrm dx$. Replacing $u_{(a,1]}$ and $e^{-m_Jt}$ by $1$, and $\mathcal Z_{(a,1]}$ by $\rho$, turns this term into
\[
\beta^2\zeta_i\zeta_j\rho_{\tau_j-\tau_i}(\eta_j-\eta_i)
\int_{B_k}\rho_{t-\tau_j}(x-\eta_j)\,\mathrm dx .
\]
Suppose $|\eta_i-\eta_j|\le\sqrt d$, $\tau_i\in[t/4,t/3)$ and $\tau_j\in[2t/3,3t/4)$. The displayed term can exceed $A_R\theta$ even when both $\beta\zeta_i$ and $\beta\zeta_j$ are at most $A_R\theta$ (see Figure~\ref{fig:two-atoms}).

\FloatBarrier

From now on the marks in $(0,1]$ are called \emph{small} and the marks in $(1,\infty)$ \emph{large}, and an atom is called small or large according to its mark. Let $\mathcal G_{(0,1]}$ and $\mathcal G_{(1,\infty)}$ be the $\sigma$-fields generated by the restrictions of $N$ to $(0,\infty)\times\R^d\times(0,1]$ and to $(0,\infty)\times\R^d\times(1,\infty)$. They are independent \cite[Theorem~5.2]{LP}. The restriction of $N$ to $(0,\infty)\times\R^d\times(1,\infty)$ is a Poisson random measure with intensity $\mathrm dr\,\mathrm dy\,\nu_\alpha|_{(1,\infty)}(\mathrm dz)$, and $\nu_\alpha((1,\infty))=1$.

Let $J=(1,\infty)$ and $0<a<1$. For a bounded Borel set $B$ and large atoms $\mathbf e_i$, $\mathbf e_{i'}$ with $\tau_i<\tau_{i'}<t$, the term of $U_2$ with indices $(i,i')$ in the expansion \eqref{eq:large-positive}, multiplied by $e^{-m_Jt}$ and integrated over $x\in B$, is
\[
\beta^2\zeta_i\zeta_{i'}\,\mathcal C^B_{2,a}(\tau_i,\eta_i;\tau_{i'},\eta_{i'}),
\]
where $\mathcal C^B_{2,a}$ is the function of the small atoms defined in Lemma~\ref{lem:coeff}. Lemma~\ref{lem:coeff} constructs the limit $\mathcal C^B_2$ of $\mathcal C^B_{2,a}$ as $a\downarrow0$ and shows that
\[
\Pp\Big(\mathcal C^B_2(r_1,y_1;r_2,y_2)\ge e^{-\alpha\bar\beta t/(\alpha-1)}\,\frac{\rho_{r_2-r_1}(y_2-y_1)\,(\rho_{t-r_2}*\one_B)(y_2)}8\Big)\ge(2K)^{-3p/(p-1)},
\]
where $K$ is the constant of Lemma~\ref{lem:bounded-coupling-moments} with $T=t$. The right-hand side does not depend on $R$.

\LeanMark{lem:coeff}{Covered}
\begin{lemma}[The coefficient $\mathcal C^B_2$]\label{lem:coeff}
Let $0<\beta\le\bar\beta$ and let $B\subset\R^d$ be a bounded Borel set. For $a\in(0,1)$, $0<r_1<r_2<t$ and $y_1,y_2\in\R^d$ put
\[
\mathcal C^B_{2,a}(r_1,y_1;r_2,y_2):=e^{-m_{(1,\infty)}t}\,u_{(a,1]}(r_1,y_1)\,\mathcal Z_{(a,1]}(r_1,y_1;r_2,y_2)\int_B\mathcal Z_{(a,1]}(r_2,y_2;t,x)\,\mathrm dx,
\]
where $u_{(a,1]}$ and $\mathcal Z_{(a,1]}$ are given by the nonnegative series \eqref{eq:cutoff-series} and \eqref{eq:green-series}. Let $\hat a_j:=2^{-jp/(p-\alpha)}$, and put
\[
\mathcal C^B_2:=\liminf_{j\to\infty}\mathcal C^B_{2,\hat a_j},
\]
set equal to $0$ where the limit inferior is infinite. Then $\mathcal C^B_2$ is jointly measurable in all its arguments and $\mathcal G_{(0,1]}$-measurable. Moreover, with
\[
\varrho:=\rho_{r_2-r_1}(y_2-y_1),\qquad\vartheta_2:=(\rho_{t-r_2}*\one_B)(y_2),
\]
and with $K$ the constant of Lemma~\ref{lem:bounded-coupling-moments} for $T=t$, we have:
\begin{enumerate}[label=(\roman*)]
\item $\mathcal C^B_{2,a}(r_1,y_1;r_2,y_2)\to\mathcal C^B_2(r_1,y_1;r_2,y_2)$ in $\mathbb L^1(\Pp)$ as $a\downarrow0$;
\item $\Pp\Big(\mathcal C^B_2(r_1,y_1;r_2,y_2)\ge e^{-\alpha\bar\beta t/(\alpha-1)}\,\frac{\varrho\,\vartheta_2}8\Big)\ge p_{\mathcal C}$, where $p_{\mathcal C}:=(2K)^{-3p/(p-1)}$.
\end{enumerate}
\end{lemma}

\begin{proof}
Let $F_a:=u_{(a,1]}(r_1,y_1)$, $H_a:=\mathcal Z_{(a,1]}(r_1,y_1;r_2,y_2)$ and $G_a:=\int_B\mathcal Z_{(a,1]}(r_2,y_2;t,x)\,\mathrm dx$. By \eqref{eq:bounded-coupling-small} and \eqref{eq:bounded-coupling-cauchy} with $T=t$, and by Minkowski's inequality for the integral over $B$, for $0<a'<a<1$,
\[
\|F_a\|_{\mathbb L^p(\Pp)}\le K,\qquad\|H_a\|_{\mathbb L^p(\Pp)}\le K\varrho,\qquad\|G_a\|_{\mathbb L^p(\Pp)}\le K\vartheta_2,
\]
and, with $\omega_a:=Ca^{(p-\alpha)/p}$ and $C$ the constant of \eqref{eq:bounded-coupling-cauchy},
\[
\|F_a-F_{a'}\|_{\mathbb L^p(\Pp)}\le\omega_a,\qquad\|H_a-H_{a'}\|_{\mathbb L^p(\Pp)}\le\omega_a\varrho,\qquad\|G_a-G_{a'}\|_{\mathbb L^p(\Pp)}\le\omega_a .
\]
So $F_a,H_a,G_a$ converge in $\mathbb L^p(\Pp)$ to limits $F,H,G$, which satisfy the same bounds with $a'=0$. $F_a$, $H_a$ and $G_a$ depend on the small atoms with times in the disjoint intervals $(0,r_1)$, $(r_1,r_2)$ and $(r_2,t)$, so they are independent, and so are their limits. Using $\E[F_a]=1$, $\E[H_a]=\varrho$ and $\E[G_a]=\vartheta_2\le1$ from \eqref{eq:green-mean},
\[
\begin{aligned}
\E[|F_aH_aG_a-FHG|]
&\le \E[|F_a-F|]\,\E[H_a]\,\E[G_a]
    +\E[F]\,\E[|H_a-H|]\,\E[G_a]\\
&\quad +\E[F]\,\E[H]\,\E[|G_a-G|]\le 3\omega_a\varrho .
\end{aligned}
\]
Since $\omega_{\hat a_j}=C2^{-j}$ is summable, Markov's inequality and the Borel--Cantelli lemma give $\mathcal C^B_{2,\hat a_j}\to e^{-m_{(1,\infty)}t}FHG$ almost surely. So $\mathcal C^B_2=e^{-m_{(1,\infty)}t}FHG$ almost surely, and (i) holds. The measurability of $\mathcal C^B_2$ follows from its definition as a limit inferior of series over the small atoms.

(ii) The limits satisfy $\E[F]=1$, $\E[H]=\varrho$, $\E[G]=\vartheta_2$ and
\[
\|F\|_{\mathbb L^p(\Pp)}\le K,\qquad\|H\|_{\mathbb L^p(\Pp)}\le K\varrho,\qquad\|G\|_{\mathbb L^p(\Pp)}\le K\vartheta_2 .
\]
If $X\ge0$, $\E[X]>0$ and $\|X\|_{\mathbb L^p(\Pp)}\le K\,\E[X]$, H\"older's inequality gives
\[
\E[X]\le\tfrac12\E[X]+\|X\|_{\mathbb L^p(\Pp)}\,\Pp\big(X\ge\tfrac12\E[X]\big)^{1-1/p},
\]
so $\Pp(X\ge\frac12\E[X])\ge(2K)^{-p/(p-1)}$. If $\vartheta_2=0$, the event in (ii) has probability $1$, because $\mathcal C^B_2\ge0$. If $\vartheta_2>0$, we apply the bound $\Pp(X\ge\frac12\E[X])\ge(2K)^{-p/(p-1)}$ to $X=F$, $X=H$ and $X=G$. These variables are independent, and on the event that each of them is at least half its mean we have $FHG\ge\varrho\,\vartheta_2/8$. Since $m_{(1,\infty)}=\alpha\beta/(\alpha-1)\le\alpha\bar\beta/(\alpha-1)$, this proves (ii).
\end{proof}

Lemma~\ref{lem:coeff}(ii) is used below with $(r_1,y_1;r_2,y_2)$ replaced by the times and positions of two large atoms.
Let $(T_1,Y_1,T_2,Y_2)$ be a $\mathcal G_{(1,\infty)}$-measurable random element of $\{0<r_1<r_2<t\}\times(\R^d)^2$, let $A\in\mathcal G_{(1,\infty)}$ and $h\ge0$. Since $\mathcal C^B_2$ is jointly measurable and $\mathcal G_{(0,1]}$-measurable, and $\mathcal G_{(0,1]}$ is independent of $\mathcal G_{(1,\infty)}$, Fubini's theorem gives
\begin{equation}\label{eq:freeze}
\Pp\big(A\cap\{\mathcal C^B_2(T_1,Y_1;T_2,Y_2)\ge h\}\big)=\E\big[\one_A\,\psi_h(T_1,Y_1;T_2,Y_2)\big],
\end{equation}
where $\psi_h(r_1,y_1;r_2,y_2):=\Pp\big(\mathcal C^B_2(r_1,y_1;r_2,y_2)\ge h\big)$ is a deterministic function. The identity \eqref{eq:freeze}, together with the lower bound on $\psi_h$ from Lemma~\ref{lem:coeff}(ii), is used in the proof of Proposition~\ref{prop:pairs}, in \eqref{eq:chi-lower}.

\LeanMark{lem:atoms}{Covered}
\begin{lemma}[Two large atoms]\label{lem:atoms}
Let $0<\beta\le\bar\beta$ and let $B\subset\R^d$ be a bounded Borel set. Almost surely, for every pair of atoms $\mathbf e_i,\mathbf e_{i'}$ with $\zeta_i,\zeta_{i'}>1$ and $\tau_i<\tau_{i'}<t$,
\[
\int_Bu(t,x)\,\mathrm dx\ge\beta^2\zeta_i\zeta_{i'}\,\mathcal C^B_2(\tau_i,\eta_i;\tau_{i'},\eta_{i'}).
\]
\end{lemma}

\begin{proof}
Let $a\in(0,1)$ and $J=(1,\infty)$. The expansion \eqref{eq:large-positive}, $u_{(a,\infty)}(t,x)=e^{-m_Jt}\sum_nU_n(t,x)$, is an identity between sums of nonnegative terms. Keep only the term of $U_2$ with indices $(i,i')$. By Fubini's theorem we may integrate over $x\in B$, and we obtain, almost surely and for all pairs of atoms at once,
\[
\int_Bu_{(a,\infty)}(t,x)\,\mathrm dx\ge\beta^2\zeta_i\zeta_{i'}\,\mathcal C^B_{2,a}(\tau_i,\eta_i;\tau_{i'},\eta_{i'}).
\]
Take $a=\hat a_j$ as in Lemma~\ref{lem:coeff}. By Theorem~\ref{thm:existence} and dominated convergence in $x$,
\[
\int_Bu_{(\hat a_j,\infty)}(t,x)\,\mathrm dx\longrightarrow\int_Bu(t,x)\,\mathrm dx\qquad\text{in }\mathbb L^1(\Pp),
\]
hence almost surely along a subsequence $j_m$. Along this subsequence,
\[
\int_Bu(t,x)\,\mathrm dx\ge\beta^2\zeta_i\zeta_{i'}\liminf_{m}\mathcal C^B_{2,\hat a_{j_m}}(\tau_i,\eta_i;\tau_{i'},\eta_{i'})\ge\beta^2\zeta_i\zeta_{i'}\,\mathcal C^B_2(\tau_i,\eta_i;\tau_{i'},\eta_{i'})
\]
for all pairs of atoms simultaneously.
\end{proof}

Lemma~\ref{lem:pairs} bounds the integral $\mathcal I_A$, which appears in the probability of condition~\ref{cond:marks} in the proof of Proposition~\ref{prop:pairs}.

\LeanMark{lem:pairs}{Covered}
\begin{lemma}[Pairs of marks]\label{lem:pairs}
For $A>1$ and $\varsigma>0$ let
\[
\mathcal I_A(\varsigma):=\int\!\!\int\one_{\{A^{1/4}\le w_1,w_2\le A^{3/4},\ w_1w_2>\varsigma A\}}\,(w_1w_2)^{-1-\alpha}\,\mathrm dw_1\,\mathrm dw_2 .
\]
Then $\mathcal I_A$ is nonincreasing,
\[
\mathcal I_A(\varsigma)\le\frac1{2\alpha}\,\varsigma^{-\alpha}A^{-\alpha}\log A\qquad\text{for all }\varsigma>0,
\]
and
\[
\mathcal I_A(\varsigma)\ge\frac1\alpha\,\varsigma^{-\alpha}A^{-\alpha}\Big(\frac12\log A-\log\varsigma-\frac1\alpha\Big)\qquad\text{for }1\le\varsigma\le A^{1/2}.
\]
\end{lemma}

\begin{proof}
Write $w_-:=A^{1/4}$ and $w_+:=A^{3/4}$, so that $w_-w_+=A$. For the upper bound, drop the constraints $w_-\le w_2\le w_+$:
\[
\mathcal I_A(\varsigma)\le\int_{w_-}^{w_+}w_1^{-1-\alpha}\int_{\varsigma A/w_1}^\infty w_2^{-1-\alpha}\,\mathrm dw_2\,\mathrm dw_1=\frac{(\varsigma A)^{-\alpha}}{\alpha}\int_{w_-}^{w_+}\frac{\mathrm dw_1}{w_1}=\frac{(\varsigma A)^{-\alpha}}{2\alpha}\log A .
\]
Let $1\le\varsigma\le A^{1/2}$, so that $\varsigma w_-\le w_+$. If $w_1<\varsigma w_-$, then $\varsigma A/w_1>w_+$ and no $w_2$ is admissible. If $\varsigma w_-\le w_1\le w_+$, then $w_-\le\varsigma A/w_1\le w_+$, because $\varsigma\ge1$. Hence
\[
\mathcal I_A(\varsigma)=\int_{\varsigma w_-}^{w_+}w_1^{-1-\alpha}\,\frac{(\varsigma A/w_1)^{-\alpha}-w_+^{-\alpha}}{\alpha}\,\mathrm dw_1\ge\frac{(\varsigma A)^{-\alpha}}{\alpha}\log\frac{w_+}{\varsigma w_-}-\frac{w_+^{-\alpha}(\varsigma w_-)^{-\alpha}}{\alpha^2},
\]
and $\log(w_+/(\varsigma w_-))=\frac12\log A-\log\varsigma$, $w_+^{-\alpha}(\varsigma w_-)^{-\alpha}=(\varsigma A)^{-\alpha}$.
\end{proof}

\LeanMark{prop:pairs}{Covered}
\begin{proposition}\label{prop:pairs}
Let $\beta_R$ and $R_n$ be as in Proposition~\ref{prop:unbounded}, let $q$ and $\phi$ be as in \eqref{eq:q-phi}, let $b=R^\phi$ and $L=(2td\log R)^{1/2}$, and let $W_{k,R}$ be as in \eqref{eq:WkR}. Then, for every $\theta>0$,
\[
\sum_{k\in\mathcal K_R}\Pp\big(W_{k,R}(t)>\theta\big)\longrightarrow\infty\qquad\text{along }R=R_n .
\]
\end{proposition}

\begin{proof}
Let $\Theta_1:=[t/4,t/3)$ and $\Theta_2:=[2t/3,3t/4)$.

Fix $\theta>0$. In this proof we take $R=R_n$ sufficiently large. Call the block $C_k$ \emph{full} if $k\in\mathcal K_R^{\mathrm{full}}$, that is, if $\overline{C_k}\subset Q_R$. This holds exactly when every $k_i$ lies in $[-R/b,R/b-1]$, so $\mathcal K_R^{\mathrm{full}}$ has at least $(2R/b-2)^d$ and at most $(2R/b)^d$ elements. For $k\in\mathcal K_R^{\mathrm{full}}$ we have $B_k\subset Q_R$, and since $\tilde u_k$ has the law of $u$,
\[
\Pp\big(W_{k,R}(t)>\theta\big)=\Pp\Big(\int_{B_k}\big(u(t,x)-1\big)\,\mathrm dx>A_R\theta\Big).
\]

Let $B'_k:=bk+(2L,b-2L)^d$. Every $y\in B'_k$ has distance at least $L$ from $\R^d\setminus B_k$, so by \eqref{eq:exit} and $e^{-L^2/(2t)}=R^{-d}$, for $0<r<t$,
\begin{equation}\label{eq:heat-mass}
(\rho_{t-r}*\one_{B_k})(y)\ge\Pp_y\big(\sigma_{B_k}>t-r\big)\ge1-2dR^{-d}.
\end{equation}

For $c\in\mathbb Z^d$ let $\square_c:=c+[0,1)^d$ be the unit cell at $c$, and let $n_k$ be the number of unit cells contained in $B'_k$. Then $(b-4L-2)^d\le n_k\le b^d$ and $\leb(B'_k)\ge(b-4L)^d$. Since $b/R\to0$ and $L/b\to0$,
\begin{equation}\label{eq:counting}
\sum_{k\in\mathcal K_R^{\mathrm{full}}}n_k\ge2^dR^d\big(1-o(1)\big),\qquad\sum_{k\in\mathcal K_R^{\mathrm{full}}}\leb(B'_k)\ge2^dR^d\big(1-o(1)\big).
\end{equation}
In the rest of the proof $k\in\mathcal K_R^{\mathrm{full}}$, and we write $B=B_k$ and $B'=B'_k$.

If $r_1\in\Theta_1$, $r_2\in\Theta_2$ and $y_1,y_2$ lie in the same unit cell, then $r_2-r_1\in(t/3,t/2]$ and $|y_2-y_1|\le\sqrt d$, so
\[
\rho_{r_2-r_1}(y_2-y_1)\ge p_*:=(\pi t)^{-d/2}e^{-3d/(2t)} .
\]
Put
\[
h_0:=e^{-\alpha\bar\beta t/(\alpha-1)}\,\frac{3p_*}{32},\qquad\varsigma_R:=\frac{\theta+b^d/A_R}{h_0}.
\]
For a unit cell $\square_c\subset B'$, let $\chi_c$ be the indicator of the event that:
\begin{enumerate}[label=(\alph*)]
\item there is exactly one large atom in $\Theta_1\times\square_c\times(1,\infty)$ and exactly one large atom in $\Theta_2\times\square_c\times(1,\infty)$; call them $\mathbf e_{i_1}=(\tau_{i_1},\eta_{i_1},\zeta_{i_1})$ and $\mathbf e_{i_2}=(\tau_{i_2},\eta_{i_2},\zeta_{i_2})$;
\item\label{cond:marks} $A_R^{1/4}\le\beta \zeta_{i_1},\beta \zeta_{i_2}\le A_R^{3/4}$ and $\beta^2\zeta_{i_1}\zeta_{i_2}>\varsigma_RA_R$;
\item $\mathcal C^B_2(\tau_{i_1},\eta_{i_1};\tau_{i_2},\eta_{i_2})\ge h_0$.
\end{enumerate}
Let $N_{2,k}:=\sum_{\square_c\subset B'}\chi_c$. By Lemma~\ref{lem:atoms}, on $\{\chi_c=1\}$,
\[
\int_Bu(t,x)\,\mathrm dx\ge\beta^2\zeta_{i_1}\zeta_{i_2}\,h_0>\varsigma_RA_Rh_0=A_R\theta+b^d\ge A_R\theta+\leb(B),
\]
that is, $\int_B(u(t,x)-1)\,\mathrm dx>A_R\theta$. Hence
\begin{equation}\label{eq:pair-event}
\Pp\big(W_{k,R}(t)>\theta\big)\ge\Pp\big(N_{2,k}\ge1\big).
\end{equation}

We now bound $\E[\chi_c]$ from below. Let $r_l\in\Theta_l$ and $y_1,y_2\in\square_c$. Then $\varrho\ge p_*$ and, by \eqref{eq:heat-mass}, $\vartheta_2=(\rho_{t-r_2}*\one_B)(y_2)\ge\frac34$ for large $R$. So $e^{-\alpha\bar\beta t/(\alpha-1)}\varrho\,\vartheta_2/8\ge h_0$, and Lemma~\ref{lem:coeff}(ii) gives
\[
\Pp\big(\mathcal C^B_2(r_1,y_1;r_2,y_2)\ge h_0\big)\ge p_{\mathcal C} .
\]
Let $\chi'_c$ be the indicator of the event in (a)--(b), and $P_R:=\E[\chi'_c]$. The event $\{\chi'_c=1\}$ belongs to $\mathcal G_{(1,\infty)}$, and on it the two atoms $\mathbf e_{i_1},\mathbf e_{i_2}$ are $\mathcal G_{(1,\infty)}$-measurable. By \eqref{eq:freeze} with $h=h_0$,
\begin{equation}\label{eq:chi-lower}
\E[\chi_c]=\E\big[\chi'_c\,\psi_{h_0}(\tau_{i_1},\eta_{i_1};\tau_{i_2},\eta_{i_2})\big]\ge p_{\mathcal C}\,P_R .
\end{equation}

By the paragraph before Lemma~\ref{lem:coeff}, the restriction of $N$ to $(0,\infty)\times\R^d\times(1,\infty)$ is a Poisson random measure with intensity $\mathrm dr\,\mathrm dy\,\nu_\alpha|_{(1,\infty)}(\mathrm dz)$, and $\nu_\alpha((1,\infty))=1$.
Hence the numbers of large atoms in $\Theta_1\times\square_c\times(1,\infty)$ and in $\Theta_2\times\square_c\times(1,\infty)$ are independent Poisson random variables with mean $t/12$, and, given these numbers, the marks of these atoms are independent with law $\nu_\alpha|_{(1,\infty)}$.
By \eqref{eq:beta-range}, $A_R^{1/4}/\beta>1$ for large $R$, so condition~\ref{cond:marks} implies $\zeta_{i_1},\zeta_{i_2}>1$.
With the substitution $w=\beta z$ we have $\nu_\alpha(\mathrm dz)=\alpha\beta^\alpha w^{-1-\alpha}\,\mathrm dw$, and therefore
\[
P_R=e^{-t/6}\Big(\frac t{12}\Big)^2\alpha^2\beta^{2\alpha}\,\mathcal I_{A_R}(\varsigma_R).
\]

By \eqref{eq:beta-range} and $\phi<1/\alpha$, $b^d/A_R\le R^{d(\phi-1/\alpha)}(\log R)^{1/\alpha}\to0$, so $\varsigma_R\to \theta/h_0$. Let $\varsigma_*:=\max(2\theta/h_0,1)$. For large $R$, $\max(\varsigma_R,1)\le\varsigma_*\le A_R^{1/2}$ and $\frac12\log A_R-\log\varsigma_*-\frac1\alpha\ge\frac14\log A_R$. Since $\mathcal I_{A_R}$ is nonincreasing, Lemma~\ref{lem:pairs} gives
\[
\mathcal I_{A_R}(\varsigma_R)\ge\mathcal I_{A_R}(\varsigma_*)\ge\frac1{4\alpha}\,\varsigma_*^{-\alpha}A_R^{-\alpha}\log A_R .
\]

By \eqref{eq:beta-range}, $\frac d{2\alpha}\log R\le\log A_R\le\frac{2d}\alpha\log R$ for large $R$. Since $\beta^{2\alpha}A_R^{-\alpha}R^d=\beta^\alpha$, \eqref{eq:counting} gives, for large $R$,
\begin{equation}\label{eq:two-atoms}
\sum_{k\in\mathcal K_R^{\mathrm{full}}}\E[N_{2,k}]\ge p_{\mathcal C}\,P_R\sum_{k\in\mathcal K_R^{\mathrm{full}}}n_k\ge\frac{p_{\mathcal C}c_\theta}2\,\beta^\alpha\log A_R\ge\frac{p_{\mathcal C}c_{\theta}d}{4\alpha}\,\beta^\alpha\log R,
\end{equation}
where $c_\theta:=2^de^{-t/6}\big(\frac t{12}\big)^2\frac\alpha4\,\varsigma_*^{-\alpha}$. The right-hand side of \eqref{eq:two-atoms} tends to infinity along $R_n$.

We also need an upper bound on $\E[N'_{2,k}]$, where
\begin{equation}\label{eq:N2-prime}
N'_{2,k}:=\sum_{\square_c\subset B'}\chi'_c\ge N_{2,k}.
\end{equation}
By the upper bound of Lemma~\ref{lem:pairs}, $\varsigma_R\ge \theta/h_0$, $\beta^{2\alpha}A_R^{-\alpha}=\beta^\alpha R^{-d}\le\bar\beta^\alpha R^{-d}$ and $\log A_R\le\frac{2d}\alpha\log R$,
\begin{equation}\label{eq:N2-prime-upper}
\E[N'_{2,k}]=n_kP_R\le b^d\Big(\frac t{12}\Big)^2\frac\alpha2\Big(\frac{h_0}\theta\Big)^\alpha\beta^{2\alpha}A_R^{-\alpha}\log A_R\le c'_\theta\Big(\frac bR\Big)^d\log R,
\end{equation}
with $c'_\theta:=d\,\bar\beta^\alpha\big(\frac t{12}\big)^2\big(\frac{h_0}\theta\big)^\alpha$ independent of $R$.

Fix $k\in\mathcal K_R^{\mathrm{full}}$. To bound the right-hand side of \eqref{eq:pair-event} from below we use the elementary inequality $\one_{\{n\ge1\}}\ge n-\frac12n(n-1)$ for integers $n\ge0$. Since $n(n-1)$ is nondecreasing in $n$ and $N_{2,k}\le N'_{2,k}$,
\[
\Pp\big(N_{2,k}\ge1\big)\ge\E[N_{2,k}]-\frac12\,\E\big[N'_{2,k}(N'_{2,k}-1)\big].
\]
The sets $\Theta_l\times\square_c$ of distinct cells are disjoint, so the indicators $\chi'_c$ are independent, and $\E[N'_{2,k}(N'_{2,k}-1)]\le(\E[N'_{2,k}])^2$. Hence, by \eqref{eq:pair-event},
\[
\Pp\big(W_{k,R}(t)>\theta\big)\ge\E[N_{2,k}]-\frac12\big(\E[N'_{2,k}]\big)^2 .
\]
Now sum over $k\in\mathcal K_R^{\mathrm{full}}$. This set has at most $(2R/b)^d$ elements, and by \eqref{eq:N2-prime-upper},
\[
\sum_{k\in\mathcal K_R^{\mathrm{full}}}\frac12\big(\E[N'_{2,k}]\big)^2\le\frac12\Big(\frac{2R}b\Big)^d\Big(\frac bR\Big)^{2d}\big(c'_\theta\log R\big)^2\longrightarrow0,
\]
because $(b/R)^d=R^{-d(1-\phi)}$ decays faster than any power of $\log R$. The indices $k\in\mathcal K_R\setminus\mathcal K_R^{\mathrm{full}}$ only add nonnegative terms. By \eqref{eq:two-atoms},
\[
\sum_{k\in\mathcal K_R}\Pp\big(W_{k,R}(t)>\theta\big)\longrightarrow\infty\qquad\text{along }R_n .
\]
\end{proof}

\begin{proof}[Proof of Proposition~\ref{prop:unbounded}]
Assume, to get a contradiction, that $u_{R_n}(t)\overset{d}{\Longrightarrow}Z_t$. By Lemma~\ref{lem:step1}, the sums $\sum_{k\in\mathcal K_R}W_{k,R}(t)$ of independent random variables then converge in distribution to $Z_t$ along $R_n$.

The random variables $W_{k,R}(t)$, $k\in\mathcal K_R$, satisfy $\max_{k\in\mathcal K_R}\Pp(|W_{k,R}(t)|>\delta)\to0$ for every $\delta>0$, which is the assumption of \cite[Theorem~15.28]{Kal}.
Since $\tilde u_k\ge0$ has mean $1$, we have $\E[|\tilde u_k(t,x)-1|]\le2$, and $\leb(B_k\cap Q_R)\le b^d$. By Markov's inequality and \eqref{eq:beta-range}, for every $\delta>0$,
\begin{equation}\label{eq:null-array}
\max_{k\in\mathcal K_R}\Pp\big(|W_{k,R}(t)|>\delta\big)\le\frac{2b^d}{\delta A_R}\le\frac{2}{\delta}\,R^{d(\phi-1/\alpha)}(\log R)^{1/\alpha}\longrightarrow0,
\end{equation}
because $\phi<1/\alpha$.

By \eqref{eq:cf}, $Z_t$ is infinitely divisible with L\'evy measure $\Pi=\leb(D_t^1)\,\nu_\alpha$, concentrated on $(0,\infty)$. Since $\leb(D_t^1)=2^dt$ and $\nu_\alpha((\theta,\infty))=\theta^{-\alpha}$, and since $\Pi$ has no atoms, Kallenberg \cite[Theorem~15.28(i) and the proof of Theorem~15.29, pp.~303--304]{Kal} gives, along $R_n$,
\begin{equation}\label{eq:array-tail}
\lim_{R\to\infty}\ \sum_{k\in\mathcal K_R}\Pp\big(W_{k,R}(t)>\theta\big)=2^dt\,\theta^{-\alpha}\qquad\text{for every }\theta>0 .
\end{equation}
The right side is the expected number of atoms of $N$ in $D_t^1\times(\theta,\infty)$. By Proposition~\ref{prop:pairs}, the sum in \eqref{eq:array-tail} tends to infinity along $R_n$ for every $\theta>0$, which contradicts \eqref{eq:array-tail}. Hence $u_{R_n}(t)$ does not converge in distribution to $Z_t$.
\end{proof}

\subsection{The case \texorpdfstring{$\limsup_{R}\beta_R^\alpha\log R<\infty$}{bounded case}: direct proof}\label{sec:direct-necessity}

\LeanMark{prop:direct-necessity}{Covered}
\begin{proposition}\label{prop:direct-necessity}
Let $1<\alpha<\min(2,1+2/d)$ and let $\beta_R>0$ be deterministic. Assume that $\limsup_{R\to\infty}\beta_R^\alpha\log R<\infty$ and that $u_R(t)\overset{d}{\Longrightarrow}Z_t$ as $R\to\infty$. Then $\beta_R^\alpha\log R\to0$.
\end{proposition}

The proof of Proposition~\ref{prop:direct-necessity} has two ingredients. The first is the inequality \eqref{eq:abs-moment-lower}, which is the second inequality of \eqref{eq:rate-lower-reduction} combined with \eqref{eq:rate-T1-lower}. The second is the uniform integrability of $u_R(t)$ (Lemma~\ref{lem:ui}), which turns convergence in distribution into convergence of $\E[|u_R(t)|]$. Section~\ref{sec:nec} is not used. We fix $\Lambda>0$ and replace the assumption $\lambda_R\le c_0$ of Theorem~\ref{thm:wasserstein-rates} by $\lambda_R\le\Lambda$, where $\lambda_R=\beta^\alpha\log R$. Constants may depend on $\Lambda$.

\LeanMark{lem:bounded-lambda}{Covered}
\begin{lemma}\label{lem:bounded-lambda}
Fix $\Lambda>0$.
\begin{enumerate}[label=(\roman*)]
\item The bound \eqref{eq:cutoff-alpha} of Proposition~\ref{prop:alpha} holds for every $b>1$ with $m_{(1,b]}^{(\alpha)}\le\Lambda$, with a constant $C=C(d,\alpha,p,T,\Lambda)$.
\item There are constants $c,C>0$ and $R_0\ge e$, depending only on $d,\alpha,t,\Lambda$, such that, for $0<\beta\le1$, $R\ge R_0$ and $\lambda_R\le\Lambda$,
\begin{equation}\label{eq:abs-moment-lower}
\E\bigl[\big|u_R^{(\beta)}(t)\big|\bigr]-\E[|Z_t|]\ge c\lambda_R-CR^{-1/2}.
\end{equation}
\end{enumerate}
\end{lemma}

\begin{proof}
(i) The bound \eqref{eq:Vn-alpha}, with $J=(1,b]$, does not use the assumption $m_J^{(\alpha)}\le1$; the proof of Proposition~\ref{prop:alpha} uses this assumption only to sum \eqref{eq:Vn-alpha} over $n\ge1$. If $m_J^{(\alpha)}\le\Lambda$, then
\[
\sum_{n\ge1}\|V_n(r,x)\|_{\mathbb{L}^\alpha(\Pp)}
\le K\big(m_J^{(\alpha)}\big)^{1/\alpha}\sum_{n\ge1}\frac{c_1^n\Lambda^{(n-1)/\alpha}}{\Gamma(1+n\gamma_\alpha)^{1/\alpha}},
\]
and the series converges because $\Gamma(1+n\gamma_\alpha)$ grows faster than every geometric sequence. The rest of the proof of Proposition~\ref{prop:alpha} is unchanged.

(ii) Let $b=R^{\widehat c_*}$, as in \eqref{eq:wass-setup}. Then $m_{(1,b]}^{(\alpha)}=\alpha\widehat c_*\lambda_R\le\alpha\widehat c_*\Lambda$, and (i) gives the moment bounds \eqref{eq:rate-moments} with a constant depending on $\Lambda$. In Lemma~\ref{lem:stable-comparison} and in the proof of the lower bound in Theorem~\ref{thm:wasserstein-rates}, the assumption $\lambda_R\le c_0$ is used only in the following two ways.
\begin{enumerate}[label=(\alph*)]
\item Through \eqref{eq:rate-moments}, which the proof of Lemma~\ref{lem:stable-comparison} uses for \eqref{eq:rate-martingale-moment}, \eqref{eq:stable-comparison-T1} and \eqref{eq:stable-comparison-T2}. With \eqref{eq:rate-moments} for $\lambda_R\le\Lambda$, Lemma~\ref{lem:stable-comparison} holds for $\lambda_R\le\Lambda$; in particular $\sup_{0\le s\le t}\E[|M_s|]\le C_M$ with $C_M=C_M(d,\alpha,t,\Lambda)$.
\item Through the inequality $C_1\beta^p\le\frac14$ for large $R$, where $C_1$ is the constant of \eqref{eq:lower-coefficient-probability}. If $\lambda_R\le\Lambda$, then $\beta\le(\Lambda/\log R)^{1/\alpha}$, so $C_1\beta^p\le\frac14$ for $R\ge R_0(\Lambda)$.
\end{enumerate}
For $\lambda_R\le\Lambda$ and $0<a<1$, the second inequality in \eqref{eq:rate-lower-reduction} gives
\[
\E\bigl[\big|u_R^{(\beta)}(t)\big|\bigr]-\E[|Z_t|]\ge T_1-C\beta R^{-d(\alpha-1)/\alpha}-CR^{-1}-o_a(1).
\]
Let $\iota_1=\frac3{4\alpha}$, as in \eqref{eq:lower-constants}. If $\beta\ge R^{-\iota_1}$, then $T_1\ge c_3\lambda_R$ by \eqref{eq:rate-T1-lower}, and \eqref{eq:young-lower} with $\varepsilon=c_3/2$ gives $C\beta R^{-d(\alpha-1)/\alpha}\le\frac{c_3}2\lambda_R+CR^{-1}$. If $\beta<R^{-\iota_1}$, then $T_1\ge0$ by Lemma~\ref{lem:stable-comparison}, because $f(x)=|x|$ is convex; moreover $\beta R^{-d(\alpha-1)/\alpha}\le R^{-1/2}$, because $\iota_1+\frac{d(\alpha-1)}\alpha\ge1-\frac1{4\alpha}\ge\frac12$, and $\lambda_R\le R^{-3/4}\log R\le CR^{-1/2}$. Thus, in both cases, for every $0<a<1$,
\[
\E\bigl[\big|u_R^{(\beta)}(t)\big|\bigr]-\E[|Z_t|]
\ge c\lambda_R-CR^{-1/2}-o_a(1).
\]
Letting $a\downarrow0$ with $R,\beta,b$ fixed proves the claim.
\end{proof}

\LeanMark{lem:ui}{Covered}
\begin{lemma}\label{lem:ui}
Fix $\Lambda>0$ and $1<q<\alpha$. For $0<a<1$, let $M_t$ be given by \eqref{eq:Ms} with $s=t$,
\[
M_t=\int_{(0,t]\times\R^d\times I}\kappa_R(r,w)\,u_I(r,w)\,z\,\Nt(\mathrm dr,\mathrm dw,\mathrm dz),\qquad I=(a,b],\quad b=R^{\widehat c_*}.
\]
There is a constant $C=C(d,\alpha,t,q,\Lambda)$ such that, for $0<\beta\le1$, $R\ge R_0$, $\lambda_R\le\Lambda$ and $0<a<1$,
\begin{equation}\label{eq:Mt-q}
\|M_t\|_{\mathbb{L}^q(\Pp)}\le C .
\end{equation}
Consequently, if $\beta_R\le1$ and $\beta_R^\alpha\log R\le\Lambda$ for all large $R$, then, for every sequence $R_n\to\infty$, the random variables $u_{R_n}(t)$, $n\ge1$, are uniformly integrable:
\[
\lim_{K\to\infty}\ \sup_{n\ge1}\E\big[|u_{R_n}(t)|;\ |u_{R_n}(t)|>K\big]=0 .
\]
\end{lemma}

\begin{proof}
The integrand $\kappa_R(r,w)\,u_I(r,w)\,z\,\one_I(z)$ of $M_t$ is integrable with respect to $\mu$, by \eqref{eq:M-integrable}. Lemma~\ref{lem:amplitude-q} with $F=\kappa_Ru_I$, the bound $\E[u_I(s,y)^\alpha]\le C$ of \eqref{eq:rate-moments}, which holds for $\lambda_R\le\Lambda$ by Lemma~\ref{lem:bounded-lambda}(i), and $g_R\le2^d$ from \eqref{eq:rate-clock} give
\[
\|M_t\|_{\mathbb{L}^q(\Pp)}
\le C_{\alpha,q}\Big(\int_0^t\int_{\R^d}\kappa_R(s,y)^\alpha\,\E[u_I(s,y)^\alpha]\,\mathrm dy\,\mathrm ds\Big)^{1/\alpha}
\le C_{\alpha,q}\big(C\,2^dt\big)^{1/\alpha}.
\]
This is \eqref{eq:Mt-q}.

Let $R_n\to\infty$, and write $X_n:=u_{R_n}(t)$. By \eqref{eq:rate-cutoff-removal}, for every large $n$ we can choose $a_n\in(0,1)$ such that the variable $Y_n:=M_t$, defined with $R=R_n$, $\beta=\beta_{R_n}$ and $a=a_n$, satisfies
\[
\E[|X_n-Y_n|]\le\varepsilon_n:=\frac1n+CR_n^{-1}.
\]
By \eqref{eq:Mt-q}, $\|Y_n\|_{\mathbb{L}^q(\Pp)}\le C$, hence $\E[|X_n|]\le\varepsilon_n+C$. For $K>0$, H\"older's inequality and Markov's inequality give
\[
\E\big[|X_n|;\ |X_n|>K\big]
\le\E[|X_n-Y_n|]+\|Y_n\|_{\mathbb{L}^q(\Pp)}\,\Pp\big(|X_n|>K\big)^{1-1/q}
\le\varepsilon_n+C\Big(\frac{\varepsilon_n+C}{K}\Big)^{1-1/q}.
\]
Since $\varepsilon_n\to0$, letting first $n\to\infty$ and then $K\to\infty$ gives
\[
\lim_{K\to\infty}\limsup_{n\to\infty}\E\big[|X_n|;\ |X_n|>K\big]=0.
\]
Each of the remaining finitely many $X_n$ is integrable, so $\E[|X_n|;|X_n|>K]\to0$ as $K\to\infty$ for each of them.
This proves the uniform integrability.
\end{proof}

\begin{proof}[Proof of Proposition~\ref{prop:direct-necessity}]
Choose $R_1\ge e$ such that $\Lambda:=\sup_{R\ge R_1}\beta_R^\alpha\log R<\infty$. Then $\beta_R\le(\Lambda/\log R)^{1/\alpha}\le1$ for $R\ge\max(R_1,e^\Lambda)$. Let $R_n\to\infty$. By Lemma~\ref{lem:ui}, the variables $u_{R_n}(t)$ are uniformly integrable. Since $|u_{R_n}(t)|\overset{d}{\Longrightarrow}|Z_t|$, uniform integrability gives $\E[|u_{R_n}(t)|]\to\E[|Z_t|]$ \cite[Lemma~4.11]{Kal}. By \eqref{eq:abs-moment-lower} with $R=R_n$ and $\beta=\beta_{R_n}$,
\[
c\,\beta_{R_n}^\alpha\log R_n\le\E[|u_{R_n}(t)|]-\E[|Z_t|]+CR_n^{-1/2}\longrightarrow0.
\]
Since the sequence $R_n\to\infty$ is arbitrary, $\beta_R^\alpha\log R\to0$.
\end{proof}

\section{Proofs of the corollaries}\label{sec:proof-corollaries}

\subsection{Proof of Corollary~\ref{cor:finite-dimensional}}\label{sec:proof-fdd}

\begin{proof}
We first extend the comparison of Theorem~\ref{thm:quant} to a box $B$ with side lengths $\ell_1,\ldots,\ell_d>0$. Fix $t>0$ and write
\[
D_{t,B}^R:=(0,t)\times B(R),\qquad
\Phi_{R,t,B}(s,y):=
\begin{cases}
(\rho_{t-s}*\one_{B(R)})(y),&0<s<t,\\
0,&\text{otherwise}.
\end{cases}
\]
For every $v\in\R^d$, translating the box one coordinate at a time gives
\[
\leb\big((B(R)-v)\triangle B(R)\big)
\le2R^{d-1}\sum_{i=1}^d|v_i|
\prod_{m\ne i}\ell_m.
\]
As in the derivation of \eqref{eq:heat-layer}, average this bound with $v=\sqrt{t-s}\,\mathbf g$, where $\mathbf g$ is a standard Gaussian vector, and integrate over $s$. Since $|\Phi_{R,t,B}-\one_{D_{t,B}^R}|\le1$, this gives
\begin{equation}\label{eq:box-boundary}
\begin{aligned}
&\int_0^t\int_{\R^d}
\big|\Phi_{R,t,B}-\one_{D_{t,B}^R}\big|^\alpha\,\mathrm dy\,\mathrm ds\\
&\qquad\le c_B R^{d-1}t^{3/2},
\qquad
c_B:=\frac43\Big(\frac2\pi\Big)^{1/2}
\sum_{i=1}^d\prod_{m\ne i}\ell_m.
\end{aligned}
\end{equation}
An empty product is understood to be $1$.

The proofs of Lemmas~\ref{lem:averaged}, \ref{lem:remainder} and~\ref{lem:remove-cutoffs} apply with $Q_R$ replaced by $B(R)$ and $\Phi_R$ by $\Phi_{R,t,B}$: we have $0\le\Phi_{R,t,B}\le1$ and $\int_0^t\int_{\R^d}\Phi_{R,t,B}\,\mathrm dy\,\mathrm ds=tR^d\leb(B)$, and \eqref{eq:box-boundary} replaces Lemma~\ref{lem:boundary}. Set $\beta=\beta_R$ and $b=R^{c_*}$, with $c_*$ from \eqref{eq:bR}, and let $a\downarrow0$ at fixed $R$. Since $\beta_R^\alpha\log R\to0$, this gives, with $C=C(d,\alpha,p,t,B)$ and for all large $R$,
\begin{equation}\label{eq:box-comparison}
\E\bigl[\big|u_R(t;B)-R^{-d/\alpha}\xi^{(\alpha)}(D_{t,B}^R)\big|\bigr]
\le C\Big((\beta_R^\alpha\log R)^{1/\alpha}+R^{-1/\alpha}\Big).
\end{equation}

Now fix the finite collection $(t_j,B_j)_{j=1}^k$ and define
\[
Y_{R,j}:=R^{-d/\alpha}\xi^{(\alpha)}((0,t_j)\times B_j(R)).
\]
Coordinates with $t_j=0$ vanish. Applying \eqref{eq:box-comparison} to the remaining coordinates gives
\[
\E\Bigl[\sum_{j=1}^k\big|u_R(t_j;B_j)-Y_{R,j}\big|\Bigr]\longrightarrow0.
\]
The vector $(Y_{R,j})_{j=1}^k$ satisfies
\begin{equation}\label{eq:joint-window-law}
(Y_{R,j})_{j=1}^k\overset d=(Z_{t_j}(B_j))_{j=1}^k.
\end{equation}
Indeed, partition the union of the sets $(0,t_j)\times B_j$ into finitely many disjoint Borel sets $E_1,\ldots,E_n$ so that every set $(0,t_j)\times B_j$ is a union of some of the sets $E_l$. Under the map $T_R(s,y):=(s,Ry)$, each set has volume $\leb(T_RE_l)=R^d\leb(E_l)$. By \eqref{eq:cf},
\[
R^{-d/\alpha}\xi^{(\alpha)}(T_RE_l)
\overset d=\xi^{(\alpha)}(E_l).
\]
The variables indexed by $l$ are independent on both sides. Summing, for each $j$, over the sets $E_l$ contained in $(0,t_j)\times B_j$ proves \eqref{eq:joint-window-law}, also when the sets $(0,t_j)\times B_j$ overlap. Slutsky's theorem then gives \eqref{eq:fdd-limit}.

It remains to prove the statements about the processes $(Z_t(B))_{t\ge0}$. For a fixed $B$, let $a_n:=2^{-n}$, $n\ge0$, and define
\[
Z_t^{(n)}(B):=
\int_{(0,t]\times B\times(a_n,\infty)}z\,\Nt(\mathrm ds,\mathrm dy,\mathrm dz).
\]
Each of these processes has c\`adl\`ag paths, since it is a finite sum of jumps minus a linear compensator on every bounded time interval. Their successive differences use only the marks in $(a_{n+1},a_n]$ and are square-integrable martingales. Doob's inequality and \eqref{eq:poisson-L2} give, for every $T>0$,
\[
\E\Bigl[\sup_{0\le t\le T}|Z_t^{(n+1)}(B)-Z_t^{(n)}(B)|\Bigr]
\le\Big(\frac{4\alpha T\leb(B)}{2-\alpha}\Big)^{1/2}
a_n^{(2-\alpha)/2}.
\]
The right side is summable in $n$. Hence these processes converge uniformly almost surely on each bounded time interval to a c\`adl\`ag process. For each fixed $t$, the integral over the marks in $(0,a_n]$ tends to zero in $\mathbb L^2(\Pp)$ by \eqref{eq:poisson-L2}, and changing $(0,t]$ to $(0,t)$ does not change the noise almost surely. The limit is therefore a modification of $Z_t(B)$.

Disjoint time intervals give independent increments, and \eqref{eq:cf} yields, for $0\le s<t$,
\[
\E[e^{i\theta(Z_t(B)-Z_s(B))}]
=\exp\big\{\alpha\Gamma(-\alpha)(t-s)\leb(B)(-i\theta)^\alpha\big\}.
\]
Thus the increments are stationary, centered and totally skewed $\alpha$-stable, with L\'evy measure per unit time $\leb(B)\nu_\alpha$. Finally, the constructed process uses only the restriction of $N$ to $(0,\infty)\times B\times(0,\infty)$. These restrictions are independent for boxes whose pairwise intersections have Lebesgue measure zero, which proves that the processes $(Z_t(B))_{t\ge0}$ are independent for such boxes.
\end{proof}

\subsection{Proof of Corollary~\ref{cor:spatial-lln}}\label{sec:proof-spatial-lln}

\begin{proof}
Fix $t>0$ and $1<q<\alpha$, and put $\kappa=d(1-1/q)$. The proof of Lemma~\ref{lem:thin} applies for every $1<q<\alpha$: the only moment bounds it uses are \eqref{eq:moments-uniform} and Lemma~\ref{lem:vBE}. The lower bound $q>\alpha-1/d$ in \eqref{eq:q-phi} is used only to choose $\phi$ in \eqref{eq:q-phi}.

Apply Lemma~\ref{lem:thin} with $E=Q_R$, $g=1$ and $L=(2td\log R)^{1/2}$. Dividing by $(2R)^d$ and using $e^{-L^2/(2t)}=R^{-d}$ gives
\[
\begin{aligned}
\sup_{0<\beta\le1}\E\bigl[\big|\overline u_R^{(\beta)}(t)-1\big|\bigr]
&\le4dR^{-d}\\
&\quad+2^{-\kappa}c_q(2td)^{\kappa/2}
R^{-\kappa}(\log R)^{\kappa/2}.
\end{aligned}
\]
Here $c_q$ is the constant of Lemma~\ref{lem:thin}, defined with $M_q^*$ for this $q$. Since $0<\kappa<d$, the term $4dR^{-d}$ is absorbed into the second term for $R\ge e$. This proves \eqref{eq:spatial-lln} and the convergence in $\mathbb L^1(\Pp)$.

For almost-sure convergence, fix $0<\beta\le1$. Nonnegativity and mean one imply, by Tonelli's theorem on the countably many cubes $Q_n$, $n\ge1$, that $u^{(\beta)}(t,\cdot)$ is nonnegative and locally integrable almost surely. On this event,
\[
H(R):=\int_{Q_R}u^{(\beta)}(t,x)\,\mathrm dx
\]
is finite and nondecreasing for all $R>0$. For each $\gamma>1$, \eqref{eq:spatial-lln} implies
\[
\sum_{n=1}^\infty\E\bigl[\big|\overline u_{\gamma^n}^{(\beta)}(t)-1\big|\bigr]<\infty,
\]
because $\gamma^{-n\kappa}(n\log\gamma)^{\kappa/2}$ is summable; for the finitely many $n$ with $\gamma^n<e$, use $\E[|\overline u_{\gamma^n}^{(\beta)}(t)-1|]\le2$. Tonelli's theorem therefore gives $\overline u_{\gamma^n}^{(\beta)}(t)\to1$ almost surely.
For $\gamma^n\le R\le \gamma^{n+1}$, monotonicity of $H$ yields
\[
\gamma^{-d}\overline u_{\gamma^n}^{(\beta)}(t)
\le\overline u_R^{(\beta)}(t)
\le \gamma^d\overline u_{\gamma^{n+1}}^{(\beta)}(t).
\]
Take the intersection over $m\ge1$ of the events of probability one on which $\overline u_{\gamma^n}^{(\beta)}(t)\to1$ with $\gamma=1+1/m$. On it,
\[
(1+1/m)^{-d}
\le\liminf_{R\to\infty}\overline u_R^{(\beta)}(t)
\le\limsup_{R\to\infty}\overline u_R^{(\beta)}(t)
\le(1+1/m)^d
\]
for every $m$. Letting $m\to\infty$ proves the almost-sure limit for all real $R\to\infty$.
\end{proof}

\appendix
\section{Auxiliary estimates}\label{sec:tools}

We use three bounds for compensated Poisson integrals.
They are well known; up to the values of the constants, they follow from \cite[Lemma~A.2, part~2, and (A.3)]{CDH19}, and we include them for the convenience of the reader.
Let $G\in\calP$. If $\E\bigl[\int|G|\,\mathrm d\mu\bigr]<\infty$, then $\int G\,\mathrm d\Nt=\int G\,\mathrm dN-\int G\,\mathrm d\mu$ pathwise, and since $\E\bigl[\int|G|\,\mathrm dN\bigr]=\E\bigl[\int|G|\,\mathrm d\mu\bigr]$ by predictable compensation,
\begin{equation}\label{eq:poisson-L1}
\LeanMarkDisplay{eq:poisson-L1}{Covered}\E\Bigl[\Big|\int G\,\mathrm d\Nt\Big|\Bigr]\le2\,\E\Bigl[\int|G|\,\mathrm d\mu\Bigr] .
\end{equation}
If $\E\bigl[\int G^2\,\mathrm d\mu\bigr]<\infty$, the It\^o isometry gives
\begin{equation}\label{eq:poisson-L2}
\LeanMarkDisplay{eq:poisson-L2}{Covered}\E\Bigl[\Big|\int G\,\mathrm d\Nt\Big|^2\Bigr]=\E\Bigl[\int G^2\,\mathrm d\mu\Bigr] .
\end{equation}
When both conditions hold, the integral in \eqref{eq:poisson-L2} equals $\int G\,\mathrm dN-\int G\,\mathrm d\mu$; see \cite[Appendix~A]{CDH19}.

If $\E\bigl[\int|G|^p\,\mathrm d\mu\bigr]<\infty$, with $p$ the exponent fixed in \eqref{eq:p-choice}, the Burkholder--Davis--Gundy inequality, $p/2\le1$, and predictable compensation give
\begin{equation}\label{eq:cutoff-poisson-p}
\LeanMarkDisplay{eq:cutoff-poisson-p}{Partial}\E\Bigl[\left|\int G\,\mathrm d\Nt\right|^p\Bigr]
\le B_p\E\Bigl[\left(\int |G|^2\,\mathrm dN\right)^{p/2}\Bigr]
\le B_p\E\Bigl[\int |G|^p\,\mathrm dN\Bigr]
=B_p\E\Bigl[\int |G|^p\,\mathrm d\mu\Bigr],
\end{equation}
where $B_p$ depends only on $p$; see \cite[Section~4.3, (4.7)]{BCL23}. If only $\E\bigl[\int|G|^p\,\mathrm d\mu\bigr]<\infty$, then $\int G\,\mathrm d\Nt$ is the limit in $\mathbb L^p(\Pp)$ of the integrals of predictable simple integrands, and \eqref{eq:cutoff-poisson-p} holds up to the value of $B_p$; see \cite[Appendix~A, Theorem~A.1 and (A.3)]{CDH19}.

Lemma~\ref{lem:amplitude} bounds the first absolute moment of the compensated integral of $F(s,y)z$ in terms of the space-time integral of $\E[|F(s,y)|^\alpha]$. We use it for the second term in \eqref{eq:averaged-split}, in Lemma~\ref{lem:remainder}.

\LeanMark{lem:amplitude}{Covered}
\begin{lemma}\label{lem:amplitude}
Let $F\in\calP$, let $I\subset(0,\infty)$ be a Borel set of marks, and put $G(s,y,z):=F(s,y)\,z\,\one_I(z)$. Assume $\E\bigl[\int|G|\,\mathrm d\mu\bigr]<\infty$. Then
\[
\E\Bigl[\Big|\int G\,\mathrm d\Nt\Big|\Bigr]
\le C_\alpha\Big(\E\Bigl[\int_0^\infty\!\!\int_{\R^d}|F(s,y)|^\alpha\,\mathrm dy\,\mathrm ds\Bigr]\Big)^{1/\alpha},
\]
where $C_\alpha:=(\alpha/(2-\alpha))^{1/2}+2\alpha/(\alpha-1)$. The constant does not depend on $I$.
\end{lemma}

\begin{proof}
Put $V:=\E\bigl[\int\!\!\int|F|^\alpha\,\mathrm dy\,\mathrm ds\bigr]$. The cases $V=0$ and $V=\infty$ are immediate, so assume $0<V<\infty$. Set $\theta=V^{1/\alpha}$ and write $G=G_1+G_2$, where
\[
G_1:=G\,\one_{\{|F|z\le\theta\}},\qquad G_2:=G\,\one_{\{|F|z>\theta\}} .
\]
Both are in $\calP$ and satisfy $|G_l|\le|G|$. Integrating over the marks and dropping the restriction to $I$ gives
\begin{equation}\label{eq:G1G2}
\E\Bigl[\int G_1^2\,\mathrm d\mu\Bigr]\le\frac{\alpha}{2-\alpha}\theta^{2-\alpha}V,
\qquad
\E\Bigl[\int|G_2|\,\mathrm d\mu\Bigr]\le\frac{\alpha}{\alpha-1}\theta^{1-\alpha}V.
\end{equation}
Thus \eqref{eq:poisson-L2}, \eqref{eq:poisson-L1} and the triangle inequality yield
\[
\E\Bigl[\Big|\int G\,\mathrm d\Nt\Big|\Bigr]
\le\Big(\frac{\alpha}{2-\alpha}\theta^{2-\alpha}V\Big)^{1/2}
+\frac{2\alpha}{\alpha-1}\theta^{1-\alpha}V
=C_\alpha V^{1/\alpha}.
\]
\end{proof}

Lemma~\ref{lem:amplitude-q} is the version of Lemma~\ref{lem:amplitude} for the norm of $\mathbb{L}^q(\Pp)$ with $1<q<\alpha$. It is used in Lemma~\ref{lem:ui}.

\LeanMark{lem:amplitude-q}{Covered}
\begin{lemma}\label{lem:amplitude-q}
Let $1<q<\alpha$, and let $F$, $I$ and $G(s,y,z)=F(s,y)\,z\,\one_I(z)$ be as in Lemma~\ref{lem:amplitude}, with $\E\bigl[\int|G|\,\mathrm d\mu\bigr]<\infty$. Then
\[
\Big\|\int G\,\mathrm d\Nt\Big\|_{\mathbb{L}^q(\Pp)}
\le C_{\alpha,q}\Big(\E\Bigl[\int_0^\infty\!\!\int_{\R^d}|F(s,y)|^\alpha\,\mathrm dy\,\mathrm ds\Bigr]\Big)^{1/\alpha},
\qquad C_{\alpha,q}:=\Big(\frac{\alpha}{2-\alpha}\Big)^{1/2}+\Big(\frac{B_q\,\alpha}{\alpha-q}\Big)^{1/q},
\]
where $B_q$ is the constant of \eqref{eq:cutoff-poisson-p} with the exponent $q$ in place of $p$. The constant $C_{\alpha,q}$ does not depend on $I$.
\end{lemma}

\begin{proof}
As in the proof of Lemma~\ref{lem:amplitude}, put $V:=\E\bigl[\int\!\!\int|F|^\alpha\,\mathrm dy\,\mathrm ds\bigr]$, assume $0<V<\infty$, set $\theta=V^{1/\alpha}$, and write $G=G_1+G_2$ with $G_1=G\,\one_{\{|F|z\le\theta\}}$ and $G_2=G\,\one_{\{|F|z>\theta\}}$. Since $q<2$, the isometry \eqref{eq:poisson-L2} and the first bound in \eqref{eq:G1G2} give
\[
\Big\|\int G_1\,\mathrm d\Nt\Big\|_{\mathbb{L}^q(\Pp)}
\le\Big(\E\Bigl[\int G_1^2\,\mathrm d\mu\Bigr]\Big)^{1/2}
\le\Big(\frac{\alpha}{2-\alpha}\theta^{2-\alpha}V\Big)^{1/2}
=\Big(\frac{\alpha}{2-\alpha}\Big)^{1/2}V^{1/\alpha}.
\]
The proof of \eqref{eq:cutoff-poisson-p} uses only that its exponent lies in $(1,2]$, so \eqref{eq:cutoff-poisson-p} holds with $q$ in place of $p$. Since $\int_c^\infty z^q\,\nu_\alpha(\mathrm dz)=\frac{\alpha}{\alpha-q}c^{q-\alpha}$ for $c>0$, integrating over the marks $z>\theta/|F|$ and dropping the restriction to $I$ gives
\[
\E\Bigl[\Big|\int G_2\,\mathrm d\Nt\Big|^q\Bigr]
\le B_q\,\E\Bigl[\int|G_2|^q\,\mathrm d\mu\Bigr]
\le B_q\frac{\alpha}{\alpha-q}\theta^{q-\alpha}V
=B_q\frac{\alpha}{\alpha-q}V^{q/\alpha}.
\]
Minkowski's inequality in $\mathbb{L}^q(\Pp)$ gives the claim.
\end{proof}

Lemma~\ref{lem:boundary} bounds the space-time integral of $|\Phi_R-\one_{D_t^R}|^\alpha$, with $\Phi_R$ as in \eqref{eq:PhiR}. It is used in Lemma~\ref{lem:boundary-step}.

\LeanMark{lem:boundary}{Covered}
\begin{lemma}\label{lem:boundary}
For every $R>0$,
\[
\int_0^\infty\!\!\int_{\R^d}\big|\Phi_R(s,y)-\one_{D_t^R}(s,y)\big|^\alpha\,\mathrm dy\,\mathrm ds\le c_d\,R^{d-1}t^{3/2},
\qquad c_d:=\frac{2^{d+1}d}{3}\Big(\frac2\pi\Big)^{1/2}.
\]
\end{lemma}

\begin{proof}
For $v\in\R^d$, translating $Q_R$ one coordinate at a time gives
\[
\leb\big((Q_R-v)\,\triangle\,Q_R\big)\le2(2R)^{d-1}\sum_{i=1}^d|v_i|.
\]
Let $\mathbf g$ be a standard Gaussian vector in $\R^d$. For $r>0$, Jensen's inequality and $\E[|\mathbf g_i|]=(2/\pi)^{1/2}$ give
\begin{equation}\label{eq:heat-layer}
\begin{aligned}
\int_{\R^d}\big|\rho_r*\one_{Q_R}-\one_{Q_R}\big|\,\mathrm dy
&\le\E\bigl[\leb\big((Q_R-\sqrt r\,\mathbf g)\,\triangle\,Q_R\big)\bigr]\\
&\le2^dd\Big(\frac2\pi\Big)^{1/2}R^{d-1}\sqrt r.
\end{aligned}
\end{equation}
Since $|\Phi_R-\one_{D_t^R}|^\alpha\le|\Phi_R-\one_{D_t^R}|$ and both $\Phi_R(s,\cdot)$ and $\one_{D_t^R}(s,\cdot)$ vanish for $s\notin(0,t)$, take $r=t-s$ and integrate over $s\in(0,t)$, using $\int_0^t\sqrt{t-s}\,\mathrm ds=\frac23t^{3/2}$.
\end{proof}

Lemma~\ref{lem:vBE}, due to von Bahr and Esseen \cite{vBE65}, controls moments of order $q\in(1,2]$ of sums of independent centered variables. It is used in Lemma~\ref{lem:thin}.

\LeanMark{lem:vBE}{Covered}
\begin{lemma}\label{lem:vBE}
Let $1<q\le2$ and let $Y_1,\dots,Y_n$ be independent random variables with $\E[Y_j]=0$ and $\E[|Y_j|^q]<\infty$. Then
\[
\E\Bigl[\Big|\sum_{j=1}^nY_j\Big|^q\Bigr]\le2\sum_{j=1}^n\E[|Y_j|^q] .
\]
\end{lemma}

\clearpage
\section{Scope of the formal verification}\label{sec:formal}

\subsection{Coverage by result}\label{sec:lean-coverage}
The Lean~4 companion to this paper can be found in the GitHub repository \url{https://github.com/JuanJimenez961/stablePAM-lean}. Besides the numbered results, the table lists the numbered displays outside the statements of results that carry a margin mark; a display inside the statement of a result is covered by the mark of that result.

\paragraph{Adapted proofs.} The formal proofs do not always follow the proofs of this manuscript.
Several general tools used here are not yet formalized in Mathlib, among them the stochastic integral with respect to an $\alpha$-stable random measure, the stochastic Fubini theorem and the It\^o formula for processes with jumps.
Instead, the companion uses the following results, proved from the Poisson random measure $N$: the compensated cut-off integral, a Fubini theorem for this integral, and an It\^o formula for the cut-off martingale $M$ written through its jumps.
The proofs of the paper are rewritten with these results; for example, the proof of Lemma~\ref{lem:localization} in the companion does not use the killed Brownian motion of Lemma~\ref{lem:killed}, see Section~\ref{sec:lean-checks}.
The statements that are proved, and their differences from the statements of the paper, are given in the table below and in Section~\ref{sec:lean-checks}.

\emph{Covered} means that the statement is formally proved, with the qualifications in the row. \emph{Partial} means that only the parts named in the row are formally proved. \emph{Not covered} means that the statement has no formal proof.
The identities stated for every realization concern the nonnegative series with values in $[0,\infty]$, before setting divergent series equal to zero.

\begingroup
\small
\begin{longtable}{@{}l l >{\raggedright\arraybackslash}p{0.62\linewidth}@{}}
\toprule
\textbf{Result} & \textbf{Status} & \textbf{Scope of the formal proof}\\
\midrule
\endfirsthead
\toprule
\textbf{Result} & \textbf{Status} & \textbf{Scope of the formal proof (continued)}\\
\midrule
\endhead
\bottomrule
\endfoot
\hypertarget{coverage.eq:window-law}{\hyperlink{lean.eq:window-law}{Display~(\ref*{eq:window-law})}} & Covered & For every $R>0$, the law of $R^{-d/\alpha}\xi^{(\alpha)}(D_t^R)$ is the same scaled stable law, so it does not depend on $R$. Lean declaration: {\footnotesize \texttt{exists\_window\_stable\_integrals}}.\\[2pt]
\hypertarget{coverage.additive}{\hyperlink{lean.additive}{Additive case}} & Covered & At fixed $t>0$, {\footnotesize \texttt{Additive.spatial\_average}} constructs one version of the field in \eqref{eq:additive-mild}, jointly measurable in $x$ and $\omega$. In the additive namespace, {\footnotesize \texttt{spatial\_limit}} proves the \hyperlink{lean.additive}{unnumbered spatial-average limit} for every such version. The stochastic integrals are the compensated cut-off integrals of the companion, as in Theorem~\ref{thm:existence}.\\[2pt]
\LeanRow{Theorem}{thm:main}{The convergence in distribution of $u_R(t)$ to $Z_t$ if and only if $\lambda_R\to0$, and the upper bound \eqref{eq:main-wasserstein} for large $R$. Lean declarations: {\footnotesize \texttt{spatial\_average\_stable\_iff}, \texttt{eventual\_window\_wasserstein\_upper}}.}
\LeanRow{Theorem}{thm:wasserstein-rates}{The two-sided bound \eqref{eq:wasserstein-two-sided}, with the same random variable $Z_t$ for all $R$ and $\beta_R$, and the order $\beta_R^\alpha\log R$ of $d_{\mathbb W}(u_R(t),Z_t)$ when $\lambda_R\to0$ and $R^{1/2}\lambda_R\to\infty$. Lean declarations: {\footnotesize \texttt{two\_sided\_wasserstein\_stable\_noise}, \texttt{window\_wasserstein\_exact\_order}}.}
\LeanRow{Corollary}{cor:finite-dimensional}{The joint convergence for finitely many boxes and times, the existence of a c\`adl\`ag version, the characteristic exponent of its increments, and the independence for boxes with pairwise null intersections. Lean declarations: {\footnotesize \texttt{exists\_rectangle\_finite\_dimensional\_limit}, \texttt{exists\_rectangle\_levy\_process}, \texttt{rectangle\_stable\_process\_independent}}.}
\LeanRow{Corollary}{cor:spatial-lln}{The rate \eqref{eq:spatial-lln} in $\mathbb L^1(\Pp)$, uniform in $\beta\le1$, and for each fixed $\beta$ the convergence to $1$, $\Pp$-a.s.\ and in $\mathbb L^1(\Pp)$, along real $R\to\infty$. Lean declarations: {\footnotesize \texttt{spatialMean\_L1\_rate}, \texttt{spatialMean\_law\_of\_large\_numbers}}.}
\hypertarget{coverage.eq:cutoff-mild}{\hyperlink{lean.eq:cutoff-mild}{Display~(\ref*{eq:cutoff-mild})}} & Covered & The mild equation for $I=(a,b]$ and $I=(a,\infty)$, for every realization of $N$, not only almost surely, in the form with the compensator on the left-hand side, so that both sides are nonnegative integrals. Lean declarations: {\footnotesize \texttt{cutoffSol\_mild}, \texttt{cutoffSolTop\_mild}}.\\[2pt]
\LeanRow{Lemma}{lem:cutoff-delete}{The lower bound for $u_{(a,\infty)}(r,x)$ by $e^{-rm_{(b,\infty)}}u_{(a,b]}(r,x)$, and the bound \eqref{eq:cutoff-delete}.}
\LeanRow{Lemma}{lem:cutoff-small}{The bounds \eqref{eq:cutoff-small} and \eqref{eq:cutoff-cauchy}, and the existence of the limit of $u_{(a,1]}$ as $a\downarrow0$.}
\hypertarget{coverage.eq:green-mild}{\hyperlink{lean.eq:green-mild}{Display~(\ref*{eq:green-mild})}} & Covered & The mild equation for the series \eqref{eq:green-series}, for $I=(a,b]$, for every realization of $N$, in the same form as \eqref{eq:cutoff-mild}. Lean declaration: {\footnotesize \texttt{cutoffKernel\_mild}}.\\[2pt]
\hypertarget{coverage.eq:u-from-Z}{\hyperlink{lean.eq:u-from-Z}{Display~(\ref*{eq:u-from-Z})}} & Covered & The identity for every realization of $N$, for $I=(a,b]$ and $I=(a,\infty)$. Lean declarations: {\footnotesize \texttt{cutoffSol\_from\_kernel}, \texttt{cutoffSolTop\_from\_kernel}}.\\[2pt]
\hypertarget{coverage.eq:green-mean}{\hyperlink{lean.eq:green-mean}{Display~(\ref*{eq:green-mean})}} & Covered & The mean of the series \eqref{eq:green-series} for $I=(a,b]$. Lean declaration: {\footnotesize \texttt{lintegral\_cutoffKernel}}.\\[2pt]
\hypertarget{coverage.eq:green-composition}{\hyperlink{lean.eq:green-composition}{Display~(\ref*{eq:green-composition})}} & Covered & The composition identity for fixed deterministic times and points, for $I=(a,b]$ and $I=(a,\infty)$. Lean declarations: {\footnotesize \texttt{ae\_cutoffKernel\_composition}, \texttt{ae\_cutoffKernelTop\_composition}}.\\[2pt]
\hypertarget{coverage.eq:green-propagation}{\hyperlink{lean.eq:green-propagation}{Display~(\ref*{eq:green-propagation})}} & Covered & The propagation identity for fixed deterministic times, also at the initial time, for $I=(a,b]$ and $I=(a,\infty)$. Lean declarations: {\footnotesize \texttt{ae\_cutoffSol\_propagation}, \texttt{ae\_cutoffSolTop\_propagation}}.\\[2pt]
\LeanRow{Lemma}{lem:green-small}{The bounds \eqref{eq:green-small} and \eqref{eq:green-cauchy}, and the existence of the limit of $\mathcal Z_{(a,1]}$ as $a\downarrow0$.}
\LeanRow{Theorem}{thm:existence}{The convergence of the cut-off solutions in $\mathbb L^1(\Pp)$, predictability, nonnegativity, mean one, spatial stationarity and the moment bounds \eqref{eq:moments-uniform}. The mild equation \eqref{eq:mild} is proved with the compensated cut-off integral of the companion; its identification with the stochastic integral of Section~\ref{sec:results} is not formalized.}
\hypertarget{coverage.eq:moments-uniform}{\hyperlink{lean.eq:moments-uniform}{Display~(\ref*{eq:moments-uniform})}} & Covered & The bound for $0\le\beta\le1$, $0<a\le1$, $0\le r\le T$ and $x\in\R^d$, with the constant $8\exp(\Lambda T)$, where $\Lambda$ is an explicit constant that depends only on $d$, $\alpha$ and $q$. The formal proof does not use \cite[Corollary~6.5 and Lemma~5.2]{BCL23}. Lean declaration: {\footnotesize \texttt{moments\_uniform}}.\\[2pt]
\hypertarget{coverage.eq:large-terms}{\hyperlink{lean.eq:large-terms}{Display~(\ref*{eq:large-terms})}} & Covered & The terms $U_n$ in recursive form: $U_0=u_{(a,1]}$, and $U_{n+1}$ is the integral over the atoms with marks in $J$ of $\beta\zeta\,\mathcal Z_{(a,1]}$ times $U_n$; unrolling the recursion gives \eqref{eq:large-terms}. Lean declarations: {\footnotesize \texttt{largePositiveTerm\_zero}, \texttt{largePositiveTerm\_succ}}.\\[2pt]
\hypertarget{coverage.eq:large-positive}{\hyperlink{lean.eq:large-positive}{Display~(\ref*{eq:large-positive})}} & Covered & The expansion for every realization of the atoms with marks in $(a,1]$ and of the atoms with marks in $J$, including $b=\infty$. Lean declaration: {\footnotesize \texttt{sol\_eq\_tsum\_largePositiveTerm}}.\\[2pt]
\hypertarget{coverage.eq:large-positive-mean}{\hyperlink{lean.eq:large-positive-mean}{Display~(\ref*{eq:large-positive-mean})}} & Covered & The mean of $U_n$ for any two disjoint sets of marks on which $\nu_\alpha$ has a finite first moment. Lean declaration: {\footnotesize \texttt{lintegral\_largePositiveTerm\_bands}}.\\[2pt]
\LeanRow{Lemma}{lem:large-compensated}{The signed recursion \eqref{eq:large-recursion} and the absolutely summable expansion \eqref{eq:large-compensated} in $\mathbb L^1(\Pp)$, including the infinite upper cut-off, with an integrand that is predictable for the filtration of $N_J$ enlarged by $\mathcal G_a$, and with the Poisson integral of the companion.}
\LeanRow{Proposition}{prop:alpha}{The bound \eqref{eq:cutoff-alpha} for $b<\infty$ with $m_{(1,b]}^{(\alpha)}\le1$, the bound \eqref{eq:Vn-alpha} for every $n\ge1$, and the summability over $n$ of its right-hand side.}
\LeanRow{Lemma}{lem:averaged}{The identity \eqref{eq:averaged} for finite and infinite upper cut-offs. The formal proof uses a version of the stochastic Fubini theorem for the compensated cut-off integral of the companion, not \cite[Theorem~A.3]{CDH19}; see Section~\ref{sec:lean-checks}.}
\LeanRow{Lemma}{lem:remainder}{The bound \eqref{eq:remainder} on the first absolute moment of the second term in \eqref{eq:averaged-split}.}
\LeanRow{Lemma}{lem:boundary-step}{The bound of the lemma with $c_d$ replaced by $\frac32c_d=2^dd\sqrt{2/\pi}$; the bound with $c_d$ is Lemma~\ref{lem:boundary}.}
\LeanRow{Lemma}{lem:remove-cutoffs}{The comparison \eqref{eq:remove-cutoffs} in $\mathbb L^1(\Pp)$, including the term $(R^{d/\alpha}/b)^{\alpha-1}$.}
\LeanRow{Theorem}{thm:quant}{The bound of the theorem for large $R$, under the condition $\alpha c_*\beta^\alpha\log R\le1$, with the error term $R^{-1/\alpha}$.}
\hypertarget{coverage.eq:rate-moments}{\hyperlink{lean.eq:rate-moments}{Display~(\ref*{eq:rate-moments})}} & Covered & Both bounds, uniformly in $0<a\le1$, $s\le t$ and $y$, at the cut-off $b$ of \eqref{eq:wass-setup}, with a constant that depends on the bound on $\lambda_R$. Lean declaration: {\footnotesize \texttt{comparisonCutoff\_field\_moments}}.\\[2pt]
\hypertarget{coverage.eq:rate-clock}{\hyperlink{lean.eq:rate-clock}{Display~(\ref*{eq:rate-clock})}} & Covered & The bounds on $\sigma_R(s)$ for $R\ge R_0$, and the bound $2^d-CR^{-1}\sqrt{t-s}\le g_R(s)\le2^d$ that precedes \eqref{eq:rate-clock}. Lean declarations: {\footnotesize \texttt{windowClockScale\_bounds}, \texttt{windowClockDensity\_bounds}}.\\[2pt]
\LeanRow{Lemma}{lem:stable-smoothing}{The backward equation and all estimates of Lemma~\ref{lem:stable-smoothing}. The Lean declaration is {\footnotesize \texttt{windowStableTest\_smoothing}}.}
\hypertarget{coverage.eq:stable-law-boundary}{\hyperlink{lean.eq:stable-law-boundary}{Display~(\ref*{eq:stable-law-boundary})}} & Covered & The identity $d_{\mathbb W}(\mathcal L_R(t),Z_t)=(1-\ell_R)\E[|Z_t|]$ and the bound by $CR^{-1}$, for the stochastic integrals of the companion. Lean declaration: {\footnotesize \texttt{stable\_integrals\_boundary}}.\\[2pt]
\LeanRow{Lemma}{lem:stable-comparison}{The identity \eqref{eq:stable-comparison-identity} for the cut-off martingale, with the two comparison terms and the two cut-off errors.}
\hypertarget{coverage.eq:absolute-generator}{\hyperlink{lean.eq:absolute-generator}{Display~(\ref*{eq:absolute-generator})}} & Covered & The identity with the stable law $S_\alpha(1,1,0)$ and $\sigma_R(s)$, for $0\le s<t$ and $R\ge R_0$, with the derivative of $x\mapsto\E|x+\sigma_R(s)X|$ computed in the formal proof. The integral of $|x+z|-|x|-z\,\mathrm{sgn}(x)$ against $\nu_\alpha$ that precedes \eqref{eq:absolute-generator} is also proved, for $x\ne0$. Lean declarations: {\footnotesize \texttt{standardStable\_generator\_identity}, \texttt{oneSidedGenerator\_smoothedAbs}, \texttt{integral\_abs\_jump}}.\\[2pt]
\hypertarget{coverage.eq:add-one-mean}{\hyperlink{lean.eq:add-one-mean}{Display~(\ref*{eq:add-one-mean})}} & Covered & For $\mu$-almost every point $\mathbf x=(r,w,z)$ with $0<r<s$ and $z\in I$: $D_{\mathbf x}M_s=R^{-d/\alpha}z\,u_I(r,w)\mathcal H_s(r,w)\ge0$ almost surely, as in \eqref{eq:add-one-mass}, and $\E[D_{\mathbf x}M_s]=R^{-d/\alpha}z\Phi_R(r,w)\le R^{-d/\alpha}z$; the mean of $\mathcal H_s(r,w)$ follows. Lean declaration: {\footnotesize \texttt{compensatedM\_add\_one}}.\\[2pt]
\hypertarget{coverage.eq:absolute-generator-positive}{\hyperlink{lean.eq:absolute-generator-positive}{Display~(\ref*{eq:absolute-generator-positive})}} & Covered & A positive lower bound $k$ for all $R\ge R_0$, $s\in\Theta$ and $|x|\le K$; the formal statement gives the existence of $k$, and the proof uses the event $\{-B\le X\le-A\}$ as in the manuscript. Lean declaration: {\footnotesize \texttt{standardStable\_generator\_uniform\_positive}}.\\[2pt]
\LeanRow{Proposition}{prop:unbounded}{The formal statement shows that $u_{R_n}(t)$ does not converge in distribution to any random variable, not only to $Z_t$.}
\LeanRow{Lemma}{lem:killed}{The field $v^U_a$, built with Brownian motion killed when it leaves $U$, is not formalized, and the identity $\E[v^U_a(t,x)]=\Pp_x(\sigma_U>t)$ has no formal proof. A bound for the cut-off series restricted to atoms with positions in $U$ is proved; see Section~\ref{sec:lean-checks}.}
\LeanRow{Lemma}{lem:localization}{In (i), Lean proves the bound $4d\,e^{-L^2/(2t)}$ when $x$ is at least $L$ from $U^c$. In (ii), the paper conditions on the noise in $U$ up to time $t$. Lean conditions on the noise in $U$ over all times. If every $x\in E$ is at least $L$ from $U^c$, the error is at most $4d\,e^{-L^2/(2t)}\int_E |g(x)|\,\mathrm dx$. This bound suffices for the block argument.}
\LeanRow{Lemma}{lem:thin}{The bound for every bounded Borel set $E$ and every bounded Borel function $g$.}
\LeanRow{Proposition}{prop:blocks}{The independence of the fields $\tilde u_k$, the fact that each has the law of $u$, and the bound on $\E\big[|u_R^{(\beta)}(t)-\sum_kW_{k,R}(t)|\big]$ for $R\ge b\ge4L>0$.}
\LeanRow{Lemma}{lem:bounded-coupling-moments}{All bounds of the lemma, for $u^{(\beta)}$, $u_{(a,\infty)}$, $u_{(a,1]}$ and $\mathcal Z_{(a,1]}$.}
\LeanRow{Lemma}{lem:step1}{The convergence of $\E\big[|u_R(t)-\sum_kW_{k,R}(t)|\big]$ to zero along $R=R_n$.}
\LeanRow{Lemma}{lem:coeff}{Parts (i) and (ii); the lower bound in (ii) is uniform in $r_1,r_2,y_1,y_2$.}
\LeanRow{Lemma}{lem:atoms}{The lower bound, almost surely for all pairs of atoms with marks larger than $1$ and times before $t$, with $\mathcal C^B_2$ the limit inferior along the cut-offs $\hat a_j$ of Lemma~\ref{lem:coeff}.}
\LeanRow{Lemma}{lem:pairs}{The monotonicity of $\mathcal I_A$ and both bounds.}
\LeanRow{Proposition}{prop:pairs}{The divergence of $\sum_k\Pp(W_{k,R}(t)>\theta)$ along $R=R_n$, for every $\theta>0$.}
\LeanRow{Proposition}{prop:direct-necessity}{The full statement.}
\LeanRow{Lemma}{lem:bounded-lambda}{Part (i) for every $\Lambda>0$, and the lower bound \eqref{eq:abs-moment-lower} with constants that depend on $\Lambda$.}
\LeanRow{Lemma}{lem:ui}{The bound \eqref{eq:Mt-q}, and the uniform integrability of $u_{R_n}(t)$, $n\ge1$, for every sequence $R_n\to\infty$ with $\beta_{R_n}^\alpha\log R_n\le\Lambda$ for large $n$.}
\hypertarget{coverage.eq:poisson-L1}{\hyperlink{lean.eq:poisson-L1}{Display~(\ref*{eq:poisson-L1})}} & Covered & Here and in the next two entries, $G$ is jointly measurable in the atom and the noise configuration. Inserting an atom at the same or a later time leaves its value unchanged. Lean proves the bound for $G$ vanishing outside $S$, when the Mecke formula \cite[Theorem~4.4]{LP} holds for functions that vanish outside $S$, with $\int G\,\mathrm d\Nt=\int G\,\mathrm dN-\int G\,\mathrm d\mu$. Lean declaration: {\footnotesize \texttt{lintegral\_compInt\_le}}.\\[2pt]
\hypertarget{coverage.eq:poisson-L2}{\hyperlink{lean.eq:poisson-L2}{Display~(\ref*{eq:poisson-L2})}} & Covered & For this class of $G$, Lean constructs the integral and proves the exact isometry when $\E\bigl[\int G^2\,\mathrm d\mu\bigr]<\infty$. If also $\E\bigl[\int|G|\,\mathrm d\mu\bigr]<\infty$, the integral agrees with $\int G\,\mathrm dN-\int G\,\mathrm d\mu$. Lean declarations: {\footnotesize \texttt{exists\_isometry}, \texttt{IsCompensatedLpIntegral.isometry}, \texttt{IsCompensatedLpIntegral.ae\_eq\_compInt}}.\\[2pt]
\hypertarget{coverage.eq:cutoff-poisson-p}{\hyperlink{lean.eq:cutoff-poisson-p}{Display~(\ref*{eq:cutoff-poisson-p})}} & Partial & The final $\mathbb L^p(\Pp)$ bound for the same class of $G$, for $1<p<2$, assuming $\E\int|G|^p\,\mathrm d\mu<\infty$, with the constant $p\big(\frac{2^p}{2-p}+\frac{2^{p+1}}{p-1}\big)$ in place of $B_p$. The intermediate Burkholder--Davis--Gundy inequality is not formalized. Lean declarations: {\footnotesize \texttt{exists\_moment\_bound}, \texttt{IsCompensatedLpIntegral.moment\_bound}}.\\[2pt]
\LeanRow{Lemma}{lem:amplitude}{The bound with the displayed constant. In the companion, the integrand $F(s,y)$ is a measurable function of the atoms of $N$ with time before $s$, instead of a predictable random field.}
\LeanRow{Lemma}{lem:amplitude-q}{The bound with a different explicit constant, with the same formulation of the integrand as in Lemma~\ref{lem:amplitude}.}
\LeanRow{Lemma}{lem:boundary}{The bound with the constant $c_d$ of the paper, including the factor $\frac23$.}
\LeanRow{Lemma}{lem:vBE}{The inequality with constant $2$ for $1<q\le2$.}
\end{longtable}
\endgroup

\subsection{Formal setting and checks}\label{sec:lean-checks}

\paragraph{Software and axioms.} The companion uses Lean~4 (version 4.36.0) and Mathlib at commit \texttt{fc4f59e}. We used \texttt{lean-pkg} (\url{https://github.com/lean-pkg/lean-pkg}) to prepare the Lean companion. The proof sources are at \href{https://github.com/JuanJimenez961/stablePAM-lean/tree/f52081af6db223dbece4f230c2d7f60bd319d6b5}{commit~\texttt{f52081af6db2}}. The companion was built with \texttt{lake build} from a fresh download of this revision, and the script \texttt{scripts/check.sh}, which builds the companion and checks which axioms the proofs use, ran without errors. The proofs use only \texttt{propext}, \texttt{Quot.sound} and \texttt{Classical.choice}, and are checked by Lean's kernel. Lean checks that each Lean proof proves its Lean statement, but not that the Lean statement is the result of the paper.
The authors compared each Lean statement with the corresponding result of the paper by reading both; the qualifications in the table of Section~\ref{sec:lean-coverage} come from this comparison.

\paragraph{Noise and random fields.} In the companion, the solution $u$ is the limit of the cut-off solutions $u_{(a,\infty)}$ of Section~\ref{sec:cutoff} as $a\downarrow0$, written with the compensated Poisson integral of the companion.
The companion constructs a Poisson random measure that satisfies the Mecke formula \cite[Theorem~4.4]{LP}, and all results are proved for this measure. For a Poisson random measure given only through independent Poisson counts, the proof that it satisfies the Mecke identity is not formalized. The mild equation \eqref{eq:mild} holds with the compensated cut-off integral of the companion; its identification with the stochastic integral of Section~\ref{sec:results} is not formalized. The series \eqref{eq:green-series} is the definition of $\mathcal Z_I$ in the companion, for $I=(a,b]$ and $I=(a,\infty)$. The companion proves that this series satisfies the mild equation \eqref{eq:green-mild} for every realization of $N$, and proves \eqref{eq:green-mean}, \eqref{eq:green-composition} and \eqref{eq:green-propagation} for it. The identity \eqref{eq:green-series} itself, which states that the solution of \eqref{eq:green-mild} constructed in \cite{BCL23} equals this series, is not formalized, since the companion has no uniqueness theorem for \eqref{eq:green-mild}.

\paragraph{Quantitative bounds.} The formal proof of Lemma~\ref{lem:boundary-step} uses the constant $2^dd\sqrt{2/\pi}$ inside the power, which is $\frac32$ times the constant of the paper; Lemma~\ref{lem:boundary} has the constant of the paper. The formal proof of Lemma~\ref{lem:amplitude-q} uses a different explicit constant.

\paragraph{Displays.} Section~\ref{sec:lean-coverage} gives the status of each marked display. For the $L^1$ and $L^2$ estimates in \eqref{eq:poisson-L1} and \eqref{eq:poisson-L2}, and the final $L^p$ bound in \eqref{eq:cutoff-poisson-p}, Lean takes $G(\mathbf e,n)$ jointly measurable in the atom $\mathbf e$ and the configuration $n$, with $G(\mathbf e,n+\delta_{\mathbf e'})=G(\mathbf e,n)$ whenever the time of $\mathbf e'$ is at least the time of $\mathbf e$. \eqref{eq:noise}, \eqref{eq:cf} and \eqref{eq:c-alpha} are proved for the integrals over $D_t^R$ and against $\Phi_R$ used in the proofs, not as one statement for every bounded Borel set; \eqref{eq:pam} and \eqref{eq:mild} are proved through the compensated cut-off mild equation; \eqref{eq:large-recursion} and \eqref{eq:large-compensated} use the Poisson integral of the companion; \eqref{eq:large-terms} is proved in recursive form, as stated in its row; \eqref{eq:stable-smoothing} is proved as in Lemma~\ref{lem:stable-smoothing}; of \eqref{eq:heat-mass} only the bound $(\rho_{t-r}*\one_{B_k})(y)\ge1-2dR^{-d}$ is proved; and of \eqref{eq:cutoff-poisson-p} the intermediate Burkholder--Davis--Gundy inequality is not proved, and the constant $B_p$ is replaced by an explicit constant. In \eqref{eq:poisson-L2} and \eqref{eq:cutoff-poisson-p}, the companion defines $\int G\,\mathrm d\Nt$ as the $\mathbb L^p(\Pp)$ limit of the integrals $\int G_n\,\mathrm dN-\int G_n\,\mathrm d\mu$, where $G_n$ is $G$ restricted to a set of finite $\mu$-measure and to $|G|\le n$; the limit does not depend on $p$, and it agrees with $\int G\,\mathrm dN-\int G\,\mathrm d\mu$ when $\E\int|G|\,\mathrm d\mu<\infty$. The numbered displays with a margin mark are \eqref{eq:window-law}, \eqref{eq:cutoff-mild}, \eqref{eq:green-mild}, \eqref{eq:u-from-Z}, \eqref{eq:green-mean}, \eqref{eq:green-composition}, \eqref{eq:green-propagation}, \eqref{eq:moments-uniform}, \eqref{eq:large-terms}, \eqref{eq:large-positive}, \eqref{eq:large-positive-mean}, \eqref{eq:rate-moments}, \eqref{eq:rate-clock}, \eqref{eq:stable-law-boundary}, \eqref{eq:add-one-mean}, \eqref{eq:absolute-generator}, \eqref{eq:absolute-generator-positive}, \eqref{eq:poisson-L1}, \eqref{eq:poisson-L2} and \eqref{eq:cutoff-poisson-p}. The additive-case mark is on the \hyperlink{lean.additive}{unnumbered spatial-average limit} for the field defined by \eqref{eq:additive-mild}. The display \eqref{eq:exit} has no formal proof; the formal proof uses instead the bound on $\int_{\R^d\setminus U}\rho_s(x-y)\,\mathrm dy$ described at the end of this section. Other displays include $19$ that are definitions, parameters or constructions, among them \eqref{eq:green-series}, which is discussed above, and $31$ steps in proofs whose Lean code was not compared line by line with the display. Among these steps, \eqref{eq:ito-stable-process} has no formal counterpart, see the next paragraph, and for \eqref{eq:array-tail} the formal proof does not use \cite[Theorem~15.28(i)]{Kal}: it shows with characteristic functions that, if $\max_k\Pp(|W_{k,R_n}(t)|>\delta)\to0$ for every $\delta>0$ and $\sum_k\Pp(W_{k,R_n}(t)>\theta)\to\infty$ for every $\theta>0$, then $\sum_kW_{k,R_n}(t)$ does not converge in distribution.
Condition~\ref{cond:marks} in the proof of Proposition~\ref{prop:pairs} is also a step in a proof.

\paragraph{The operator $\mathcal A$.} In the companion, $\mathcal A$ is defined by its integral formula in Section~\ref{sec:wasserstein}, with $\nu_\alpha(\mathrm dz)=\alpha z^{-1-\alpha}\mathbf 1_{(0,\infty)}(z)\,\mathrm dz$, and not as the generator of a L\'evy process; the theorems about $\mathcal A$ assume that the test function is $1$-Lipschitz and differentiable with a Lipschitz derivative. The companion uses $\Psi(s,x)=\E[f(x+\sigma_R(s)X)]$ with $X\sim S_\alpha(1,1,0)$. The backward equation in Lemma~\ref{lem:stable-smoothing} is proved for every $1$-Lipschitz $f$ by differentiating this expectation and identifying the result with $\mathcal A$ through the density of $X$; it does not use \cite[Theorem~19.6]{Kal}. For the unit cube $[0,1]^d$, the companion constructs a process with the law of $L$. The identification of $\mathcal A$ as its generator and It\^o's formula \eqref{eq:ito-stable-process} remain outside the formalization. A bound of the form \eqref{eq:stable-jump-majorant} is proved for $1$-Lipschitz test functions with a Lipschitz derivative, and gives the continuity and the boundedness of $\mathcal A f$. The integral of $|x+z|-|x|-z\,\mathrm{sgn}(x)$ against $\nu_\alpha$ that precedes \eqref{eq:absolute-generator} is proved for $x\ne0$.

\paragraph{The first-order term in Section~\ref{sec:context}.} At each fixed $t>0$, the companion constructs a version of $v(t,x)$ jointly measurable in $(x,\omega)$. For each $x$, its value is the stochastic integral of $\beta\rho_{t-\cdot}(x-\cdot)$. It proves that $(\beta R^{d/\alpha})^{-1}\int_{[-R,R]^d}v(t,x)\,\mathrm dx$ converges in distribution to $\xi^{(\alpha)}((0,t)\times[-1,1]^d)$. The convergence holds for every jointly measurable version of $v$.

\paragraph{Stochastic Fubini theorem.} The stochastic Fubini theorem \cite[Theorem~A.3]{CDH19} is not formalized as stated. The companion proves a different version for the integral of the companion: for each lower cut-off $a>0$, the spatial integral and the compensated Poisson integral commute by the Fubini theorem applied to the atoms of $N$, and the identity passes to the limit $a\downarrow0$ in $\mathbb L^1(\Pp)$ because spatial shifts of the noise preserve its law. This gives the identity for $v$ in Section~\ref{sec:context}.

\paragraph{Brownian motion killed outside $U$.} The field $v^U_a$ of Lemma~\ref{lem:killed} is built with the transition density $\rho^U$ of Brownian motion killed when it leaves the cube $U$ and with the survival probability $\Pp_x(\sigma_U>t)$. This construction is not formalized: the companion has no proof of the identity $\E[v^U_a(t,x)]=\Pp_x(\sigma_U>t)$, of the bound \eqref{eq:exit} on the exit probability, or of the form of Lemma~\ref{lem:localization} with $\Pp_x(\sigma_U\le t)$. Instead, the companion proves a bound for the cut-off series restricted to atoms with positions in $U$, and the bound $\int_{\R^d\setminus U}\rho_s(x-y)\,\mathrm dy\le2d\,e^{-L^2/(2s)}$ for $x$ at distance at least $L$ from $\R^d\setminus U$.
This bound is proved with sums of exponential solutions of the heat equation, not with the reflection principle.
Lemma~\ref{lem:thin} is proved formally with this bound.

\end{document}